\documentclass[preprint,3p,times]{elsarticle}
\usepackage[toc,page,title,titletoc,header]{appendix}
\usepackage{amsmath}
\usepackage{yhmath}
\usepackage{amssymb}
\usepackage{amsthm}
\newtheorem{example}{Example}
\theoremstyle{definition}
\newtheorem{definition}{Definition}[section]
\usepackage{epstopdf}
\usepackage{float}
\usepackage{enumerate}
\usepackage{enumitem}
\usepackage{mathrsfs}
\usepackage{graphicx}
\usepackage{tcolorbox}
\usepackage{epsfig}
\usepackage{tikz,pgfplots,tikz-3dplot}
\usepackage{epstopdf}
\usepackage{microtype}
\usepackage{cleveref}
\usetikzlibrary{fit}
\biboptions{sort&compress}

\newtheorem{thm}{Theorem}[section]

\newtheorem{lem}[thm]{Lemma}
\newtheorem{rem}{Remark}
\renewcommand{}

\newcommand{\nn}{\nonumber}

\def\epsilon{\varepsilon} 

\allowdisplaybreaks
\pgfplotsset{compat=1.18}
\usepackage{amsmath}   
\usepackage{bm}
\graphicspath{(fig/)}
\usepackage{subcaption}

\newsavebox{\corrhatbox}
\newcommand{\corrhat}[1]{%
	\begingroup
	\sbox{\corrhatbox}{$\textstyle #1$}%
	\mathord{\vbox{%
			\offinterlineskip
			\hbox to \wd\corrhatbox{\hss
				\begin{tikzpicture}
					\draw[line width=0.3pt]
					(0pt,0pt)
					-- (\the\dimexpr\wd\corrhatbox/2\relax,4.0pt)
					-- (\the\wd\corrhatbox,0pt);
				\end{tikzpicture}%
				\hss}%
			\kern0.55pt
			\copy\corrhatbox
	}}%
	\endgroup
}

\begin{document}
\begin{frontmatter}
\title{On the nonlinear Schr\"odinger equations with self-steepening effects: high-order structure-preserving algorithms and simulations of integrable turbulence and rogue waves}
\author[1]{Meng Li}
\address[1]{School of Mathematics and Statistics, Huazhong University of Science and Technology,
Wuhan 430074, China}
\author[2]{Feng Wang*}
\address[2]{School of Mathematics and Statistics, Zhengzhou University,
Zhengzhou 450001, China}
\ead{The research was supported by the National Natural Science Foundation of China (No. 11801527), and the Natural Science Foundation of Henan Province (No.262300421876). Email: Meng_Li@hust.edu.cn (Meng Li), mathwangfeng@163.com (Corresponding author: Feng Wang), huifeiwang@yeah.net (Huifei Wang).}
\author[2]{Huifei Wang}

\begin{abstract}
Nonlinear wave propagation in dispersive media exhibits rich dynamical behaviors, including the formation of localized coherent structures, integrable turbulence, and rogue waves. The interplay between dispersion, nonlinear interactions, and the self-steepening effect can lead to complex wave-field dynamics and pronounced amplitude fluctuations. The nonlinear Schrödinger equation with self-steepening (SSNLSE) provides a mathematical framework for investigating these phenomena. 
In this work, we develop high-order structure-preserving space-time finite element methods for the SSNLSE and its generalized form, achieving high-order accuracy in both space and time while simultaneously preserving mass, energy, and momentum.
From a theoretical perspective, the relationship between the peak drift velocity and the self-steepening effect is established via linearized plane-wave analysis and subsequently verified numerically.
Rogue waves and integrable turbulence are systematically investigated under two types of random initial data. In particular, the evolution of random wave fields, the formation and development of rogue waves, and their associated statistical and spectral properties are numerically explored. Moreover, the effects of self-steepening and other model parameters on the occurrence and statistical characteristics of extreme wave events are examined.
The numerical results provide new insights into the complex dynamics of nonlinear wave systems with self-steepening effects and demonstrate that the proposed high-order methods can effectively capture long-time evolution while achieving high-order accuracy and preserving the underlying physical invariants.
\end{abstract}

\end{frontmatter}
\pagestyle{myheadings} \markboth{~}
{}

\section{Introduction}
Nonlinear wave propagation in dispersive media exhibits a rich variety of
dynamical behaviors arising from the interplay between dispersion and
nonlinear interactions
\cite{agrawal2019nonlinear,kivshar2003optical,dauxois2006physics}.
A fundamental model for such phenomena is the nonlinear Schr\"odinger equation (NLSE). For the local and global theory of NLSEs, we refer to the monographs
by Bourgain~\cite{bourgain1999global} and Tao~\cite{tao2006nonlinear}.
The cubic NLSE can describe the modulation of weakly nonlinear wave
trains in deep water~\cite{yuen1980instabilities,peregrine1983water} and the
propagation of optical pulses in
fibers~\cite{agrawal2019nonlinear,kivshar2003optical}. The cubic NLSE with an external potential, namely the Gross-Pitaevskii equation, can describe the dynamics of Bose-Einstein condensates~\cite{bao2012mathematical}.

In the focusing regime, interactions among localized waves can induce large amplitude fluctuations~\cite{kivshar2003optical,onorato2013rogue}, which have motivated studies of wave turbulence and extreme events~\cite{dauxois2006physics,onorato2013rogue,solli2007optical}. On the real line, the one-dimensional cubic NLSE is completely
integrable and admits infinitely many conservation
laws~\cite{ablowitz1981solitons,faddeev1987hamiltonian}.
Its solitons retain their shapes and amplitudes after collisions, up to
shifts in position and phase~\cite{ablowitz1981solitons,drazin1989solitons}.
Bao et al.~\cite{bao2013numerical} compared numerical methods for computing
dark and bright solitons and studied their stability and interactions. Beyond the study of individual coherent structures, integrable systems also provide an important framework for investigating the statistical dynamics of nonlinear wave fields. In this context, integrable turbulence has emerged as an active research area, focusing on the complex statistical behaviors arising from the nonlinear evolution of initially random wave fields or perturbed coherent backgrounds \cite{zakharov2009turbulence,agafontsev2015integrable}.

Among the mechanisms responsible for the generation of integrable turbulence, modulation instability (MI) plays an important role in the development of complex wave fields \cite{zakharov2009turbulence,agafontsev2015integrable,dudley2014instabilities}. A typical scenario involves a continuous-wave background subjected to small perturbations, which may take different forms. For instance, localized perturbations can be introduced through a Gaussian envelope with a random phase \cite{wang2020numerical}, leading to an initial condition of the form
\begin{align}
	u(x,0)=A_0+\gamma_0 e^{-\gamma_1x^2}e^{\mathrm{i}\phi}, \label{random_1}
\end{align}
where \(A_0\) is the amplitude of the continuous-wave background, \(\gamma_0\) and \(\gamma_1\) characterize the amplitude and spatial width of the localized perturbation, respectively, and \(\phi\) is a random phase. Alternatively, spatially distributed random perturbations can be imposed on the continuous-wave background \cite{akhmediev2009rogue, zheng2025statistical, akhmediev2009extreme} as
\begin{align}
u(x,0)=A_0+\mu \mathbb{I}(x), \label{random_2}
\end{align}
where \(\mathbb{I}(x)\) is a complex-valued random function and \(\mu\) controls the perturbation strength. Under appropriate conditions, MI can amplify these initially small perturbations, resulting in complex wave-field dynamics with pronounced amplitude fluctuations and localized high-amplitude structures. Such structures may develop into rogue waves, which are characterized by amplitudes significantly exceeding the typical amplitude of the surrounding wave field. For the focusing cubic NLSE, Peregrine~\cite{peregrine1983water}
derived a rational solution describing a single peak localized in both space
and time on a nonzero background.
For randomly perturbed backgrounds, it is also of interest to determine how
frequently such large amplitudes occur and how their distribution depends on
the initial perturbations
\cite{agafontsev2015integrable,onorato2013rogue,soto2016integrable}.

In nonlinear optics, the self-steepening effect is an important higher-order nonlinear phenomenon arising from the intensity dependence of the group velocity of ultrashort optical pulses. This effect leads to an asymmetric distortion of the pulse profile during propagation and becomes particularly significant in the study of ultrashort pulse dynamics. 
To account for this effect, the classical cubic NLSE can be extended by incorporating a derivative nonlinear term, leading to the NLSE with self-steepening (SSNLSE):
\begin{align}
\label{eqn:ssnls}
\mathrm{i}\partial_t u+\partial_x^2u
=\alpha |u|^2u
+\mathrm{i}\beta\partial_x\left(|u|^2u\right),
\qquad x\in\mathbb R,\quad t>0.
\end{align}
Here, \(u=u(x,t)\) is a complex-valued wave function, and \(\alpha\) and \(\beta\) are real-valued parameters characterizing the cubic nonlinearity and the self-steepening effect strength, respectively. The derivative nonlinear term accounts for the self-steepening effect and distinguishes the SSNLSE from the classical NLSE. The presence of this term gives rise to more intricate nonlinear wave dynamics, making the SSNLSE an interesting model for investigating MI, nonlinear wave interactions, and rogue wave phenomena. In particular, the SSNLSE reduces to the classical cubic NLSE when \(\beta=0\), and to a derivative NLSE (DNLSE) when \(\alpha=0\). 

For numerical simulations, the unbounded spatial domain \(\mathbb{R}\) is truncated to a sufficiently large finite interval \(\Omega=(a,b)\), on which either periodic or homogeneous Dirichlet boundary conditions are imposed. Under suitable boundary conditions, the SSNLSE possesses three important conservation laws, namely, the conservation of mass, energy, and momentum. More precisely, the following quantities remain constant in time:
\begin{align}
M[u(t)]=M[u_0],\quad E[u(t)]=E[u_0], \quad P[u(t)]=P[u_0],
\label{eqn:conservation}
\end{align}
where the mass, energy, and momentum functionals are defined, respectively, by
\begin{align}
M[u]
&:=\int_{\Omega}|u|^2\,\mathrm{d}x,
\label{eqn:mass}\\
E[u]
&:=\int_{\Omega}
\left[
|\partial_x u|^2
+\frac{3}{2}\beta
\text{Im}\left(
|u|^2u\partial_x\overline{u}
\right)
+\frac{1}{2}\beta^2|u|^6
+\frac{\alpha}{2}|u|^4
\right]\mathrm{d}x,
\label{eqn:energy}\\
P[u]
&:=\text{Im}
\int_{\Omega}
\overline{u}\partial_x u\,\mathrm{d}x
-\frac{\beta}{2}
\int_{\Omega}|u|^4\,\mathrm{d}x.
\label{eqn:momentum}
\end{align}
Here, \(u_0=u(x,0)\) denotes the initial condition, and $\overline{u}$ denotes the complex conjugate of $u$. 

More generally, the cubic nonlinear term can be replaced by a general nonlinear response \(f(|u|^2)u\), leading to the generalized SSNLSE (GSSNLSE):
\begin{align}
\mathrm{i}\partial_t u+\partial_x^2u
=\alpha f(|u|^2)u
+\mathrm{i}\beta\partial_x\left(|u|^2u\right).\label{eqn:gmnls}
\end{align}
Here, \(f\) is a given real-valued function. Different choices of \(f\) lead to various systems. In particular, choosing \(f(s)=s\) recovers the SSNLSE \eqref{eqn:ssnls}, which describes the cubic Kerr nonlinearity in nonlinear optics. Other choices give rise to different nonlinear responses. For example, the choice \(f(s)=s+\gamma s^2\) introduces a quintic term in
addition to the cubic nonlinearity.
When \(\beta=0\), the resulting cubic-quintic NLSE admits periodic
and solitary traveling waves for suitable parameter values, as shown by
Sch\"urmann~\cite{schurmann1996traveling}.
Other examples include power-law nonlinearities \(f(s)=s^\sigma\), saturable
nonlinearities \(f(s)=s/(1+\kappa s)\), and logarithmic nonlinearities
\(f(s)=s\ln s\). These nonlinearities are relevant to a broad range of physical settings, including nonlinear optics, Bose-Einstein condensates, and systems involving effective logarithmic interactions. Thus, the GSSNLSE extends the classical SSNLSE to a broader class of nonlinear responses, providing a framework for investigating nonlinear wave dynamics under self-steepening effects. The GSSNLSE also admits the conservation laws \eqref{eqn:conservation} for mass, energy, and momentum, with the corresponding conserved quantities given by
\begin{align}
M[u]
&:=\int_{\Omega}|u|^2\,\mathrm{d}x,
\label{eqn:gmass}\\
E[u]
&:=\int_{\Omega}
\left[
|\partial_x u|^2
+\frac{3}{2}\beta
\text{Im}\left(
|u|^2u\partial_x\overline{u}
\right)
+\frac{1}{2}\beta^2|u|^6
+\alpha F(|u|^2)
\right]\mathrm{d}x,
\label{eqn:genergy}\\
P[u]
&:=\text{Im}
\int_{\Omega}
\overline{u}\partial_x u\,\mathrm{d}x
-\frac{\beta}{2}
\int_{\Omega}|u|^4\,\mathrm{d}x,
\label{eqn:gmomentum}
\end{align}
where \(F(s):=\int_0^s f(r)\,\mathrm{d}r\).
The detailed proof of the conservation laws is provided in the Appendix.

A wide range of numerical methods has been developed for the classical cubic NLSE and related models; see, for example, \cite{Akrivis1991,tourigny1991optimal,akrivis1993finite,karakashian1993optimal,karakashian1998space,karakashian1999space,besse2004relaxation,antoine2013computational,wang2014new,henning2017crank,henning2017finite,bao2019error,feng2021high,li2021conforming,bai2024high,li2024multiple} and the references therein.
More recently, Akrivis et
al.~\cite{akrivis2025high} introduced Lagrange multipliers into a space-time
finite element formulation for the classical NLSE and, by imposing three
constraints, obtained a high-order method that simultaneously preserves mass,
energy, and momentum at the fully discrete level.
Recent years, numerical methods for NLSEs with derivative nonlinearities have also
attracted increasing attention. Xu and Shu~\cite{xu2005local} developed a local DG method and established its stability. Ji, Li and Ostermann \cite{ji2026low} proposed a first-order unfiltered exponential-type integrator and established its first-order convergence under low-regularity assumptions on the initial data. They further developed a symmetrized variant, which exhibits smaller global errors and improved conservation properties in numerical experiments. However, the numerical results reported in their work indicate that the proposed schemes do not exactly preserve the mass and energy of the underlying equation. 
For the SSNLSE, Zheng et al. \cite{zheng2025statistical} employed a split-step Fourier spectral method to investigate the statistical properties of integrable turbulence and the formation of rogue waves. Nevertheless, their study was not specifically designed to achieve the simultaneous and exact preservation of the mass, energy, and momentum of the underlying equation.

Developing numerical methods that simultaneously and exactly preserve multiple conservation laws of NLSEs with the self-steepening term is a challenging problem, particularly when these methods are used to investigate the statistical properties of rogue waves. In fact, the derivation of multiple conservation laws is already considerably more involved at the continuous level due to the presence of the self-steepening term (see the Appendix for a simplified derivation). This makes the construction of fully discrete numerical schemes that simultaneously and exactly preserve these conservation laws even more challenging.
Motivated by the Lagrange multiplier approach proposed in \cite{akrivis2025high}, we develop a high-order space-time finite element method (FEM) for the SSNLSE and its generalizations that simultaneously and exactly preserves mass, energy, and momentum at the fully discrete level.

The main innovations of this work include 
\begin{itemize}
    \item [I.] 
In this work, we develop and analyze high-order structure-preserving space-time FEMs for the SSNLSE and GSSNLSEs. The proposed methods achieve high-order accuracy in both spatial and temporal discretizations while simultaneously preserving the mass, energy, and momentum at the fully discrete level. Furthermore, a series of numerical experiments is conducted to demonstrate the accuracy, convergence behavior, and structure-preserving properties of the proposed methods. It is worth emphasizing that constructing structure-preserving numerical schemes for the NLSEs involving derivative nonlinearities is particularly challenging using classical numerical approaches. In this regard, the proposed space-time FEM framework provides an effective and promising approach to constructing such schemes.
    \item [II.] Furthermore, to investigate the influence of the self-steepening effect on nonlinear wave propagation dynamics, we perform a plane-wave linearization analysis and derive an analytical expression for the peak drift velocity:
\begin{align*}
	\rm{v_{lin}}=-2\beta A^2,
\end{align*}
revealing the direct role of the self-steepening parameter in peak drift and its distinct effects from the cubic nonlinear coefficient on peak drift and instability evolution. Combined with the proposed structure-preserving numerical methods, we track the peak positions and employ least-squares fitting to estimate the drift velocities. The numerical results are then compared with the theoretical prediction, thereby validating the ability of the linear theory to capture the drift trend of nonlinear wave peaks.
\item[III.] Finally, we novelly employ the proposed structure-preserving numerical methods to systematically investigate rogue waves and integrable turbulence in the SSNLSE under two types of random initial data. Specifically, we investigate the evolution of random wave fields, the formation and development of rogue waves, and the statistical and spectral properties of the resulting wave dynamics. We also examine the influence of the self-steepening effect and other model parameters on the emergence and statistical characteristics of extreme wave events. These investigations provide new numerical insights into rogue wave dynamics in nonlinear wave systems with self-steepening effects and further demonstrate the potential of high-order structure-preserving methods for studying integrable turbulence.  
\end{itemize}

The remainder of the paper is organized as follows.
In Section~\ref{sec2}, we develop a high-order space-time FEM
for the SSNLSE and prove that the fully discrete scheme
preserves mass, energy, and momentum at each time node.
We also present a Newton iteration for solving the resulting
nonlinear systems.
In Section~\ref{sec:3}, we extend the proposed method to the
GSSNLSE.
Section~\ref{sec:4} reports numerical experiments on the convergence
and conservation properties of the proposed methods.
We then investigate the effect of self-steepening on the peak drift velocity and study some statistical properties of integrable turbulence and rogue waves under two types of random initial conditions.
Section~\ref{sec:5} concludes the paper. \ref{appendix_A}, \ref{appendix_B} and \ref{appendix_C} provide detailed proofs of the mass, energy, and momentum conservation of the GSSNLSE, respectively.

\section{High-order structure-preserving algorithm for the SSNLSE}\label{sec2}

This section is devoted to the construction of a high-order structure-preserving numerical method for the SSNLSE \eqref{eqn:ssnls}. Our approach is based on the conservation laws of the continuous problem, namely, the conservation of mass, energy, and momentum. By introducing appropriate constraint conditions into the continuous formulation, we establish a framework that facilitates the simultaneous preservation of these three invariants at the fully discrete level. We first present the motivation for these constraints and establish their connection with the conservation properties of the numerical solution. We then develop the corresponding space-time finite element discretization.

\subsection{A conservation-based formulation}
Motivated by the work of Akrivis et al.~\cite{akrivis2025high}, we start from the conservation laws of the continuous SSNLSE \eqref{eqn:ssnls}. In particular, the mass, energy, and momentum are three fundamental conserved quantities of this equation. By examining the time evolution of these quantities, we derive the corresponding constraint conditions, which form the basis of our subsequent formulation.

\begin{lem}[Mass conservation constraint]
Assume that
\begin{equation}
\text{Re}
\int_{t_{n-1}}^{t_n}
\int_{\Omega}
\mathrm{i}\partial_t u\cdot
\mathrm{i}\overline{u}\,\mathrm{d}x\,\mathrm{d}t
=0,\label{eq:mass-conservation constraint}
\end{equation}
then there holds 
\begin{equation*}
M[u(t_n)]=M[u(t_{n-1})].
\end{equation*}
\end{lem}
\begin{proof}
By the fundamental theorem of calculus and the definition of the mass functional \eqref{eqn:gmass}, we have

\begin{align*}
M\left[u(t_n)\right]
-M\left[u(t_{n-1})\right]
\nn
& =
\int_{t_{n-1}}^{t_n}
\frac{{\rm d}}{{\rm d}t}M\left[u(t)\right]\,{\rm d}t
\nn \\
& =
2\text{Re}
\int_{t_{n-1}}^{t_n}
\int_{\Omega}
\partial_t u\overline{u}\,{\rm d}x\,{\rm d}t
\nn \\
& =
-2\text{Re}
\int_{t_{n-1}}^{t_n}
\int_{\Omega}
\text{i}\partial_tu\cdot\text{i}\overline{u}\,{\rm d}x\,{\rm d}t=0,
\label{eq:mass-conservation}
\end{align*}
where the last equality follows from the constraint condition \eqref{eq:mass-conservation constraint}.
This completes the proof.
\end{proof}

\begin{lem}[Energy conservation constraint]
Assume that
\begin{equation}
\text{Re}
\int_{t_{n-1}}^{t_n}
\int_{\Omega}
\text{i}\partial_t u\cdot
\left[
2\text{i}\partial_x^2\overline{u}
-6\beta|u|^2\partial_x\overline{u}
-3\beta^2\text{i}|u|^4\overline{u}
-2\alpha \text{i}|u|^2\overline{u}
\right]{\rm d}x\,{\rm d}t=0, 
\label{eq:energy-conservation constraint}
\end{equation}
then there holds 
\begin{equation*}
E[u(t_n)]=E[u(t_{n-1})].
\end{equation*}
\end{lem}

\begin{proof}
From the fundamental theorem of calculus and the definition of the energy functional \eqref{eqn:genergy}, it follows that
\begin{align}
E\left[u(t_n)\right]
-E\left[u(t_{n-1})\right]
\nn &=
\int_{t_{n-1}}^{t_n}
\frac{{\rm d}}{{\rm d}t}E\left[u(t)\right]\,{\rm d}t =:H_1+H_2+H_3+H_4,
\end{align}
where
\begin{align*}
H_1
&:=
\int_{t_{n-1}}^{t_n}
\frac{{\rm d}}{{\rm d}t}
\left(
\int_{\Omega}|\partial_xu|^2\,{\rm d}x
\right){\rm d}t,
 \\
H_2
&:=
\frac{3}{2}\beta
\int_{t_{n-1}}^{t_n}
\frac{{\rm d}}{{\rm d}t}
\left(
\int_{\Omega}
\text{Im}\left(
|u|^2u\partial_x\overline{u}
\right){\rm d}x
\right){\rm d}t,
\\
H_3
&:=
\frac{1}{2}\beta^2
\int_{t_{n-1}}^{t_n}
\frac{{\rm d}}{{\rm d}t}
\left(
\int_{\Omega}|u|^6\,{\rm d}x
\right){\rm d}t,
 \\
H_4
&:=
\frac{\alpha}{2}
\int_{t_{n-1}}^{t_n}
\frac{{\rm d}}{{\rm d}t}
\left(
\int_{\Omega}|u|^4\,{\rm d}x
\right){\rm d}t.
\end{align*}

We begin by evaluating $H_1$. Applying integration by parts, we obtain
\begin{align}
H_1
&=2\text{Re}
\int_{t_{n-1}}^{t_n}
\int_{\Omega}
\partial_t\partial_xu
\,\partial_x\overline{u}
\,{\rm d}x\,{\rm d}t
\nonumber\\
&=-2\text{Re}
\int_{t_{n-1}}^{t_n}
\int_{\Omega}
\partial_tu
\,\partial_x^2\overline{u}
\,{\rm d}x\,{\rm d}t
\nonumber\\
&=2\text{Re}
\int_{t_{n-1}}^{t_n}
\int_{\Omega}
{\rm i}\partial_tu
\cdot {\rm i}\partial_x^2\overline{u}
\,{\rm d}x\,{\rm d}t.
\label{eqn:H1}
\end{align}
Next, we evaluate $H_2$. We rewrite $H_2$ as   
\begin{align*}
H_2
&=\frac{3}{2}\beta
\int_{t_{n-1}}^{t_n}
\text{Im}
\int_{\Omega}
\frac{\rm d}{{\rm d}t}
\left(
|u|^2u\partial_x\overline{u}
\right){\rm d}x\,{\rm d}t\nn\\
&
=\frac{3}{2}\beta
\int_{t_{n-1}}^{t_n}
\text{Im}
\int_{\Omega}
\left[
2|u|^2\partial_x\overline{u}\partial_tu
+u^2\partial_x\overline{u}\partial_t\overline{u}+u^2\overline{u}\partial_t\partial_x\overline{u}
\right]{\rm d}x\,{\rm d}t.
\end{align*}
By applying integration by parts and using the relation $u^2\partial_x\overline{u}-\partial_x\left(u^2\overline{u}\right)=-2|u|^2\partial_xu$, we have 
\begin{align*}
H_2&=\frac{3}{2}\beta
\int_{t_{n-1}}^{t_n}
\text{Im}
\int_{\Omega}
\left[
2|u|^2\partial_x\overline{u}\,\partial_tu
+u^2\partial_x\overline{u}\,\partial_t\overline{u}-\partial_x\left(u^2\overline{u}\right)
\,\partial_t\overline{u}
\right]{\rm d}x\,{\rm d}t
\nn \\
&=\frac{3}{2}\beta
\int_{t_{n-1}}^{t_n}
\text{Im}
\int_{\Omega}
\left[
2|u|^2\partial_x\overline{u}\,\partial_tu
-2|u|^2\partial_xu\,\partial_t\overline{u}
\right]{\rm d}x\,{\rm d}t
\nn \\
&=\frac{3}{2}\beta
\int_{t_{n-1}}^{t_n}
\text{Im}
\int_{\Omega}
2\text{i}\text{Im}
\left(
2|u|^2\partial_x\overline{u}\,\partial_tu
\right){\rm d}x\,{\rm d}t.
\end{align*}
Therefore, it holds 
\begin{align}
  H_2=6\beta
\int_{t_{n-1}}^{t_n}
\int_{\Omega}
\text{Im}
\left(
|u|^2\partial_x\overline{u}\,\partial_tu
\right){\rm d}x\,{\rm d}t=-6\beta~\text{Re}
\int_{t_{n-1}}^{t_n}
\int_{\Omega}
\text{i}\partial_tu\cdot|u|^2\partial_x\overline{u}
\,{\rm d}x\,{\rm d}t.
\label{eqn:I2}
\end{align}
We then turn to $H_3$, which can be written as 
\begin{align*}
H_3
&=\frac{1}{2}\beta^2
\int_{t_{n-1}}^{t_n}
\int_{\Omega}
\frac{{\rm d}}{{\rm d}t}|u|^6\,{\rm d}x\,{\rm d}t
=3\beta^2
\int_{t_{n-1}}^{t_n}
\int_{\Omega}
|u|^4
\text{Re}
\left(
\partial_tu\,\overline{u}
\right){\rm d}x\,{\rm d}t.
\end{align*}
Thus, we have 
\begin{align}\label{eqn:I3}
    H_3=3\beta^2\text{Re}
\int_{t_{n-1}}^{t_n}
\int_{\Omega}
\partial_tu\cdot|u|^4\overline{u}
\,{\rm d}x\,{\rm d}t
=-3\beta^2\text{Re}
\int_{t_{n-1}}^{t_n}
\int_{\Omega}
\text{i}\partial_tu\cdot \text{i}|u|^4\overline{u}
\,{\rm d}x\,{\rm d}t.
\end{align}
Finally, for $H_4$, we have     
\begin{align*}
H_4
&=\frac{\alpha}{2}
\int_{t_{n-1}}^{t_n}
\int_{\Omega}
\frac{{\rm d}}{{\rm d}t}|u|^4\,{\rm d}x\,{\rm d}t
=2\alpha
\int_{t_{n-1}}^{t_n}
\int_{\Omega}
|u|^2
\text{Re}
\left(
\partial_tu\,\overline{u}
\right){\rm d}x\,{\rm d}t,
\end{align*}
which further implies that 
\begin{align}
\label{eqn:H4}
H_4=2\alpha\text{Re}
\int_{t_{n-1}}^{t_n}
\int_{\Omega}
\partial_tu\cdot|u|^2\overline{u}
\,{\rm d}x\,{\rm d}t
=-2\alpha\text{Re}
\int_{t_{n-1}}^{t_n}
\int_{\Omega}
\text{i}\partial_tu\cdot \text{i}|u|^2\overline{u}
\,{\rm d}x\,{\rm d}t.
\end{align}
Therefore, from \eqref{eqn:H1}-\eqref{eqn:H4}, we conclude that 
\begin{align*}
E\left[u(t_n)\right]
-E\left[u(t_{n-1})\right]
\nn &=
\text{Re}
\int_{t_{n-1}}^{t_n}
\int_{\Omega}
\text{i}\partial_t u\cdot
\left[
2\text{i}\partial_x^2\overline{u}
-6\beta|u|^2\partial_x\overline{u}
-3\beta^2\text{i}|u|^4\overline{u}
-2\alpha \text{i}|u|^2\overline{u}
\right]{\rm d}x\,{\rm d}t
\nn \\
& =0,
\end{align*}
where the last equality follows from the constraint condition \eqref{eq:energy-conservation constraint}.
This completes the proof.
\end{proof}

\begin{lem}[Momentum conservation constraint]
Assume that
\begin{equation}
\text{Re}
\int_{t_{n-1}}^{t_n}
\int_{\Omega}
\mathrm{i}\partial_t u\cdot
\left[
\partial_x\overline{u}
+\beta\mathrm{i}|u|^2\overline{u}
\right]\,\mathrm{d}x\,\mathrm{d}t
=0, \label{eq:momentum -conservation constraint}
\end{equation}
then there holds 
\begin{equation*}
P[u(t_n)]=P[u(t_{n-1})].
\end{equation*}
\end{lem}

\begin{proof}
Based on the fundamental theorem of calculus and the definition of the momentum functional \eqref{eqn:momentum}, we obtain
\begin{align*}
P\left[u(t_n)\right]
-P\left[u(t_{n-1})\right]
\nn &=
\int_{t_{n-1}}^{t_n}
\frac{{\rm d}}{{\rm d}t}P\left[u(t)\right]\,{\rm d}t
\nn \\
& =
\int_{t_{n-1}}^{t_n}
\text{Im}\int_{\Omega}
\left(
\frac{{\rm d}}{{\rm d}t}
\left(
\overline{u}\partial_x u
\right)
\right){\rm d}x\,{\rm d}t
-\frac{\beta}{2}
\int_{t_{n-1}}^{t_n}
\int_{\Omega}
\frac{{\rm d}}{{\rm d}t}|u|^4\,{\rm d}x\,{\rm d}t
\nn \\
& =
-2\int_{t_{n-1}}^{t_n}
\int_{\Omega}
\text{Im}
\left(
\partial_t u\,\partial_x\overline{u}
\right){\rm d}x\,{\rm d}t
-2\beta\text{Re}
\int_{t_{n-1}}^{t_n}
\int_{\Omega}
\partial_t u\,|u|^2\overline{u}\,{\rm d}x\,{\rm d}t
\nn \\
&=
2\text{Re}
\int_{t_{n-1}}^{t_n}
\int_{\Omega}
\text{i}\partial_t u\cdot \partial_x\overline{u}\,{\rm d}x\,{\rm d}t
+2\beta\text{Re}
\int_{t_{n-1}}^{t_n}
\int_{\Omega}
\text{i}\partial_t u\cdot \text{i}|u|^2\overline{u}\,{\rm d}x\,{\rm d}t
\nn \\
& =
2\text{Re}
\int_{t_{n-1}}^{t_n}
\int_{\Omega}
\text{i}\partial_t u\cdot
\left[
\partial_x\overline{u}
+\beta \text{i}|u|^2\overline{u}
\right]{\rm d}x\,{\rm d}t
\nn \\
& =0,
\end{align*}
where the last equality follows from the constraint condition \eqref{eq:momentum -conservation constraint}.
We have completed the proof.
\end{proof}

To establish a unified framework for interpreting the constraint conditions in terms of orthogonality, we introduce the following $L^2$ inner product and its induced norm.
\begin{definition}
For complex-valued functions $u$ and $v$, the $L^2$ inner product over a domain $D$ is defined by
\begin{align*}
(u,v)_{L^2(D)}
:=\int_D u\,\overline{v}\,\mathrm{d}\mu,
\end{align*}
with the induced norm given by
\begin{align*}
\|u\|_{L^2(D)}
:=\left(\int_D |u|^2\,\mathrm{d}\mu\right)^{1/2},
\end{align*}
where $D=\Omega$ or $D=\Omega\times(t_{n-1},t_n]$, and $\mathrm{d}\mu=\mathrm{d}x$ or $\mathrm{d}\mu=\mathrm{d}x\,\mathrm{d}t$, respectively.
\end{definition}

\begin{definition}
For a given function $u$, define the finite-dimensional
subspace $X(u)$ as
\begin{align*}
X(u)
:=
\text{span}
\left\{\text{i} u,\ 2\text{i}\partial_x^2u
+6\beta|u|^2\partial_xu
-3\beta^2\text{i}|u|^4u
-2\alpha \text{i}|u|^2u,\  \partial_xu-\beta \text{i}|u|^2u
\right\}.
\end{align*}
\end{definition}

The constraint conditions
\eqref{eq:mass-conservation constraint}, \eqref{eq:energy-conservation constraint}, and \eqref{eq:momentum -conservation constraint}
imply that $\mathrm{i}\partial_tu$ is orthogonal to $X(u)$
with respect to the real part of the space-time
$L^2(\Omega\times(t_{n-1},t_n])$ inner product.
Let $v$ be a test function satisfying $v\in X(u)^\perp$.
The constrained weak formulation of the SSNLSE
\eqref{eqn:ssnls} is then given by
\begin{align*}
\text{Re}
\int_{t_{n-1}}^{t_n}
\int_{\Omega}
\left[
\mathrm{i}\partial_tu
+\partial_x^2u
-\alpha|u|^2u
-\mathrm{i}\beta\partial_x\left(|u|^2u\right)
\right]
\overline{v}\,\mathrm{d}x\,\mathrm{d}t
=0,
\quad \forall v\in X(u)^\perp.
\end{align*}
The above weak formulation implies that the left-hand
side of the SSNLSE is orthogonal to $X(u)^\perp$,
and hence belongs to $(X(u)^\perp)^\perp$. By the double
orthogonal complement theorem, $(X(u)^\perp)^\perp$
coincides with the closure of $X(u)$. Since $X(u)$ is
finite-dimensional and hence closed, we conclude that
\begin{align*}
\mathrm{i}\partial_tu
+\partial_x^2u
-\alpha|u|^2u
-\mathrm{i}\beta\partial_x\left(|u|^2u\right)
\in X(u).
\end{align*}
Consequently, there exist real-valued Lagrange multipliers
$\xi_1$, $\xi_2$, and $\xi_3$ such that
\begin{align}\label{eqn:LMF}
&\mathrm{i}\partial_tu
+\partial_x^2u
-\alpha|u|^2u
-\mathrm{i}\beta\partial_x\left(|u|^2u\right)
\nonumber\\
&=
\xi_1\text{i}u
+\xi_2\left[
2\mathrm{i}\partial_x^2u
+6\beta|u|^2\partial_xu
-3\beta^2\mathrm{i}|u|^4u
-2\alpha\mathrm{i}|u|^2u
\right]
+\xi_3\left[
\partial_xu-\beta\mathrm{i}|u|^2u
\right].
\end{align}
Here, $\xi_1$, $\xi_2$, and $\xi_3$ are the Lagrange
multipliers associated with the mass, energy, and
momentum constraints, respectively.

\begin{rem}
The above formulation provides an equivalent representation
of the constrained weak formulation in terms of three
Lagrange multipliers. In particular, the additional terms
on the right-hand side account for the mass, energy, and
momentum constraints, respectively. If
$\xi_1=\xi_2=\xi_3=0$, the original SSNLSE
\eqref{eqn:ssnls} is recovered. This formulation serves
as the starting point for the construction of the
structure-preserving space-time FEM.
\end{rem}

\subsection{Space-time FEM}
For the spatial discretization, let $a=x_0<x_1<\ldots<x_{N_h}=b$
be a uniform partition of the interval
$\overline{\Omega}=[a,b]$, with mesh size $h:=x_{j+1}-x_j, 0\leq j\leq N_h-1$. For an integer $p\geq 1$, we consider the periodic complex-valued Lagrange finite element space
\begin{align*}
S_h
:=
\left\{
v\in C\left(\overline{\Omega}\right):
\left.v\right|_{[x_j,x_{j+1}]}
\in\mathbb{P}^p, 0\leq j\leq N_h-1, v(a)=v(b)\right\},
\end{align*}
where $C\left(\overline\Omega \right)$ denotes
the space of uniformly continuous complex-valued functions
on $\overline{\Omega}$, and $\mathbb{P}^p$ denotes
the space of complex-valued polynomials of degree
at most $p$. 
In what follows, we define the discrete second-order spatial derivative operator $\partial_{x,h}^2$ on the finite element space $S_h$.
\begin{definition}
The discrete second-order spatial derivative operator on the finite element space $S_h$
is defined as the unique linear operator $\partial_{x,h}^2: S_h\to S_h$
satisfying
\begin{equation}
\left(\partial_{x,h}^2 v_h,w_h\right)_{L^2{(\Omega)}}=-\left(\partial_x v_h,\partial_x w_h\right)_{L^2{(\Omega)}},
\qquad \forall w_h\in S_h.
\label{eq:discrete-laplacian}
\end{equation}
\end{definition}

For the finite element discretization in time, we introduce
a uniform partition of the time interval $[0,T]$ into $N_{\tau}$
subintervals, namely,
\[
I_n=[t_{n-1},t_n], \qquad n=1,\ldots,N_{\tau},
\]
where $t_n=n\tau$ and $\tau=T/N_{\tau}$ denotes the time step size.
Let $\mathbb{P}^k$ denote the space of real-valued polynomials
in $t$ of degree not exceeding $k$, where $k\geq 1$ is an
integer. For a given Banach space $X$, such as
$L^2(\Omega)$ or $S_h$, we define the corresponding
tensor-product space $\mathbb{P}^k\otimes X$ by
\[
\mathbb{P}^k\otimes X
:=
\text{span}\left\{
p(t)\phi(x): p\in\mathbb{P}^k,\ \phi \in X
\right\}
=
\left\{
\sum_{j=0}^k t^j\phi_j(x):\phi_j\in X
\right\}.
\]
Then the space-time FEM of the SSNLSE \eqref{eqn:ssnls} is: for $n=1,2,\ldots,N_{\tau}$, given $u_h^{n-1}$, to seek
$u_h|_{I_n}\in\mathbb{P}^k\otimes S_h$ and
$\xi_{j,h}\in\mathbb{R}$, $j=1,2,3$, such that 
\begin{subequations}\label{eqn:fem_ssnls}
\begin{align}
&\mathrm{Re}\int_{t_{n-1}}^{t_n}\int_\Omega
\mathrm{i}\partial_t u_h\cdot\mathrm{i}\overline{u}_h
\,\mathrm{d}x\,\mathrm{d}t=0,
\label{eqn:fem_ssnls_a}\\
&2\mathrm{Re}\int_{t_{n-1}}^{t_n}\int_\Omega
\mathrm{i}\partial_x \partial_t u_h\cdot
\mathrm{i}\partial_x\overline{u}_h
\,\mathrm{d}x\,\mathrm{d}t
+6\beta\mathrm{Re}\int_{t_{n-1}}^{t_n}\int_\Omega
\mathrm{i}\partial_t u_h\cdot
|u_h|^2\partial_x\overline{u}_h
\,\mathrm{d}x\,\mathrm{d}t
\nonumber\\
&\quad
+3\beta^2\mathrm{Re}\int_{t_{n-1}}^{t_n}\int_\Omega
\mathrm{i}\partial_t u_h\cdot
\mathrm{i}|u_h|^4\overline{u}_h
\,\mathrm{d}x\,\mathrm{d}t
+2\alpha\mathrm{Re}\int_{t_{n-1}}^{t_n}\int_\Omega
\mathrm{i}\partial_t u_h\cdot
\mathrm{i}|u_h|^2\overline{u}_h
\,\mathrm{d}x\,\mathrm{d}t=0,
\label{eqn:fem_ssnls_b}\\
&\mathrm{Re}\int_{t_{n-1}}^{t_n}\int_\Omega
\mathrm{i}\partial_t u_h\cdot
\partial_x\overline{u}_h
\,\mathrm{d}x\,\mathrm{d}t
+\beta\mathrm{Re}\int_{t_{n-1}}^{t_n}\int_\Omega
\mathrm{i}\partial_t u_h\cdot
\mathrm{i}|u_h|^2\overline{u}_h
\,\mathrm{d}x\,\mathrm{d}t=0,
\label{eqn:fem_ssnls_c}\\
&\mathrm{Re}\int_{t_{n-1}}^{t_n}\int_\Omega
\mathrm{i}\partial_t u_h\cdot\overline{v}_h
\,\mathrm{d}x\,\mathrm{d}t
-\mathrm{Re}\int_{t_{n-1}}^{t_n}\int_\Omega
\partial_xu_h\cdot\partial_x\overline{v}_h
\,\mathrm{d}x\,\mathrm{d}t
\nonumber\\
&\quad
-\alpha\mathrm{Re}\int_{t_{n-1}}^{t_n}\int_\Omega
|u_h|^2u_h\cdot\overline{v}_h
\,\mathrm{d}x\,\mathrm{d}t
-2\beta\mathrm{Re}\int_{t_{n-1}}^{t_n}\int_\Omega
\mathrm{i}|u_h|^2\partial_xu_h\cdot\overline{v}_h
\,\mathrm{d}x\,\mathrm{d}t
\nonumber\\
&\quad
-\beta\mathrm{Re}\int_{t_{n-1}}^{t_n}\int_\Omega
\mathrm{i}u_h^2\partial_x\overline{u}_h
\cdot\overline{v}_h\,\mathrm{d}x\,\mathrm{d}t
\nonumber\\
&=
\xi_{1,h}\mathrm{Re}\int_{t_{n-1}}^{t_n}\int_\Omega
\mathrm{i}u_h\cdot\overline{v}_h
\,\mathrm{d}x\,\mathrm{d}t
-2\xi_{2,h}\mathrm{Re}\int_{t_{n-1}}^{t_n}\int_\Omega
\mathrm{i}\partial_xu_h\cdot\partial_x\overline{v}_h
\,\mathrm{d}x\,\mathrm{d}t
\nonumber\\
&\quad
+6\beta\xi_{2,h}\mathrm{Re}\int_{t_{n-1}}^{t_n}\int_\Omega
|u_h|^2\partial_xu_h\cdot\overline{v}_h
\,\mathrm{d}x\,\mathrm{d}t
-3\beta^2\xi_{2,h}\mathrm{Re}\int_{t_{n-1}}^{t_n}\int_\Omega
\mathrm{i}|u_h|^4u_h\cdot\overline{v}_h
\,\mathrm{d}x\,\mathrm{d}t
\nonumber\\
&\quad
-2\alpha\xi_{2,h}\mathrm{Re}\int_{t_{n-1}}^{t_n}\int_\Omega
\mathrm{i}|u_h|^2u_h\cdot\overline{v}_h
\,\mathrm{d}x\,\mathrm{d}t
+\xi_{3,h}\mathrm{Re}\int_{t_{n-1}}^{t_n}\int_\Omega
\partial_xu_h\cdot\overline{v}_h
\,\mathrm{d}x\,\mathrm{d}t
\nonumber\\
&\quad
-\beta\xi_{3,h}\mathrm{Re}\int_{t_{n-1}}^{t_n}\int_\Omega
\mathrm{i}|u_h|^2u_h\cdot\overline{v}_h
\,\mathrm{d}x\,\mathrm{d}t,
\quad \forall v_h\in\mathbb{P}^{k-1}\otimes S_h,
\label{eqn:fem_ssnls_d}\\
&u_h(t_{n-1})=u_h^{n-1}.
\label{eqn:fem_ssnls_e}
\end{align}
\end{subequations}

\begin{thm}[Conservation properties]
Let $u_h$ be a solution of the fully discrete scheme
\eqref{eqn:fem_ssnls}. Then, the following conservation
properties hold 
\begin{align}
M[u_h(t_n)]=M[u_h(t_{n-1})],
\quad E[u_h(t_n)]
=E[u_h(t_{n-1})],\quad 
P[u_h(t_n)]
=P[u_h(t_{n-1})],\quad 1\leq n\leq N_{\tau}.
\end{align}
\end{thm}

\begin{proof}
The proof follows directly from the three constraint
equations \eqref{eqn:fem_ssnls_a}--\eqref{eqn:fem_ssnls_c}.
\end{proof}

\begin{rem}
    The proposed framework is not restricted to the conservation of mass, energy, and momentum. If additional conserved quantities or other structural properties are available for the underlying equation, they can also be incorporated into the variational formulation by introducing the corresponding constraints and Lagrange multipliers. This provides a flexible framework for constructing structure-preserving numerical schemes with multiple physical constraints.
\end{rem}

\subsection{An iterative linearized fully discrete scheme}

The fully discrete scheme \eqref{eqn:fem_ssnls} involves nonlinear terms, which generally lead to a nonlinear algebraic system at each time step. To facilitate its numerical implementation, we introduce an iterative linearization strategy based on the Newton iteration. Specifically, the nonlinear terms are linearized around the solution obtained from the previous iteration, while the time derivative and the remaining linear terms are treated implicitly.

Given the numerical solution $u_h^{n-1}$ at the previous time level, we aim to compute the numerical solution $u_h^n$ at the current time level $t_n$. Starting from an initial guess
$$
u_h^{(0)}=u_h^{n-1},
$$
we successively seek the iterates $u_h^{(l)}$ and the associated Lagrange multipliers $\xi_{1,h}^{(l)}$, $\xi_{2,h}^{(l)}$, and $\xi_{3,h}^{(l)}$, for $l=1,2,\ldots$, by solving the following linearized system:

\begin{subequations}\label{eqn:itfem_ssnls}
\begin{align}
&\mathrm{Re}\int_{t_{n-1}}^{t_n}\int_\Omega
\mathrm{i}\partial_tu_h^{(l)}\cdot
\mathrm{i}\overline{u}_h^{(l-1)}
\,\mathrm{d}x\,\mathrm{d}t
+\mathrm{Re}\int_{t_{n-1}}^{t_n}\int_\Omega
\mathrm{i}\partial_tu_h^{(l-1)}\cdot
\mathrm{i}\left(\overline{u}_h^{(l)}
-\overline{u}_h^{(l-1)}\right)
\,\mathrm{d}x\,\mathrm{d}t=0,
\label{eqn:itfem_ssnls_a}\\[2pt]
&\mathrm{Re}\int_{t_{n-1}}^{t_n}\int_\Omega
\Bigg[
2\mathrm{i}\partial_x\partial_tu_h^{(l)}
\cdot\mathrm{i}\partial_x\overline{u}_h^{(l-1)}
+6\beta\mathrm{i}\partial_tu_h^{(l)}
\cdot |u_h^{(l-1)}|^2\partial_x\overline{u}_h^{(l-1)}
\nonumber\\
&\qquad
+3\beta^2\mathrm{i}\partial_tu_h^{(l)}
\cdot\mathrm{i}|u_h^{(l-1)}|^4\overline{u}_h^{(l-1)}
+2\alpha\mathrm{i}\partial_tu_h^{(l)}
\cdot\mathrm{i}|u_h^{(l-1)}|^2\overline{u}_h^{(l-1)}
\Bigg]\,\mathrm{d}x\,\mathrm{d}t
\nonumber\\
&\quad
+2\mathrm{Re}\int_{t_{n-1}}^{t_n}\int_\Omega
\mathrm{i}\partial_x\partial_tu_h^{(l-1)}
\cdot\mathrm{i}\partial_x
\left(\overline{u}_h^{(l)}-\overline{u}_h^{(l-1)}\right)
\,\mathrm{d}x\,\mathrm{d}t
\nonumber\\
&\quad
+6\beta\mathrm{Re}\int_{t_{n-1}}^{t_n}\int_\Omega
\mathrm{i}\partial_tu_h^{(l-1)}\cdot\Bigg[
u_h^{(l-1)}\partial_x\overline{u}_h^{(l-1)}
\left(\overline{u}_h^{(l)}-\overline{u}_h^{(l-1)}\right)
\nonumber\\
&\qquad
+\overline{u}_h^{(l-1)}\partial_x\overline{u}_h^{(l-1)}
\left(u_h^{(l)}-u_h^{(l-1)}\right)
+|u_h^{(l-1)}|^2\partial_x
\left(\overline{u}_h^{(l)}-\overline{u}_h^{(l-1)}\right)
\Bigg]\,\mathrm{d}x\,\mathrm{d}t
\nonumber\\
&\quad
+3\beta^2\mathrm{Re}\int_{t_{n-1}}^{t_n}\int_\Omega
\mathrm{i}\partial_tu_h^{(l-1)}\cdot\mathrm{i}\Bigg[
2|u_h^{(l-1)}|^2\left(\overline{u}_h^{(l-1)}\right)^2
\left(u_h^{(l)}-u_h^{(l-1)}\right)
+3|u_h^{(l-1)}|^4
\left(\overline{u}_h^{(l)}-\overline{u}_h^{(l-1)}\right)
\Bigg]\,\mathrm{d}x\,\mathrm{d}t
\nonumber\\
&\quad
+2\alpha\mathrm{Re}\int_{t_{n-1}}^{t_n}\int_\Omega
\mathrm{i}\partial_tu_h^{(l-1)}\cdot\mathrm{i}\Bigg[
2|u_h^{(l-1)}|^2
\left(\overline{u}_h^{(l)}-\overline{u}_h^{(l-1)}\right)
+\left(\overline{u}_h^{(l-1)}\right)^2
\left(u_h^{(l)}-u_h^{(l-1)}\right)
\Bigg]\,\mathrm{d}x\,\mathrm{d}t=0,
\label{eqn:itfem_ssnls_b}\\[2pt]
&\mathrm{Re}\int_{t_{n-1}}^{t_n}\int_\Omega
\mathrm{i}\partial_tu_h^{(l)}\cdot
\partial_x\overline{u}_h^{(l-1)}
\,\mathrm{d}x\,\mathrm{d}t
+\mathrm{Re}\int_{t_{n-1}}^{t_n}\int_\Omega
\mathrm{i}\partial_tu_h^{(l-1)}\cdot
\partial_x\left(\overline{u}_h^{(l)}
-\overline{u}_h^{(l-1)}\right)
\,\mathrm{d}x\,\mathrm{d}t
\nonumber\\
&\quad
+\beta\mathrm{Re}\int_{t_{n-1}}^{t_n}\int_\Omega
\mathrm{i}\partial_tu_h^{(l)}\cdot
\mathrm{i}|u_h^{(l-1)}|^2\overline{u}_h^{(l-1)}
\,\mathrm{d}x\,\mathrm{d}t
\nonumber\\
&\quad
+\beta\mathrm{Re}\int_{t_{n-1}}^{t_n}\int_\Omega
\mathrm{i}\partial_tu_h^{(l-1)}\cdot\mathrm{i}\Bigg[
2|u_h^{(l-1)}|^2
\left(\overline{u}_h^{(l)}-\overline{u}_h^{(l-1)}\right)
+\left(\overline{u}_h^{(l-1)}\right)^2
\left(u_h^{(l)}-u_h^{(l-1)}\right)
\Bigg]\,\mathrm{d}x\,\mathrm{d}t=0,
\label{eqn:itfem_ssnls_c}\\[2pt]
&\mathrm{Re}\int_{t_{n-1}}^{t_n}\int_\Omega
\mathrm{i}\partial_tu_h^{(l)}\cdot\overline{v}_h
\,\mathrm{d}x\,\mathrm{d}t
-\mathrm{Re}\int_{t_{n-1}}^{t_n}\int_\Omega
\partial_xu_h^{(l)}\cdot\partial_x\overline{v}_h
\,\mathrm{d}x\,\mathrm{d}t
\nonumber\\
&\quad
-\alpha\mathrm{Re}\int_{t_{n-1}}^{t_n}\int_\Omega
\Bigg[
|u_h^{(l-1)}|^2u_h^{(l-1)}
+2|u_h^{(l-1)}|^2\left(u_h^{(l)}-u_h^{(l-1)}\right)
\nonumber\\
&\qquad
+\left(u_h^{(l-1)}\right)^2
\left(\overline{u}_h^{(l)}-\overline{u}_h^{(l-1)}\right)
\Bigg]\cdot\overline{v}_h\,\mathrm{d}x\,\mathrm{d}t
\nonumber\\
&\quad
-2\beta\mathrm{Re}\int_{t_{n-1}}^{t_n}\int_\Omega
\mathrm{i}\Bigg[
|u_h^{(l-1)}|^2\partial_xu_h^{(l-1)}
+\overline{u}_h^{(l-1)}\partial_xu_h^{(l-1)}
\left(u_h^{(l)}-u_h^{(l-1)}\right)
\nonumber\\
&\qquad
+|u_h^{(l-1)}|^2\partial_x
\left(u_h^{(l)}-u_h^{(l-1)}\right)
+u_h^{(l-1)}\partial_xu_h^{(l-1)}
\left(\overline{u}_h^{(l)}-\overline{u}_h^{(l-1)}\right)
\Bigg]\cdot\overline{v}_h\,\mathrm{d}x\,\mathrm{d}t
\nonumber\\
&\quad
-\beta\mathrm{Re}\int_{t_{n-1}}^{t_n}\int_\Omega
\mathrm{i}\Bigg[
\left(u_h^{(l-1)}\right)^2\partial_x\overline{u}_h^{(l-1)}
+2u_h^{(l-1)}\partial_x\overline{u}_h^{(l-1)}
\left(u_h^{(l)}-u_h^{(l-1)}\right)
\nonumber\\
&\qquad
+\left(u_h^{(l-1)}\right)^2
\partial_x\left(\overline{u}_h^{(l)}-\overline{u}_h^{(l-1)}\right)
\Bigg]\cdot\overline{v}_h\,\mathrm{d}x\,\mathrm{d}t
\nonumber\\
&=
\xi_{1,h}^{(l)}\mathrm{Re}\int_{t_{n-1}}^{t_n}\int_\Omega
\mathrm{i}u_h^{(l-1)}\cdot\overline{v}_h
\,\mathrm{d}x\,\mathrm{d}t
-2\xi_{2,h}^{(l)}\mathrm{Re}\int_{t_{n-1}}^{t_n}\int_\Omega
\mathrm{i}\partial_x u_h^{(l-1)}
\cdot \partial_x \overline{v}_h\,\mathrm{d}x\,\mathrm{d}t
\nonumber\\
&\quad
+6\beta\xi_{2,h}^{(l)}\mathrm{Re}\int_{t_{n-1}}^{t_n}\int_\Omega
|u_h^{(l-1)}|^2\partial_xu_h^{(l-1)}
\cdot\overline{v}_h\,\mathrm{d}x\,\mathrm{d}t
\nonumber\\
&\quad
-3\beta^2\xi_{2,h}^{(l)}\mathrm{Re}\int_{t_{n-1}}^{t_n}\int_\Omega
\mathrm{i}|u_h^{(l-1)}|^4u_h^{(l-1)}
\cdot\overline{v}_h\,\mathrm{d}x\,\mathrm{d}t
\nonumber\\
&\quad
-2\alpha\xi_{2,h}^{(l)}\mathrm{Re}\int_{t_{n-1}}^{t_n}\int_\Omega
\mathrm{i}|u_h^{(l-1)}|^2u_h^{(l-1)}
\cdot\overline{v}_h\,\mathrm{d}x\,\mathrm{d}t
\nonumber\\
&\quad
+\xi_{3,h}^{(l)}\mathrm{Re}\int_{t_{n-1}}^{t_n}\int_\Omega
\partial_xu_h^{(l-1)}\cdot\overline{v}_h
\,\mathrm{d}x\,\mathrm{d}t
-\beta\xi_{3,h}^{(l)}\mathrm{Re}\int_{t_{n-1}}^{t_n}\int_\Omega
\mathrm{i}|u_h^{(l-1)}|^2u_h^{(l-1)}
\cdot\overline{v}_h\,\mathrm{d}x\,\mathrm{d}t,
\quad
\forall v_h\in\mathbb{P}^{k-1}\otimes S_h,
\label{eqn:itfem_ssnls_d}\\
&u_h^{(l)}(t_{n-1})=u_h^{n-1}.
\label{eqn:itfem_ssnls_e}
\end{align}
\end{subequations}
The iteration is terminated when a prescribed convergence criterion is satisfied. The resulting converged iterate is then taken as the numerical solution $u_h^n$ at the current time level.

\section{Extension to the GSSNLSE}
\label{sec:3}

In this section, we extend the structure-preserving
framework developed for the SSNLSE to the
GSSNLSE \eqref{eqn:gmnls}. Compared with the
SSNLSE, the GSSNLSE involves a more
general nonlinear term $f(|u|^2)u$, which leads to
corresponding modifications in the energy functional
and its associated conservation constraint. Based on
the conservation laws of the GSSNLSE, we first
derive the corresponding mass, energy, and momentum
conservation constraints. We then incorporate these
constraints into the continuous formulation and
establish the corresponding structure-preserving
space-time FEM.
\begin{lem}[Mass, energy, and momentum conservation]
Suppose that the following constraint conditions hold:
\begin{align}\label{cc-GSSNLSE}
&\operatorname{Re}
\int_{t_{n-1}}^{t_n}
\int_{\Omega}
\mathrm{i}\partial_t u\cdot
\mathrm{i}\overline{u}\,\mathrm{d}x\,\mathrm{d}t
=0,\\
&\operatorname{Re}
\int_{t_{n-1}}^{t_n}
\int_{\Omega}
\mathrm{i}\partial_t u\cdot
\left[
2\mathrm{i}\partial_x^2\overline{u}
-6\beta|u|^2\partial_x\overline{u}
-3\beta^2\mathrm{i}|u|^4\overline{u}
-2\alpha\text{i}f(|u|^2)\overline{u}
\right]\mathrm{d}x\,\mathrm{d}t
=0,
\label{eq:energy-cc-GSSNLSE}\\
&\operatorname{Re}
\int_{t_{n-1}}^{t_n}
\int_{\Omega}
\mathrm{i}\partial_t u\cdot
\left[
\partial_x\overline{u}
+\beta\mathrm{i}|u|^2\overline{u}
\right]\mathrm{d}x\,\mathrm{d}t
=0.
\label{eq:momentum-cc-GSSNLSE}
\end{align}
Then the mass, energy, and momentum satisfy
\begin{align*}
M[u(t_n)]=M[u(t_{n-1})],\quad 
E[u(t_n)]=E[u(t_{n-1})],\quad
P[u(t_n)]=P[u(t_{n-1})].
\end{align*}
\end{lem}

\begin{proof}
The proof follows from the same arguments as those
used in the proofs of the corresponding conservation
results for the SSNLSE, with the nonlinear
term $|u|^2u$ replaced by $f(|u|^2)u$.
\end{proof}

The space-time FEM of the GSSNLSE \eqref{eqn:gmnls} is: for $n=1,2,\ldots,N_{\tau}$, given $u_h^{n-1}$, to seek
$u_h|_{I_n}\in\mathbb{P}^k\otimes S_h$ and
$\xi_{j,h}\in\mathbb{R}$, $j=1,2,3$, such that 
\begin{subequations}\label{eqn:fem_gssnls}
\begin{align}
&\mathrm{Re}\int_{t_{n-1}}^{t_n}\int_\Omega
\mathrm{i}\partial_t u_h\cdot\mathrm{i}\overline{u}_h
\,\mathrm{d}x\,\mathrm{d}t=0,
\label{eqn:fem_gssnls_a}\\
&2\mathrm{Re}\int_{t_{n-1}}^{t_n}\int_\Omega
\mathrm{i}\partial_x \partial_t u_h\cdot
\mathrm{i}\partial_x\overline{u}_h
\,\mathrm{d}x\,\mathrm{d}t
+6\beta\mathrm{Re}\int_{t_{n-1}}^{t_n}\int_\Omega
\mathrm{i}\partial_t u_h\cdot
|u_h|^2\partial_x\overline{u}_h
\,\mathrm{d}x\,\mathrm{d}t
\nonumber\\
&\quad
+3\beta^2\mathrm{Re}\int_{t_{n-1}}^{t_n}\int_\Omega
\mathrm{i}\partial_t u_h\cdot
\mathrm{i}|u_h|^4\overline{u}_h
\,\mathrm{d}x\,\mathrm{d}t
+2\alpha\mathrm{Re}\int_{t_{n-1}}^{t_n}\int_\Omega
\mathrm{i}\partial_t u_h\cdot
\mathrm{i}f(|u_h|^2)\overline{u}_h
\,\mathrm{d}x\,\mathrm{d}t=0,
\label{eqn:fem_gssnls_b}\\
&\mathrm{Re}\int_{t_{n-1}}^{t_n}\int_\Omega
\mathrm{i}\partial_t u_h\cdot
\partial_x\overline{u}_h
\,\mathrm{d}x\,\mathrm{d}t
+\beta\mathrm{Re}\int_{t_{n-1}}^{t_n}\int_\Omega
\mathrm{i}\partial_t u_h\cdot
\mathrm{i}|u_h|^2\overline{u}_h
\,\mathrm{d}x\,\mathrm{d}t=0,
\label{eqn:fem_gssnls_c}\\
&\mathrm{Re}\int_{t_{n-1}}^{t_n}\int_\Omega
\mathrm{i}\partial_t u_h\cdot\overline{v}_h
\,\mathrm{d}x\,\mathrm{d}t
-\mathrm{Re}\int_{t_{n-1}}^{t_n}\int_\Omega
\partial_x u_h\cdot\partial_x\overline{v}_h
\,\mathrm{d}x\,\mathrm{d}t
\nonumber\\
&\quad
-\alpha\mathrm{Re}\int_{t_{n-1}}^{t_n}\int_\Omega
f(|u_h|^2)u_h\cdot\overline{v}_h
\,\mathrm{d}x\,\mathrm{d}t
-2\beta\mathrm{Re}\int_{t_{n-1}}^{t_n}\int_\Omega
\mathrm{i}|u_h|^2\partial_xu_h\cdot\overline{v}_h
\,\mathrm{d}x\,\mathrm{d}t
\nonumber\\
&\quad
-\beta\mathrm{Re}\int_{t_{n-1}}^{t_n}\int_\Omega
\mathrm{i}u_h^2\partial_x\overline{u}_h
\cdot\overline{v}_h\,\mathrm{d}x\,\mathrm{d}t
\nonumber\\
&=
\xi_{1,h}\mathrm{Re}\int_{t_{n-1}}^{t_n}\int_\Omega
\mathrm{i}u_h\cdot\overline{v}_h
\,\mathrm{d}x\,\mathrm{d}t
-2\xi_{2,h}\mathrm{Re}\int_{t_{n-1}}^{t_n}\int_\Omega
\mathrm{i}\partial_xu_h\cdot\partial_x\overline{v}_h
\,\mathrm{d}x\,\mathrm{d}t
\nonumber\\
&\quad
+6\beta\xi_{2,h}\mathrm{Re}\int_{t_{n-1}}^{t_n}\int_\Omega
|u_h|^2\partial_xu_h\cdot\overline{v}_h
\,\mathrm{d}x\,\mathrm{d}t
-3\beta^2\xi_{2,h}\mathrm{Re}\int_{t_{n-1}}^{t_n}\int_\Omega
\mathrm{i}|u_h|^4u_h\cdot\overline{v}_h
\,\mathrm{d}x\,\mathrm{d}t
\nonumber\\
&\quad
-2\alpha\xi_{2,h}\mathrm{Re}\int_{t_{n-1}}^{t_n}\int_\Omega
\mathrm{i}f(|u_h|^2)u_h\cdot\overline{v}_h
\,\mathrm{d}x\,\mathrm{d}t
+\xi_{3,h}\mathrm{Re}\int_{t_{n-1}}^{t_n}\int_\Omega
\partial_xu_h\cdot\overline{v}_h
\,\mathrm{d}x\,\mathrm{d}t
\nonumber\\
&\quad
-\beta\xi_{3,h}\mathrm{Re}\int_{t_{n-1}}^{t_n}\int_\Omega
\mathrm{i}|u_h|^2u_h\cdot\overline{v}_h
\,\mathrm{d}x\,\mathrm{d}t,
\quad \forall v_h\in\mathbb{P}^{k-1}\otimes S_h,
\label{eqn:fem_gssnls_d}\\
&u_h(t_{n-1})=u_h^{n-1}.
\label{eqn:fem_gssnls_e}
\end{align}
\end{subequations}

The iterative linearized fully discrete scheme of the GSSNLSE \eqref{eqn:gmnls} is:
\begin{subequations}\label{eqn:itfem_gssnls}
\begin{align}
&\mathrm{Re}\int_{t_{n-1}}^{t_n}\int_\Omega
\mathrm{i}\partial_tu_h^{(l)}\cdot
\mathrm{i}\overline{u}_h^{(l-1)}
\,\mathrm{d}x\,\mathrm{d}t
+\mathrm{Re}\int_{t_{n-1}}^{t_n}\int_\Omega
\mathrm{i}\partial_tu_h^{(l-1)}\cdot
\mathrm{i}\left(\overline{u}_h^{(l)}
-\overline{u}_h^{(l-1)}\right)
\,\mathrm{d}x\,\mathrm{d}t=0,
\label{eqn:itfem_gssnls_a}\\[2pt]
&\mathrm{Re}\int_{t_{n-1}}^{t_n}\int_\Omega
\Bigg[
2\mathrm{i}\partial_x\partial_tu_h^{(l)}
\cdot\mathrm{i}\partial_x\overline{u}_h^{(l-1)}
+6\beta\mathrm{i}\partial_tu_h^{(l)}
\cdot |u_h^{(l-1)}|^2\partial_x\overline{u}_h^{(l-1)}
\nonumber\\
&\qquad
+3\beta^2\mathrm{i}\partial_tu_h^{(l)}
\cdot\mathrm{i}|u_h^{(l-1)}|^4\overline{u}_h^{(l-1)}
+2\alpha\mathrm{i}\partial_tu_h^{(l)}
\cdot\text{i}f(|u_h^{(l-1)}|^2)\overline{u}_h^{(l-1)}
\Bigg]\,\mathrm{d}x\,\mathrm{d}t
\nonumber\\
&\quad
+2\mathrm{Re}\int_{t_{n-1}}^{t_n}\int_\Omega
\mathrm{i}\partial_x\partial_tu_h^{(l-1)}
\cdot\mathrm{i}\partial_x
\left(\overline{u}_h^{(l)}-\overline{u}_h^{(l-1)}\right)
\,\mathrm{d}x\,\mathrm{d}t
\nonumber\\
&\quad
+6\beta\mathrm{Re}\int_{t_{n-1}}^{t_n}\int_\Omega
\mathrm{i}\partial_tu_h^{(l-1)}\cdot\Bigg[
u_h^{(l-1)}\partial_x\overline{u}_h^{(l-1)}
\left(\overline{u}_h^{(l)}-\overline{u}_h^{(l-1)}\right)
\nonumber\\
&\qquad
+\overline{u}_h^{(l-1)}\partial_x\overline{u}_h^{(l-1)}
\left(u_h^{(l)}-u_h^{(l-1)}\right)
+|u_h^{(l-1)}|^2\partial_x
\left(\overline{u}_h^{(l)}-\overline{u}_h^{(l-1)}\right)
\Bigg]\,\mathrm{d}x\,\mathrm{d}t
\nonumber\\
&\quad
+3\beta^2\mathrm{Re}\int_{t_{n-1}}^{t_n}\int_\Omega
\mathrm{i}\partial_tu_h^{(l-1)}\cdot\mathrm{i}\Bigg[
2|u_h^{(l-1)}|^2\left(\overline{u}_h^{(l-1)}\right)^2
\left(u_h^{(l)}-u_h^{(l-1)}\right)
+3|u_h^{(l-1)}|^4
\left(\overline{u}_h^{(l)}-\overline{u}_h^{(l-1)}\right)
\Bigg]\,\mathrm{d}x\,\mathrm{d}t
\nonumber\\
&\quad
+2\alpha\mathrm{Re}\int_{t_{n-1}}^{t_n}\int_\Omega
\mathrm{i}\partial_tu_h^{(l-1)}\cdot\mathrm{i}\Bigg[
\partial_u\left(f(|u_h^{(l-1)}|^2){u}_h^{(l-1)}\right)\cdot
\left(\overline{u}_h^{(l)}-\overline{u}_h^{(l-1)}\right)
\nonumber\\
&\qquad
+\overline{\partial_{\overline{u}}\left(f(|u_h^{(l-1)}|^2){u}_h^{(l-1)}\right)}\cdot
\left(u_h^{(l)}-u_h^{(l-1)}\right)
\Bigg]\,\mathrm{d}x\,\mathrm{d}t=0,
\label{eqn:itfem_gssnls_b}\\[2pt]
&\mathrm{Re}\int_{t_{n-1}}^{t_n}\int_\Omega
\mathrm{i}\partial_t u_h^{(l)}\cdot
\partial_x\overline{u}_h^{(l-1)}
\,\mathrm{d}x\,\mathrm{d}t
+\mathrm{Re}\int_{t_{n-1}}^{t_n}\int_\Omega
\mathrm{i}\partial_t u_h^{(l-1)}\cdot
\partial_x \left(\overline{u}_h^{(l)}
-\overline{u}_h^{(l-1)}\right)
\,\mathrm{d}x\,\mathrm{d}t
\nonumber\\
&\quad
+\beta\mathrm{Re}\int_{t_{n-1}}^{t_n}\int_\Omega
\mathrm{i}\partial_tu_h^{(l)}\cdot
\mathrm{i}|u_h^{(l-1)}|^2\overline{u}_h^{(l-1)}
\,\mathrm{d}x\,\mathrm{d}t
\nonumber\\
&\quad
+\beta\mathrm{Re}\int_{t_{n-1}}^{t_n}\int_\Omega
\mathrm{i}\partial_tu_h^{(l-1)}\cdot\mathrm{i}\Bigg[
2|u_h^{(l-1)}|^2
\left(\overline{u}_h^{(l)}-\overline{u}_h^{(l-1)}\right)
+\left(\overline{u}_h^{(l-1)}\right)^2
\left(u_h^{(l)}-u_h^{(l-1)}\right)
\Bigg]\,\mathrm{d}x\,\mathrm{d}t=0,
\label{eqn:itfem_gssnls_c}\\[2pt]
&\mathrm{Re}\int_{t_{n-1}}^{t_n}\int_\Omega
\mathrm{i}\partial_tu_h^{(l)}\cdot\overline{v}_h
\,\mathrm{d}x\,\mathrm{d}t
-\mathrm{Re}\int_{t_{n-1}}^{t_n}\int_\Omega
\partial_xu_h^{(l)}\cdot\partial_x\overline{v}_h
\,\mathrm{d}x\,\mathrm{d}t
\nonumber\\
&\quad
-\alpha\mathrm{Re}\int_{t_{n-1}}^{t_n}\int_\Omega
\Bigg[
f(|u_h^{(l-1)}|^2)u_h^{(l-1)}
+\partial_u\left(f(|u_h^{(l-1)}|^2)u_h^{(l-1)}\right)\cdot\left(u_h^{(l)}-u_h^{(l-1)}\right)
\nonumber\\
&\qquad
+\partial_{\overline{u}}\left(f(|u_h^{(l-1)}|^2)u_h^{(l-1)}\right)\cdot
\left(\overline{u}_h^{(l)}-\overline{u}_h^{(l-1)}\right)
\Bigg]\cdot\overline{v}_h\,\mathrm{d}x\,\mathrm{d}t
\nonumber\\
&\quad
-2\beta\mathrm{Re}\int_{t_{n-1}}^{t_n}\int_\Omega
\mathrm{i}\Bigg[
|u_h^{(l-1)}|^2\partial_xu_h^{(l-1)}
+\overline{u}_h^{(l-1)}\partial_xu_h^{(l-1)}
\left(u_h^{(l)}-u_h^{(l-1)}\right)
\nonumber\\
&\qquad
+|u_h^{(l-1)}|^2\partial_x
\left(u_h^{(l)}-u_h^{(l-1)}\right)
+u_h^{(l-1)}\partial_xu_h^{(l-1)}
\left(\overline{u}_h^{(l)}-\overline{u}_h^{(l-1)}\right)
\Bigg]\cdot\overline{v}_h\,\mathrm{d}x\,\mathrm{d}t
\nonumber\\
&\quad
-\beta\mathrm{Re}\int_{t_{n-1}}^{t_n}\int_\Omega
\mathrm{i}\Bigg[
\left(u_h^{(l-1)}\right)^2\partial_x\overline{u}_h^{(l-1)}
+2u_h^{(l-1)}\partial_x\overline{u}_h^{(l-1)}
\left(u_h^{(l)}-u_h^{(l-1)}\right)
\nonumber\\
&\qquad
+\left(u_h^{(l-1)}\right)^2
\partial_x\left(\overline{u}_h^{(l)}-\overline{u}_h^{(l-1)}\right)
\Bigg]\cdot\overline{v}_h\,\mathrm{d}x\,\mathrm{d}t
\nonumber\\
&=
\xi_{1,h}^{(l)}\mathrm{Re}\int_{t_{n-1}}^{t_n}\int_\Omega
\mathrm{i}u_h^{(l-1)}\cdot\overline{v}_h
\,\mathrm{d}x\,\mathrm{d}t
-2\xi_{2,h}^{(l)}\mathrm{Re}\int_{t_{n-1}}^{t_n}\int_\Omega
\mathrm{i}\partial_x u_h^{(l-1)}
\cdot \partial_x \overline{v}_h\,\mathrm{d}x\,\mathrm{d}t
\nonumber\\
&\quad
+6\beta\xi_{2,h}^{(l)}\mathrm{Re}\int_{t_{n-1}}^{t_n}\int_\Omega
|u_h^{(l-1)}|^2\partial_xu_h^{(l-1)}
\cdot\overline{v}_h\,\mathrm{d}x\,\mathrm{d}t
\nonumber\\
&\quad
-3\beta^2\xi_{2,h}^{(l)}\mathrm{Re}\int_{t_{n-1}}^{t_n}\int_\Omega
\mathrm{i}|u_h^{(l-1)}|^4u_h^{(l-1)}
\cdot\overline{v}_h\,\mathrm{d}x\,\mathrm{d}t
\nonumber\\
&\quad
-2\alpha\xi_{2,h}^{(l)}\mathrm{Re}\int_{t_{n-1}}^{t_n}\int_\Omega
\mathrm{i}f(|u_h^{(l-1)}|^2)u_h^{(l-1)}
\cdot\overline{v}_h\,\mathrm{d}x\,\mathrm{d}t
\nonumber\\
&\quad
+\xi_{3,h}^{(l)}\mathrm{Re}\int_{t_{n-1}}^{t_n}\int_\Omega
\partial_xu_h^{(l-1)}\cdot\overline{v}_h
\,\mathrm{d}x\,\mathrm{d}t
-\beta\xi_{3,h}^{(l)}\mathrm{Re}\int_{t_{n-1}}^{t_n}\int_\Omega
\mathrm{i}|u_h^{(l-1)}|^2u_h^{(l-1)}
\cdot\overline{v}_h\,\mathrm{d}x\,\mathrm{d}t,
\quad
\forall v_h\in\mathbb{P}^{k-1}\otimes S_h,
\label{eqn:itfem_gssnls_d}\\
&u_h^{(l)}(t_{n-1})=u_h^{n-1}.
\label{eqn:itfem_gssnls_e}
\end{align}
\end{subequations}

\section{Numerical experiments } \label{sec:4}
In this section, we first examine the accuracy and structure-preserving properties of the proposed numerical methods. Then, we perform a plane-wave linearization analysis to obtain the relationship between the peak drift velocity and the self-steepening effect, and verify this relationship through numerical simulations. Finally, we employ the proposed structure-preserving numerical methods to investigate integrable turbulence and rogue wave phenomena in the SSNLSE under two types of random initial conditions. In particular, for the random initial data \eqref{random_2}, we examine how different parameters influence the emergence of extreme wave events and their statistical properties. Throughout this section, periodic boundary conditions are imposed,
and the initial value is approximated by the Lagrange interpolant
$u_h^0=I_hu_0$.	

\subsection{Convergence and structure-preservation tests}
In this subsection, we test the accuracy of the proposed schemes as well as their discrete conservation of mass, momentum, and energy for the SSNLSE \eqref{eqn:ssnls} with cubic nonlinearity and the GSSNLSE \eqref{eqn:gmnls} with logarithmic nonlinearity. We measure the errors in the $
L^\infty\left(\left[0, T\right]; L^2(\Omega)\right)$, $
L^\infty\left(\left[0, T\right]; L^\infty(\Omega)\right)$, and $
L^\infty\left(\left[0, T\right]; H^1(\Omega)\right)$ norms. 
\begin{example}[Accuracy test for the SSNLSE with a source term]\label{example_1}
	In this example, we test the convergence of the proposed method by
	adding a source term $g\left(x, t\right)$ to the right-hand side of
	\eqref{eqn:ssnls}. The exact solution is chosen as
	\[
	u\left(x,t\right)=R(x)e^{\mathrm{i} t},\qquad
	R(x)=\frac12\left(1+0.2\cos  \pi x+0.1 \mathrm{i} \sin(2\pi x)\right).
	\]
	We set
	\[
	\Omega=\left(-1,1\right),\qquad T=1,\qquad
	\alpha=-1,\qquad\beta=-0.07.
	\]
	The source term is obtained by substituting the exact solution into
	the equation, namely,
	\[
	g(x,t)=\left[R''-R-\alpha |R|^2R-\mathrm{i} \beta\left(2|R|^2R'+R^2\overline{R'}\right)\right]e^{\mathrm{i} t}
	\]
	Based on the above settings, we perform numerical experiments to verify the convergence rates. To decouple the spatial and temporal discretization errors, the parameter kept constant in each test is chosen to be sufficiently small, ensuring that its associated error does not affect the measurement of the convergence order with respect to the parameter being refined. We conduct the following tests:
	\begin{itemize}
		\item [i)] The first test is designed to examine the spatial convergence rates. To this end, we fix the temporal polynomial degree as $k=3$ and the time step as $\tau=1/100$. By varying the spatial mesh size $h=2/N_h$ with $N_h \in \{16,32,64,128,256\}$, we compute the errors for spatial polynomial degrees $p=1, 2,$ and $3$. As illustrated in Fig.\ref{fig:space_convergence_with_exact}, the numerical results exhibit the expected spatial convergence rates: the $H^1$-norm errors demonstrate $p$-th order accuracy, while the $L^2$-norm and $L^\infty$-norm errors both achieve $(p+1)$-th order accuracy. The error curves closely follow the reference slopes.
		
		\item [ii)] The second test is designed to examine the temporal convergence rates.
		With $p=3$ and the spatial mesh size $h=1/800$ fixed, we vary the time
		step size $\tau=1/N_\tau$ for $N_\tau\in\{4,6,9,14,21\}$ to evaluate
		the temporal convergence behavior for $k=1,2$, and $3$.
		As shown in Fig.\ref{fig:temporal_convergence_with_exact}, the numerical errors in the $L^2$, $L^\infty$,
		and $H^1$ norms generally decrease at a rate of
		$\mathcal{O}(\tau^{k+1})$, indicating that the proposed space-time
		FEM exhibits $(k+1)$-th order temporal convergence.
	\end{itemize}
	Since a source term is introduced in this example, it does not strictly represent the original model considered in this paper. The primary aim here is solely to examine the convergence of the numerical method.
\begin{figure}[H]
	\centering
	\includegraphics[width=0.32\linewidth]{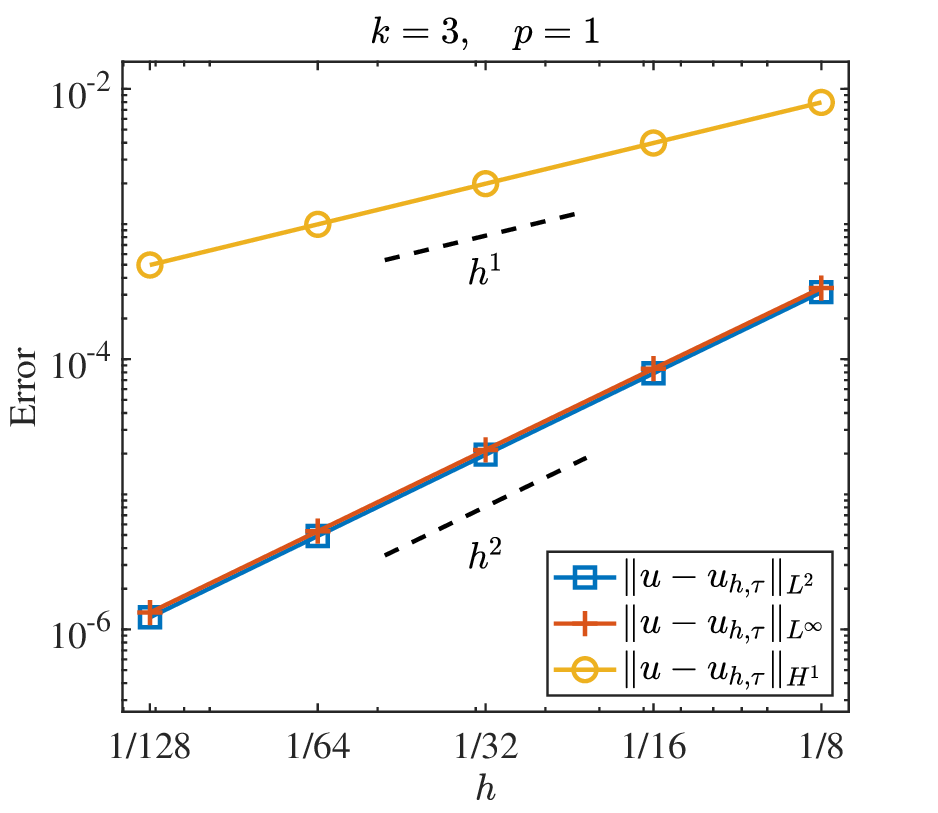}
	\includegraphics[width=0.32\linewidth]{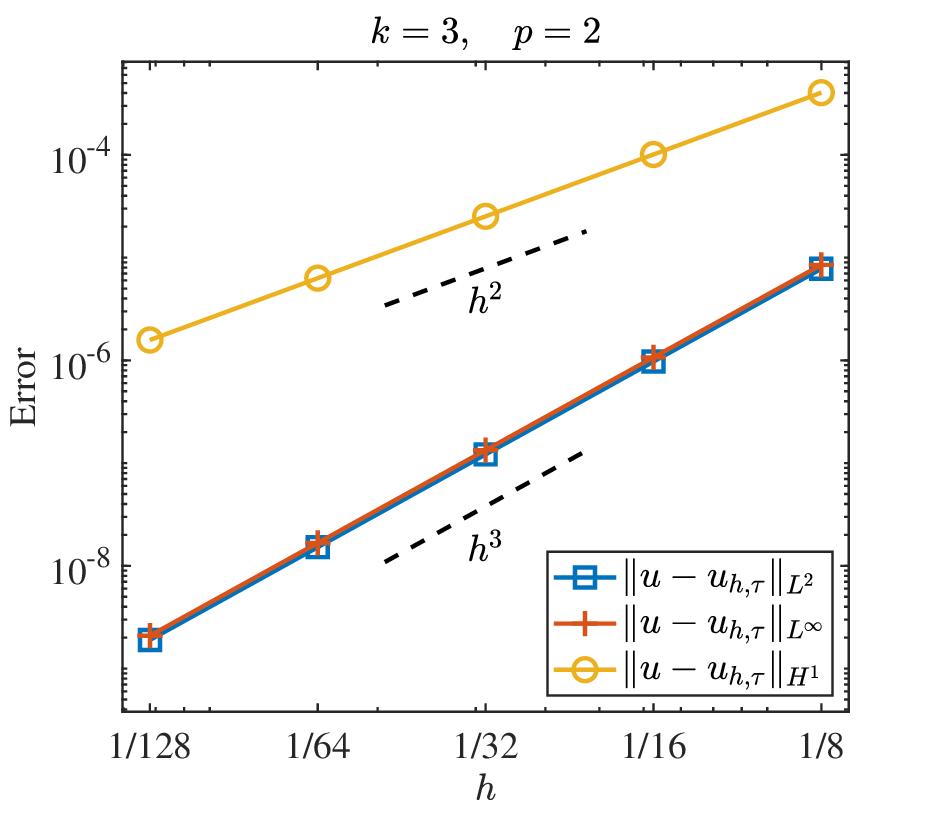}
	\includegraphics[width=0.32\linewidth]{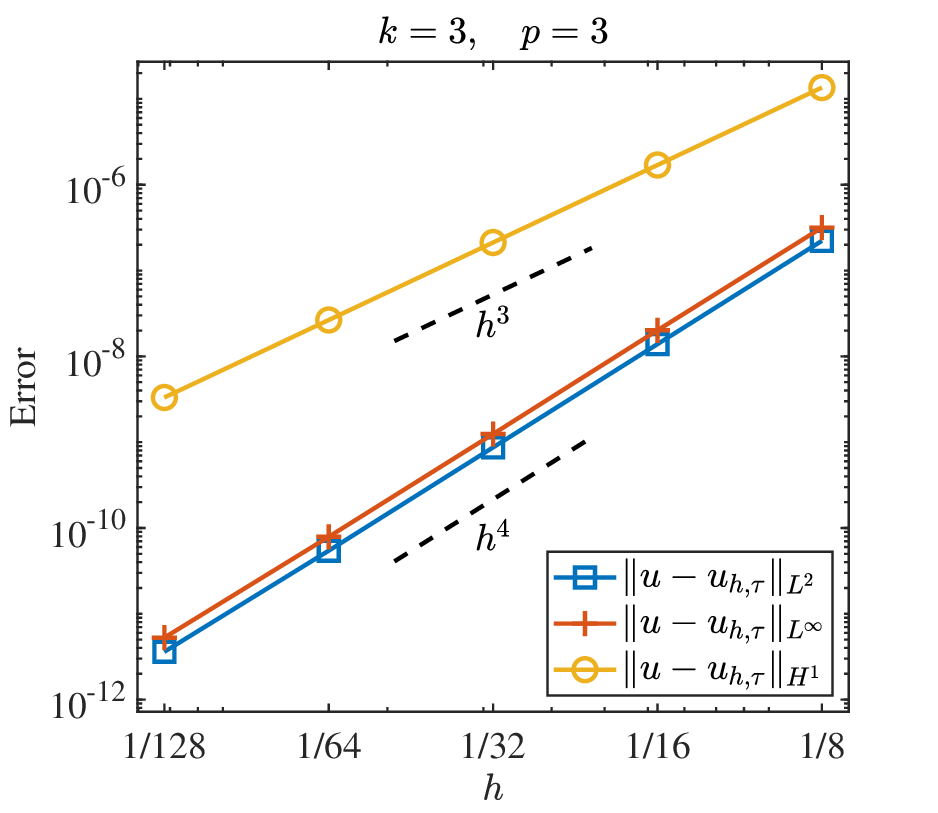}
	\caption{Error estimates and spatial convergence rates for $k=3$ and $p=1,2,3$ with source term. (Example 1)}
	\label{fig:space_convergence_with_exact}
\end{figure}
\begin{figure}[H]
	\centering
	\includegraphics[width=0.32\linewidth]{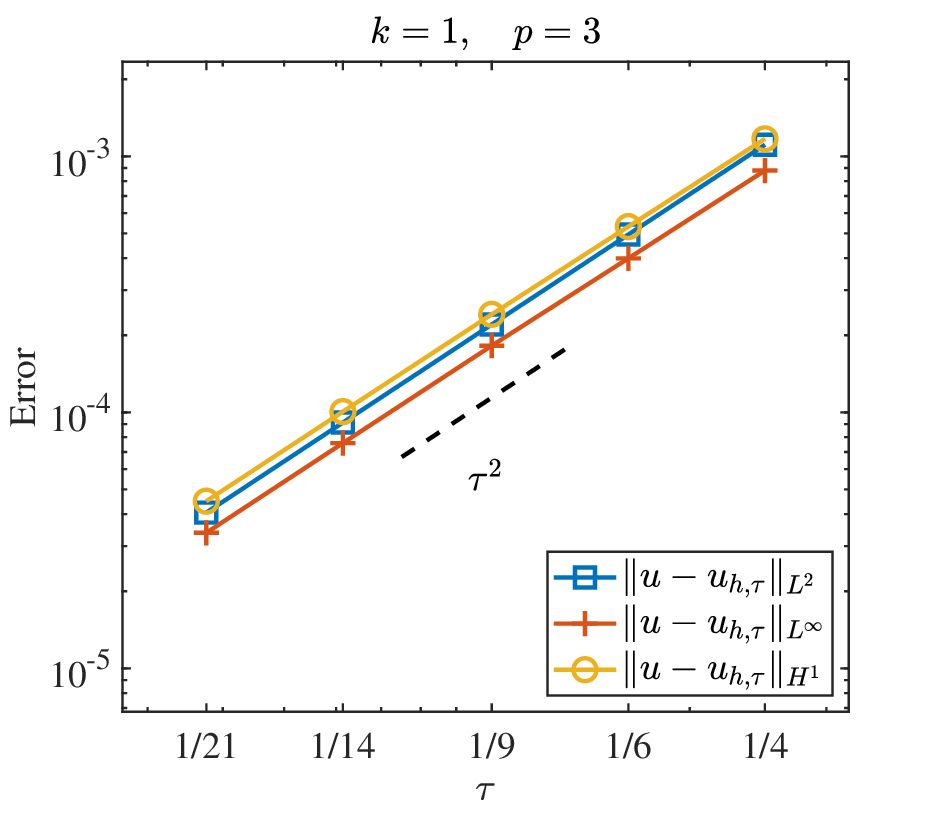}
	\includegraphics[width=0.32\linewidth]{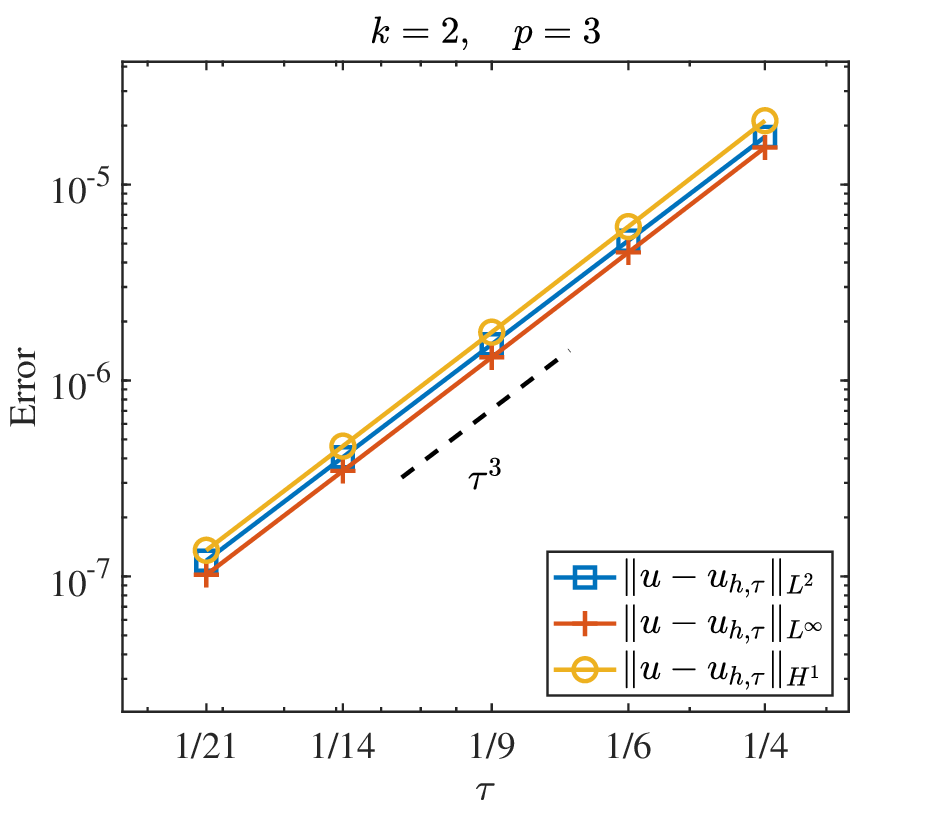}
	\includegraphics[width=0.32\linewidth]{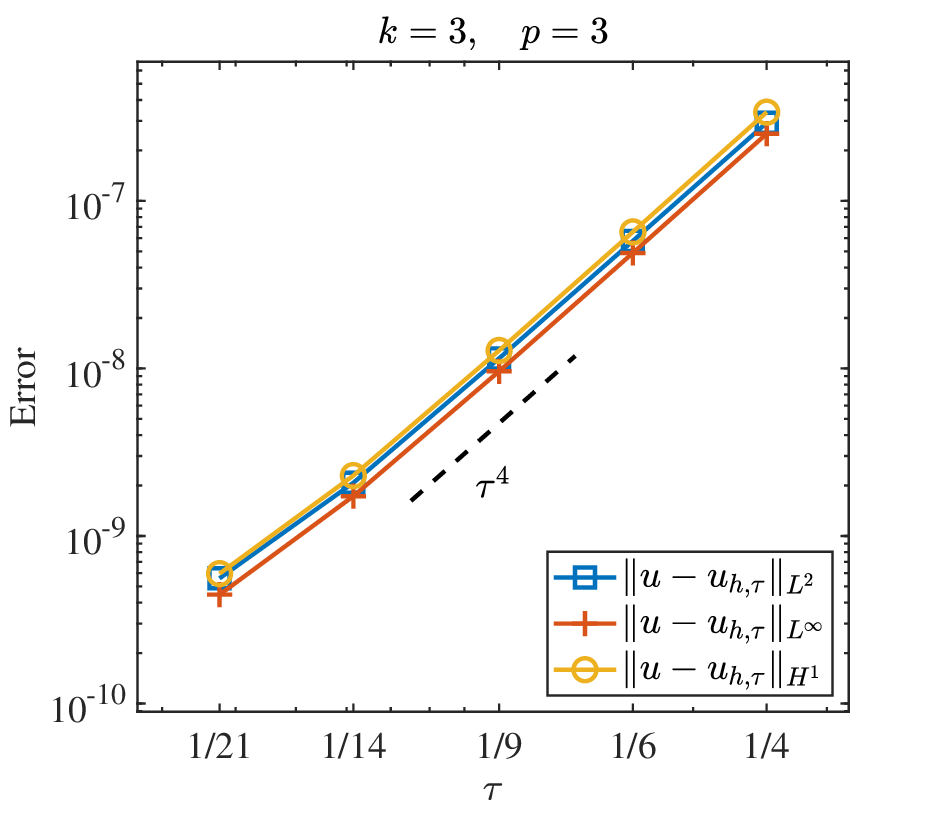}
	\caption{Error estimates and temporal convergence rates for $p=3$ and $k=1,2,3$ with source term. (Example 1)}
	\label{fig:temporal_convergence_with_exact}
\end{figure}
\end{example}

\begin{figure}[H]
	\centering
	\includegraphics[width=0.32\linewidth]{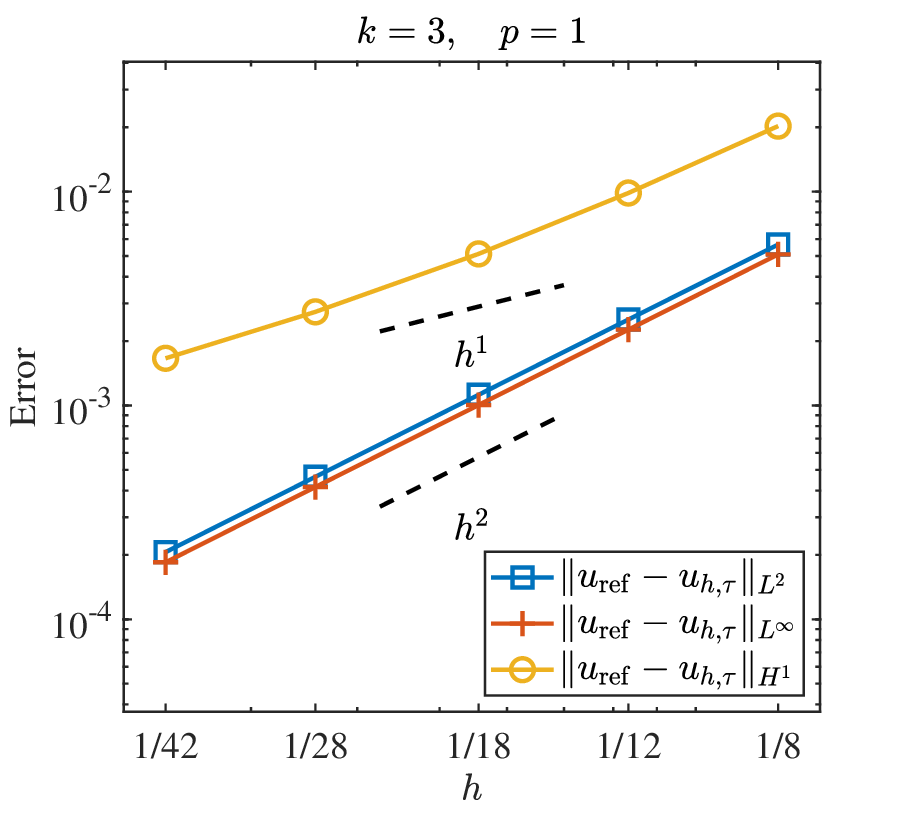}
	\includegraphics[width=0.32\linewidth]{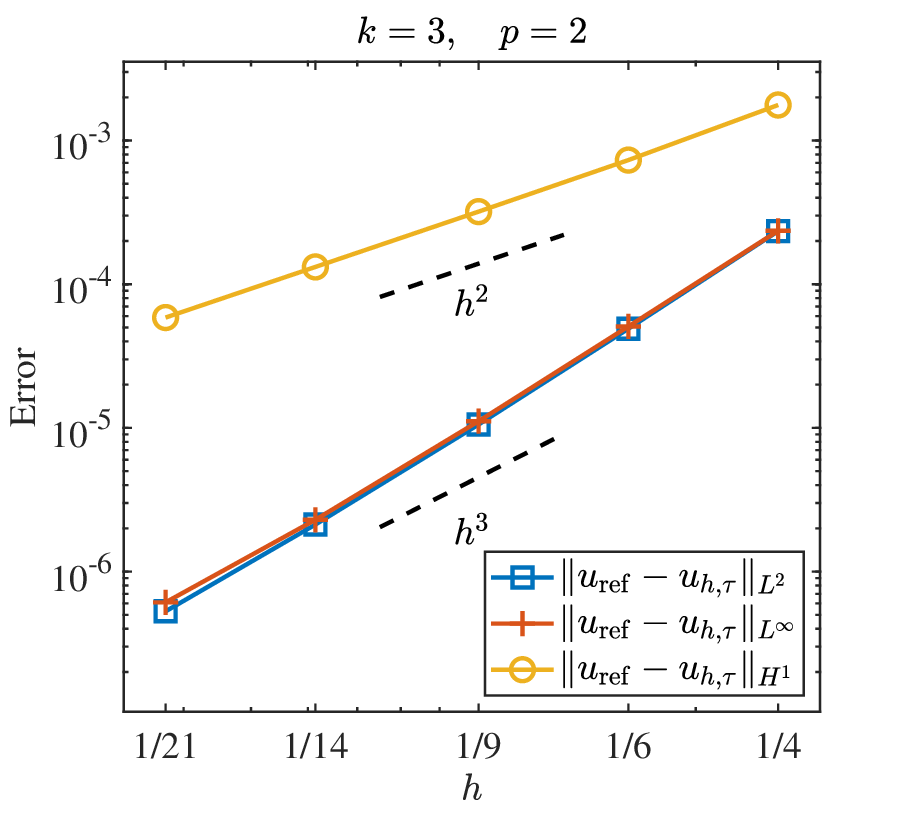}
	\includegraphics[width=0.32\linewidth]{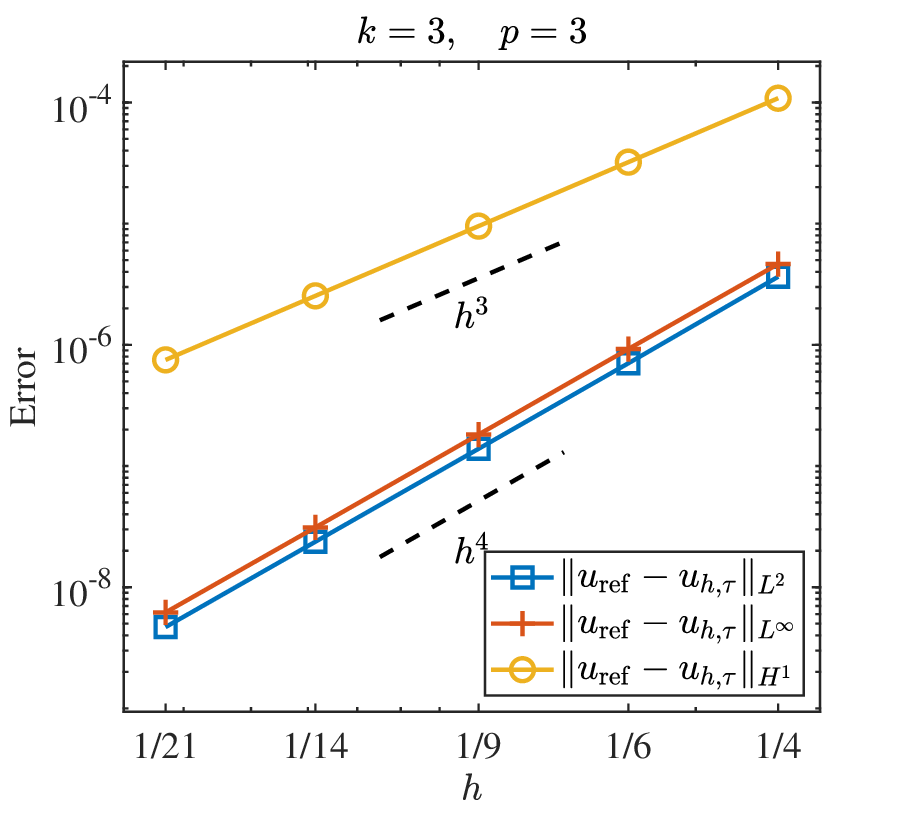}
	\caption{Error estimates and spatial convergence rates for $k=3$
		and $p=1,2,3$. (Example 2)}
	\label{fig:space_convergence_without_source}
\end{figure}	
\begin{figure}[H]
	\centering
	\includegraphics[width=0.32\linewidth]{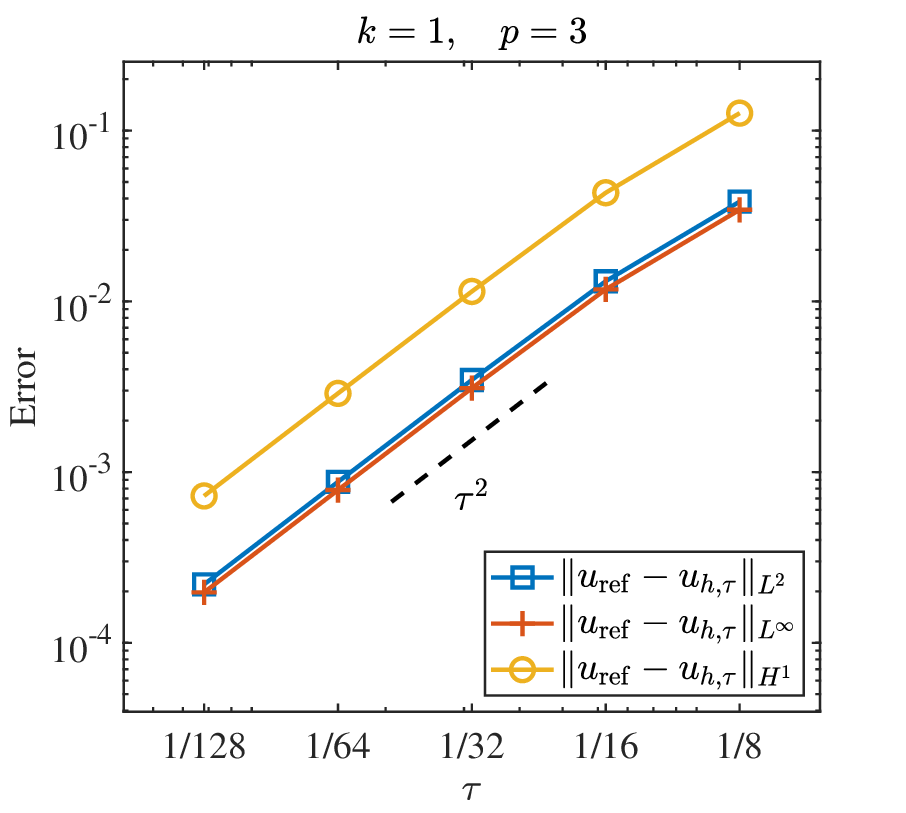}
	\includegraphics[width=0.32\linewidth]{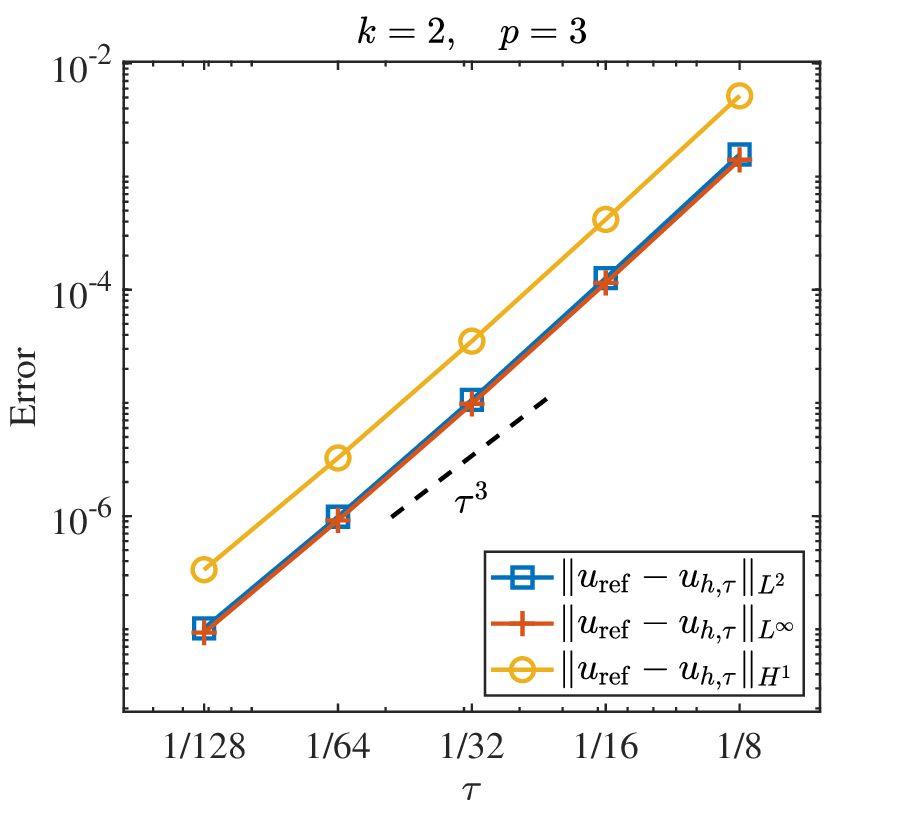}
	\includegraphics[width=0.32\linewidth]{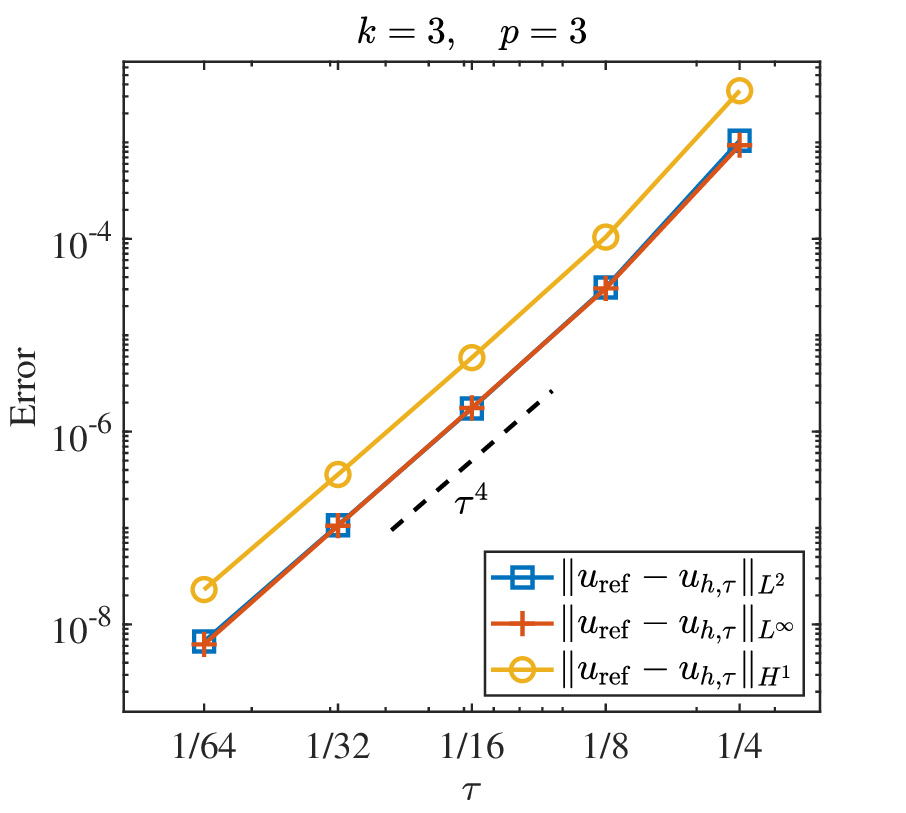}
	\caption{Error estimates and temporal convergence rates for $p=3$
		and $k=1,2,3$. (Example 2)}
	\label{fig:temporal_convergence_without_source}
\end{figure}

\begin{example}[Accuracy and structure-preservation tests for the SSNLSE]\label{example_2}
In this example, we consider the SSNLSE~\eqref{eqn:ssnls} with the initial condition
	\[
	u_0(x)=0.1\left[1+0.2\cos(\pi x)
	+0.1\mathrm{i}\sin(2\pi x)\right].
	\]
The computational domain and parameters are chosen as
	\[
	\Omega=(-1,1),\qquad \alpha=-1,\qquad \beta=-0.07.
	\]
A numerical solution computed with a sufficiently fine
discretization in both space and time is taken as the
reference solution $u_{\mathrm{ref}}$. The errors are evaluated using the same norms as in Example~\ref{example_1}. For the convergence tests, we take $T=1$ and conduct the following experiments:
	
	\begin{itemize}
		\item[i)] The first test examines the spatial convergence rates.
		We fix $k=3$ and $\tau=1/100$, and vary the spatial mesh size
		$h=2/N_h$ with $N_h \in\{16,24,36,56,84\}$ for $p=1$ and
		$N_h \in \{8,12,18,28,42\}$ for $p=2,3.$
		Fig.\ref{fig:space_convergence_without_source} presents the
		numerical errors together with the reference slopes.
		The results are consistent with spatial convergence of order $p$
		in the $H^1$-norm and order $p+1$ in the $L^2$- and
		$L^\infty$-norms.
		
		\item[ii)] The second test examines the temporal convergence rates.
		We fix $p=3$ and $h = 1/100$, and choose
		$
		N_{\tau}\in\{8,16,32,64,128\} 
		$
		for $k=1,2$
		and
		$
		N_{\tau}\in\{4,8,16,32,64\}   
		$
		for $ k=3.$
		As shown in Fig.\ref{fig:temporal_convergence_without_source},
		the errors decrease under temporal refinement and are consistent
		with the reference order $k+1$ in all three norms.
		In particular, the tests for $k=1,2,3$ support second-, third-,
		and fourth-order temporal accuracy, respectively.
	\end{itemize}
	
	\begin{figure}[H]
		\centering
		\includegraphics[width=0.32\linewidth]{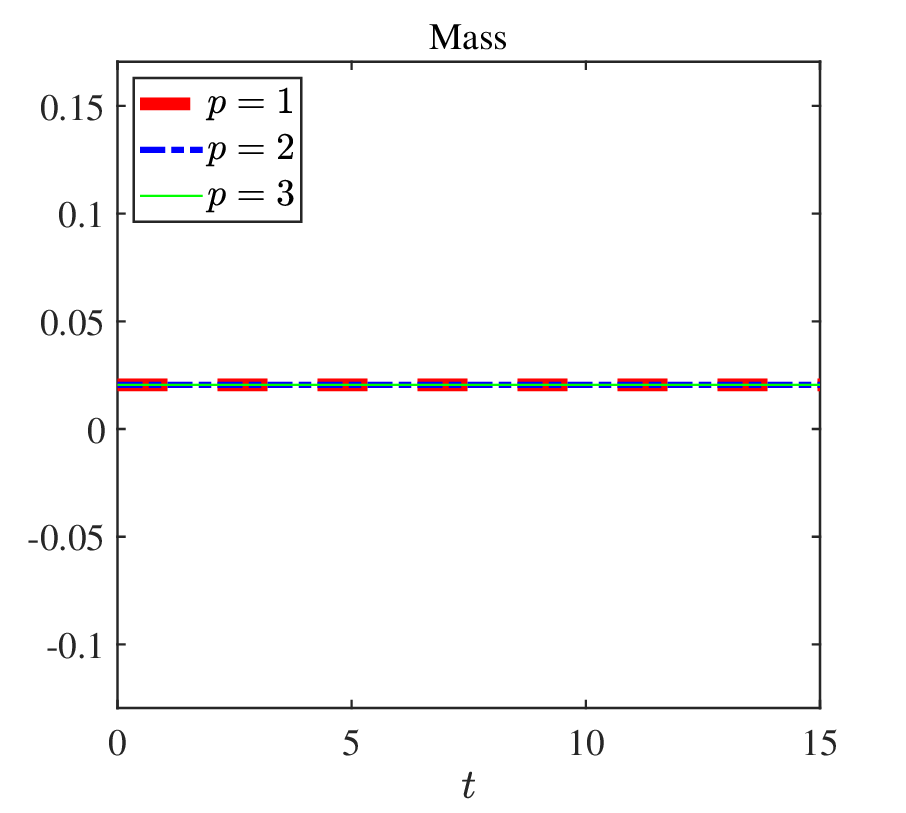}\hfill
		\includegraphics[width=0.32\linewidth]{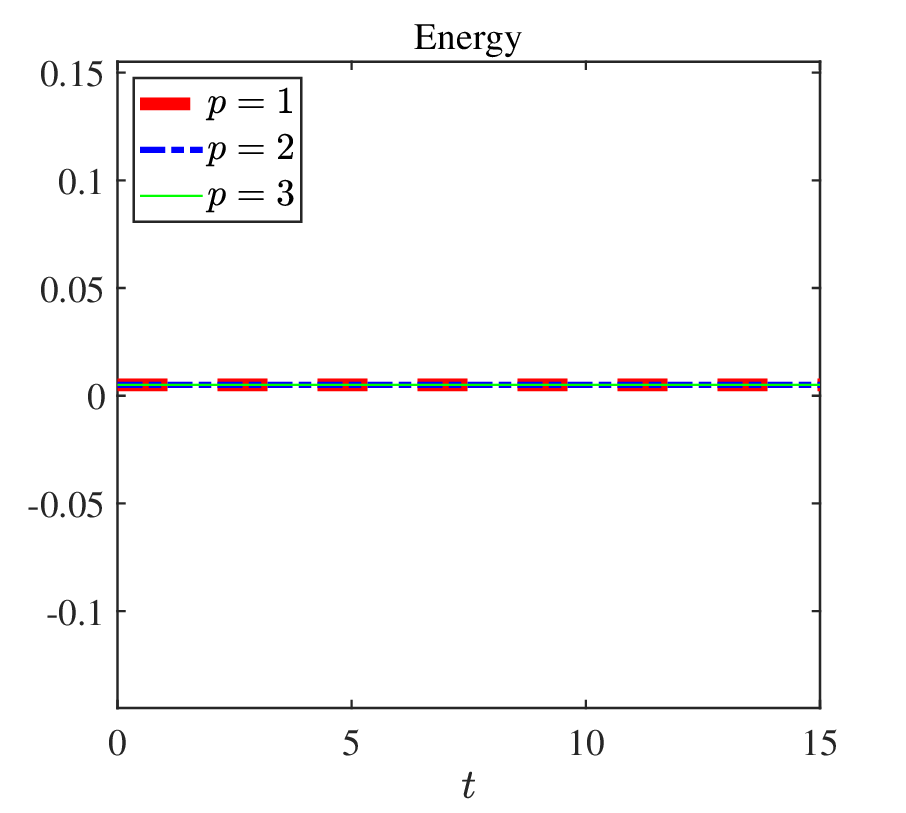}\hfill
		\includegraphics[width=0.32\linewidth]{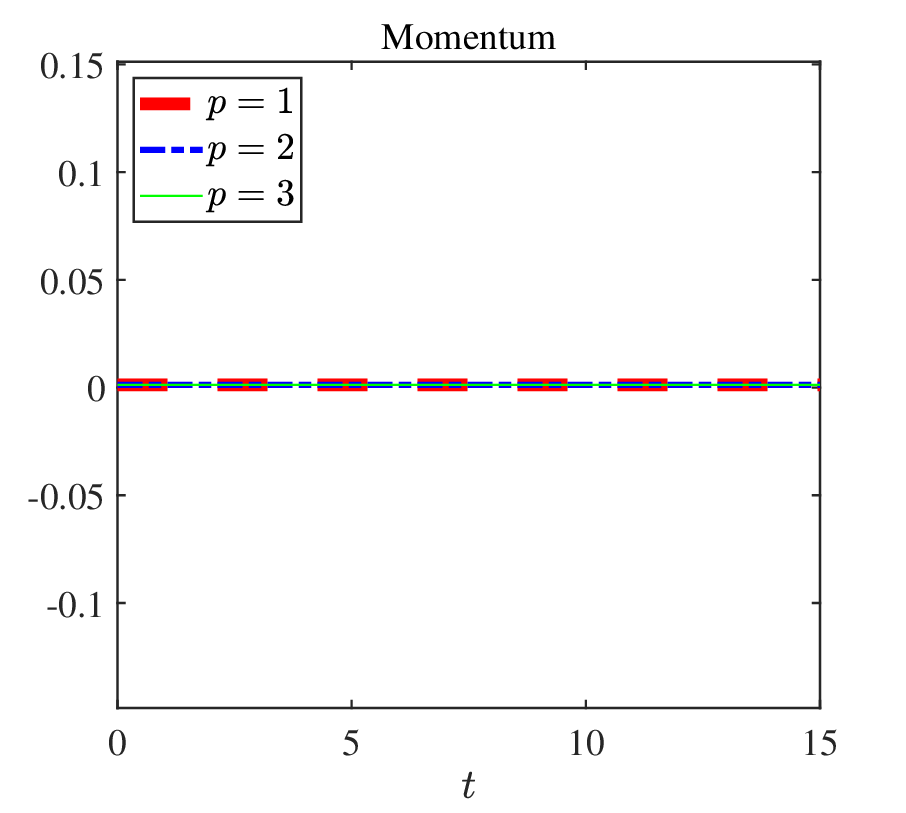}\par
		
		\smallskip
		
		\includegraphics[width=0.32\linewidth]{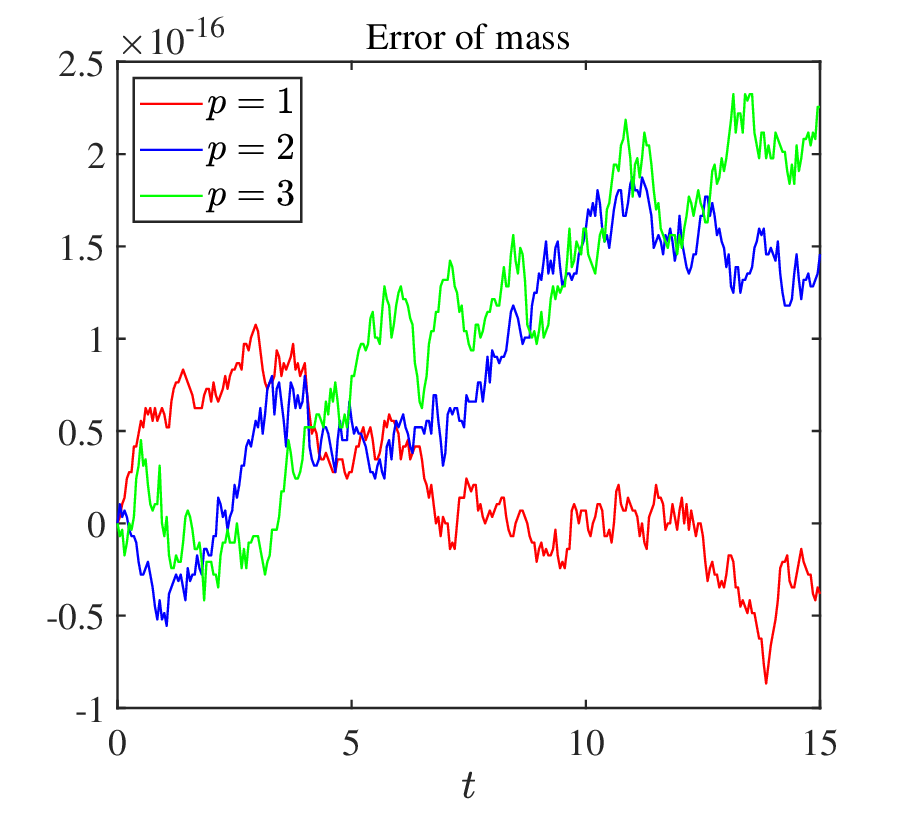} \hfill
		\includegraphics[width=0.32\linewidth]{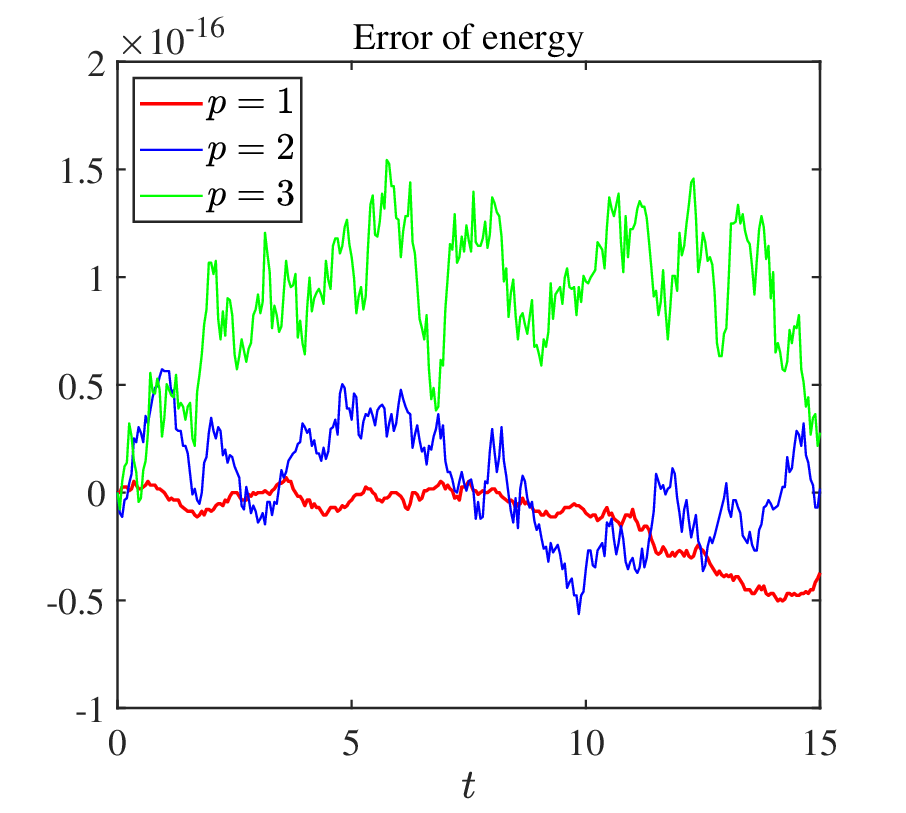} \hfill
		\includegraphics[width=0.32\linewidth]{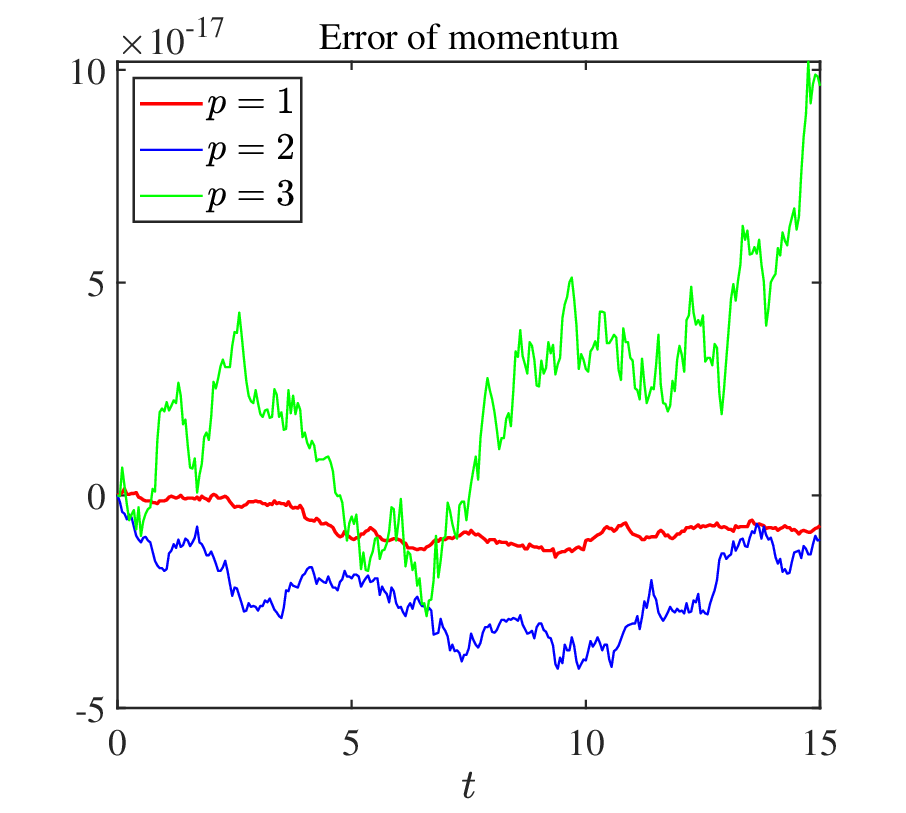}
		\caption{Discrete mass, energy, and momentum (top, left to right) for
			$k=3$ and $p=1,2,3$.
			The bottom row gives the signed deviations from the initial value of each run. (Example 2)}
		\label{fig:conserved_quantities_and_error_p_without_source_lg2}
	\end{figure}
	
	\begin{figure}[H]
		\centering
		\includegraphics[width=0.32\linewidth]{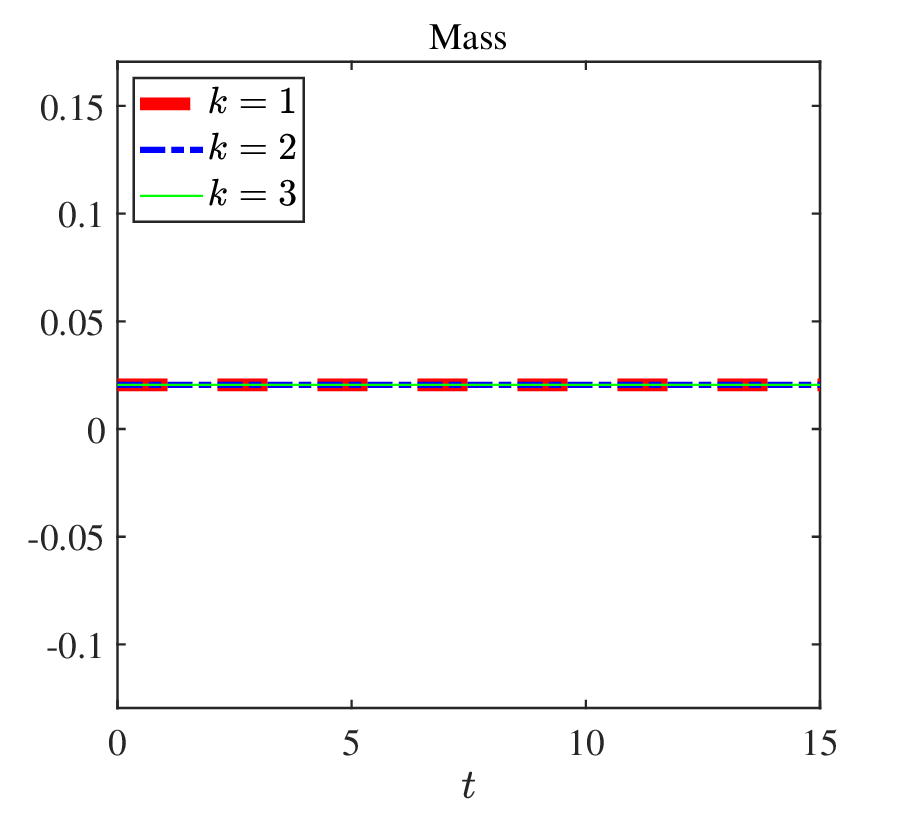} \hfill
		\includegraphics[width=0.32\linewidth]{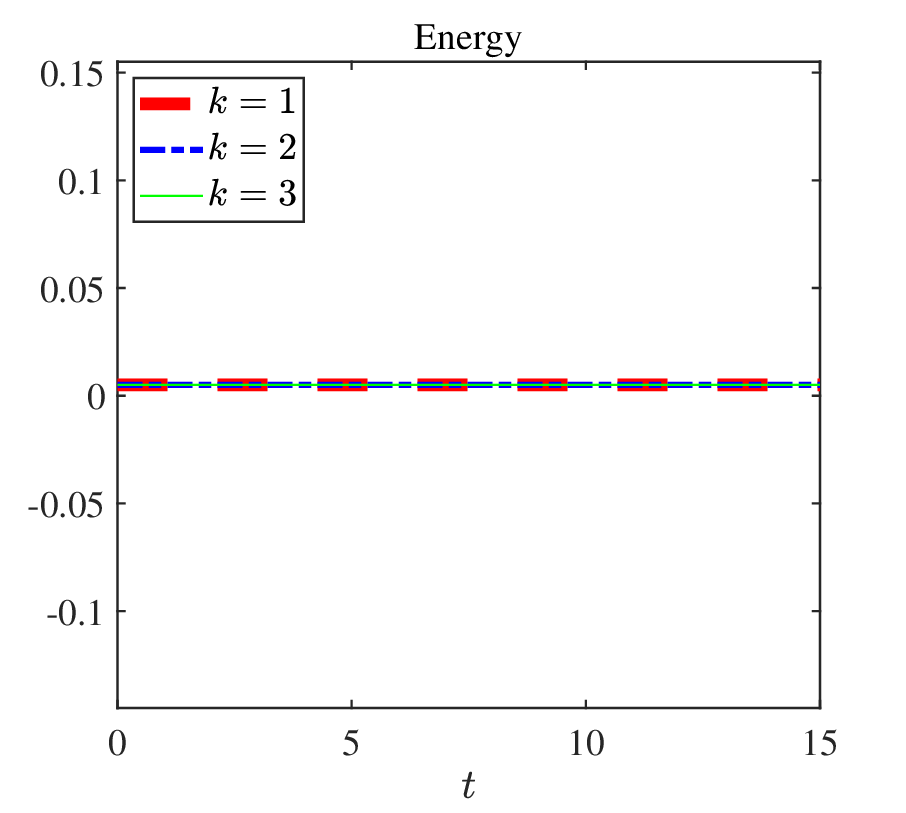} \hfill
		\includegraphics[width=0.32\linewidth]{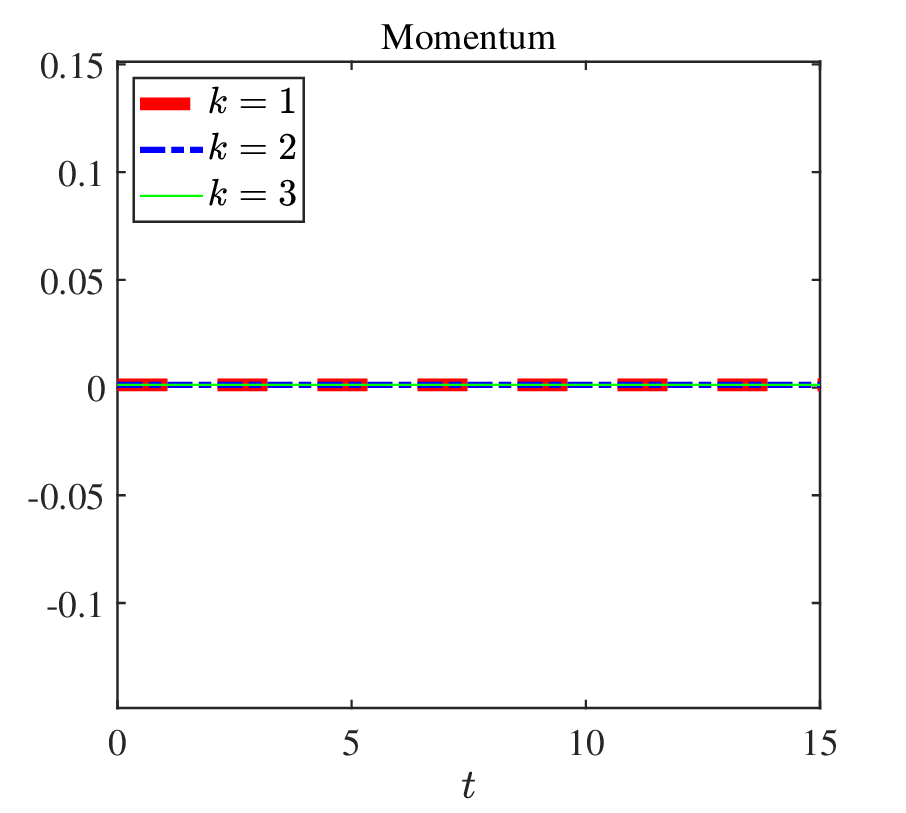} \par
		\smallskip
		\includegraphics[width=0.32\linewidth]{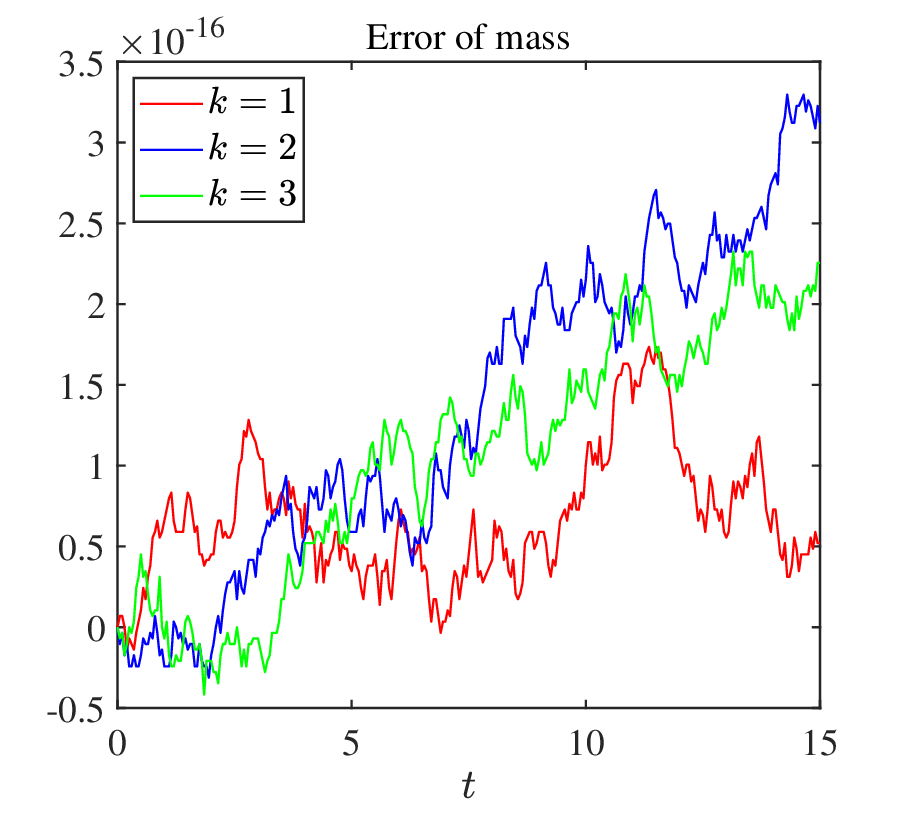} \hfill
		\includegraphics[width=0.32\linewidth]{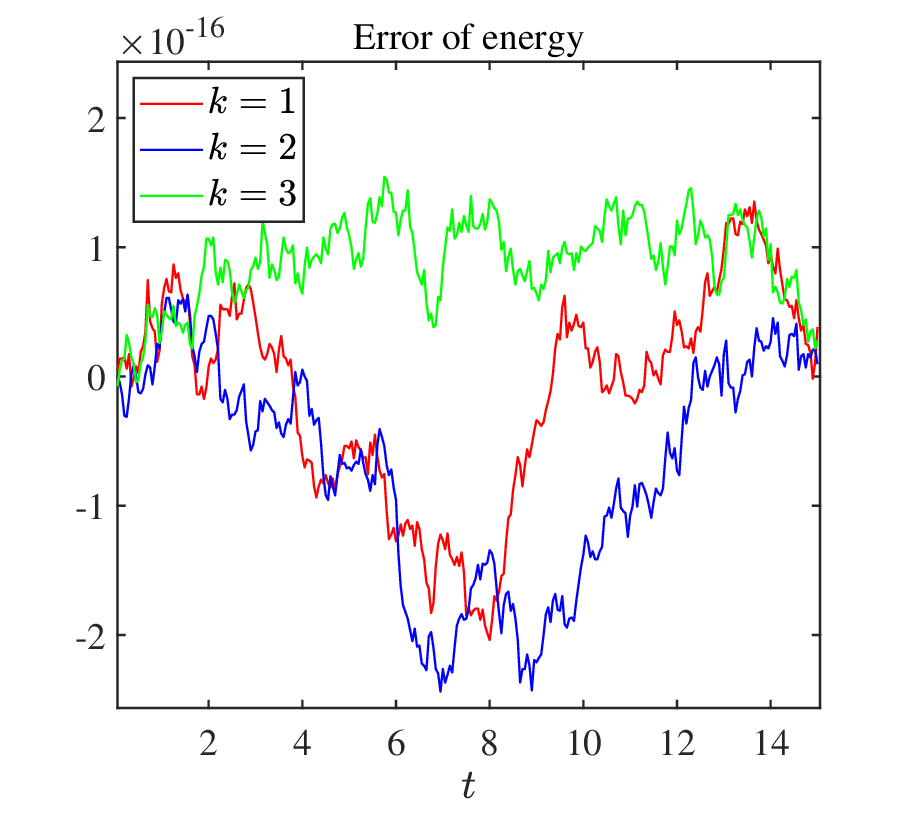} \hfill
		\includegraphics[width=0.32\linewidth]{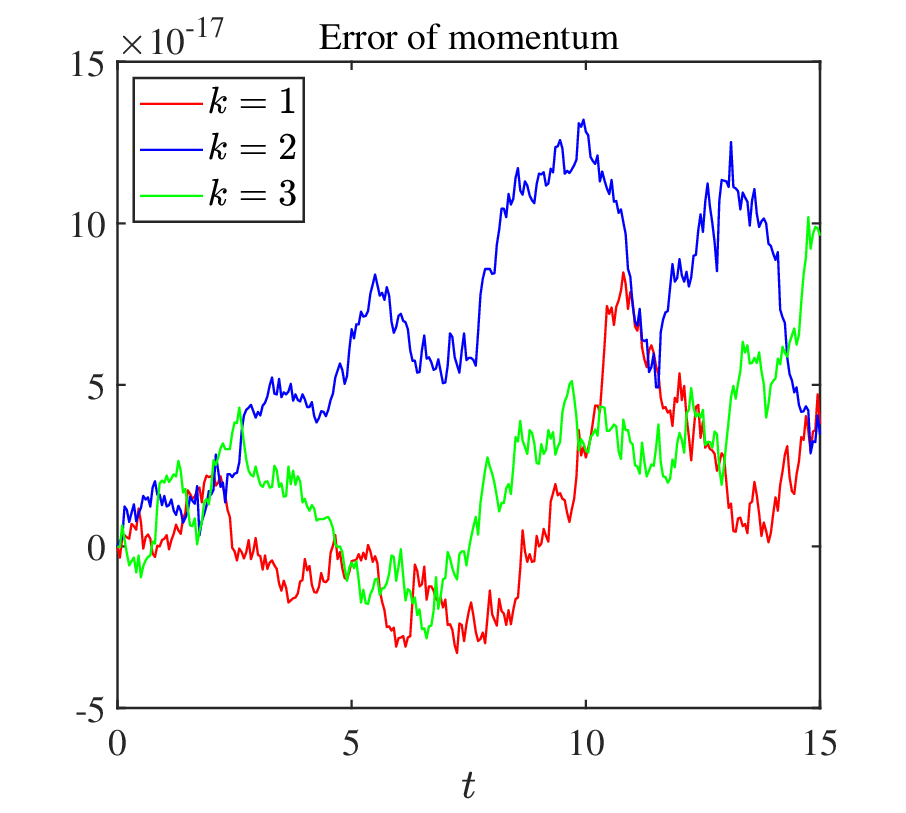}
		\caption{Discrete mass, energy, and momentum (top, left to right) for
			$p=3$ and $k=1,2,3$.
			The bottom row gives the signed deviations from the initial value of each run. (Example 2)}
		\label{fig:conserved_quantities_and_error_k_without_source_lg2}
	\end{figure}
	
	We next examine the conservation of mass, energy, and momentum.
	For these tests, we extend the final time to $T=15$ and take
	$h = 10^{-2}$ and $\tau=1/20$.
	We compare $k=1,2,3$ with $p=3$ fixed, and $p=1,2,3$ with $k=3$
	fixed. At each time level $t_n$, we compute
	\[
	M_h^n=M[u_h^n],\qquad E_h^n=E[u_h^n],\qquad P_h^n=P[u_h^n],
	\]
	and define the corresponding conservation errors by
	\[
	\Delta M_h^n=M_h^n-M_h^0,\qquad
	\Delta E_h^n=E_h^n-E_h^0,\qquad
	\Delta P_h^n=P_h^n-P_h^0.
	\]
	Each error is measured relative to the discrete initial value of
	the corresponding computation.
	The first line of Figs.\ref{fig:conserved_quantities_and_error_p_without_source_lg2} and \ref{fig:conserved_quantities_and_error_k_without_source_lg2} demonstrate the evolution of the three discrete conserved quantities for $k=3$ with $p=1,2,3$, and $p=3$ with $k=1,2,3$. As observed, all curves remain extremely close to their initial values throughout the computation.
	Furthermore, the second line of Figs.\ref{fig:conserved_quantities_and_error_p_without_source_lg2} and \ref{fig:conserved_quantities_and_error_k_without_source_lg2} display the corresponding conservation errors for different spatial and temporal polynomial degrees, respectively. Specifically, the mass and energy errors remain at the level of $10^{-16}$, whereas the momentum errors are bounded by $10^{-17}$. Such behavior is fully consistent with the discrete conservation properties of the proposed method.
\end{example}

\begin{figure}[H]
	\centering
	\includegraphics[width=0.33\linewidth]{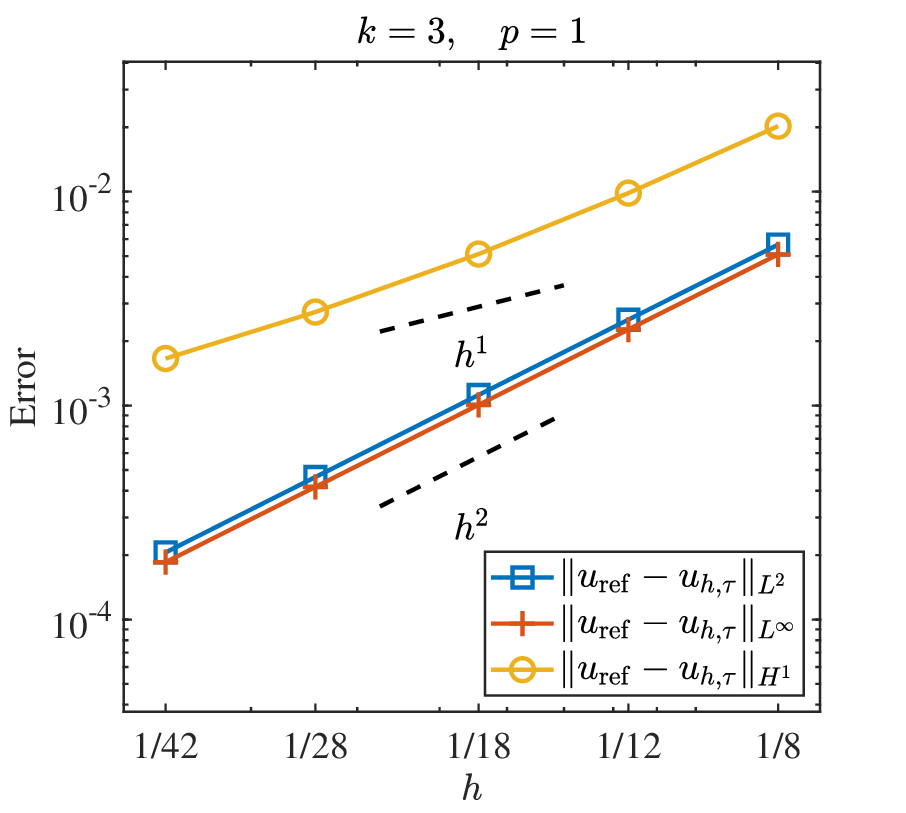}%
	\includegraphics[width=0.33\linewidth]{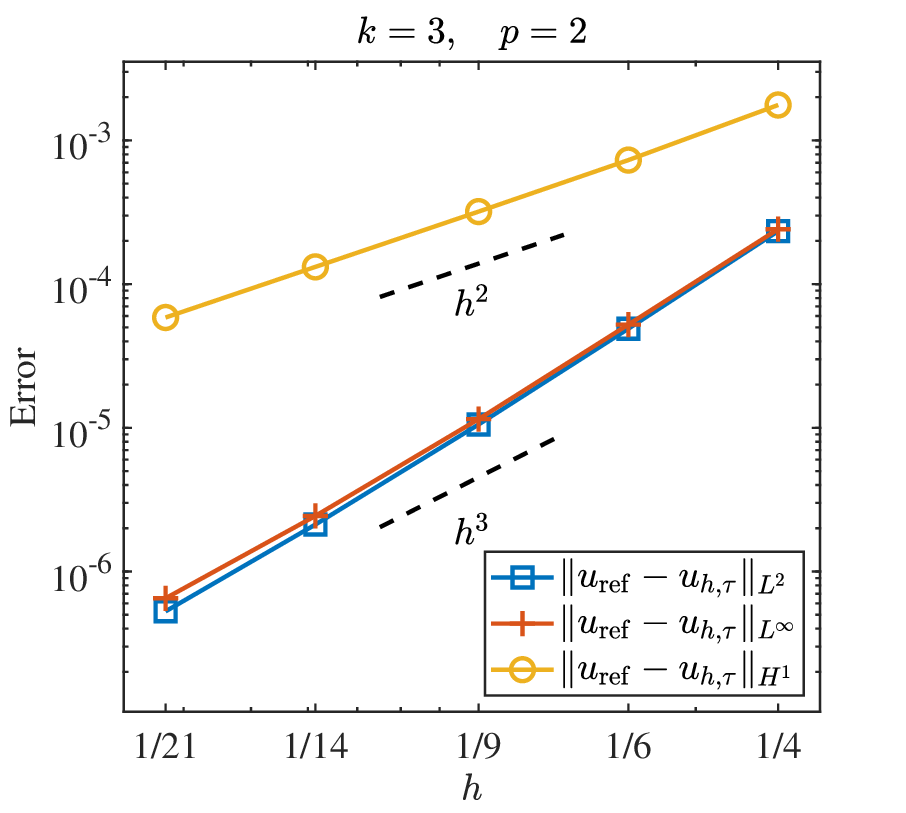}%
	\includegraphics[width=0.33\linewidth]{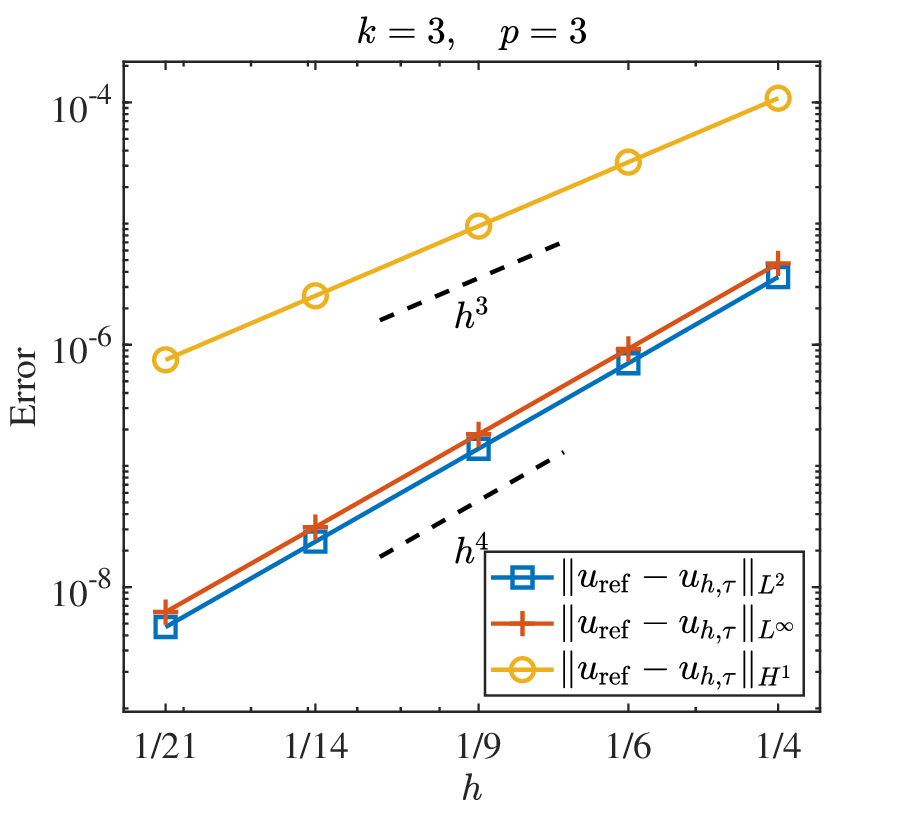}
	\caption{Error estimates and spatial convergence rates for $k=3$ and $p=1,2,3$. (Example 3)}
	\label{fig:lg3_space_convergence}
\end{figure}
\begin{figure}[H]
	\centering
	\includegraphics[width=0.33\linewidth]{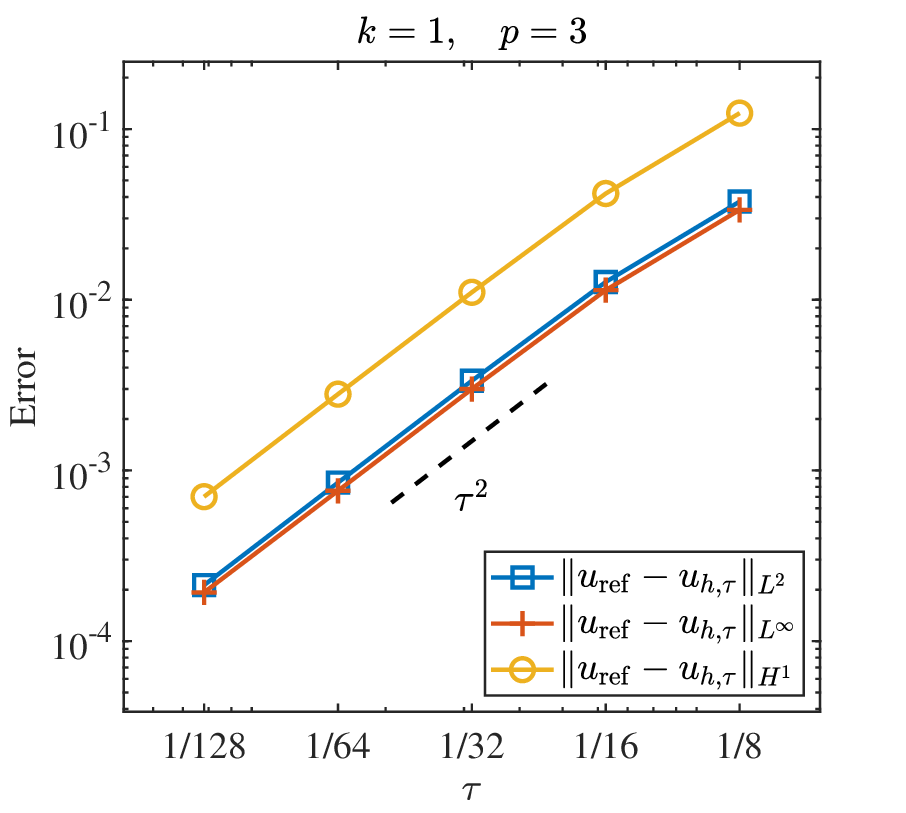}%
	\includegraphics[width=0.33\linewidth]{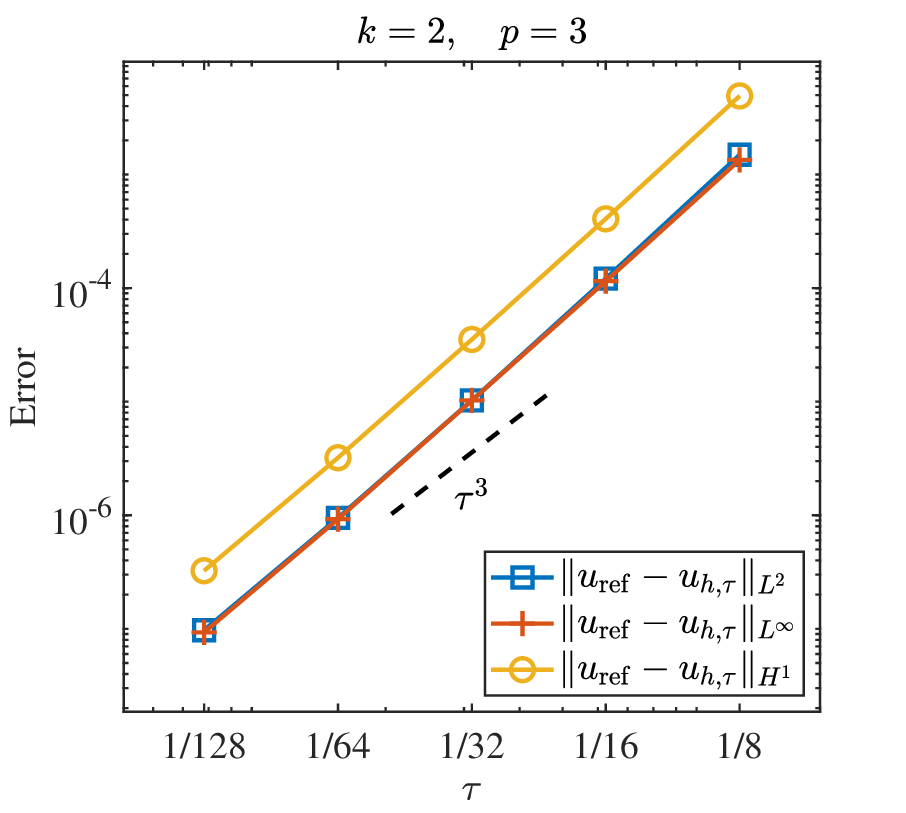}%
	\includegraphics[width=0.33\linewidth]{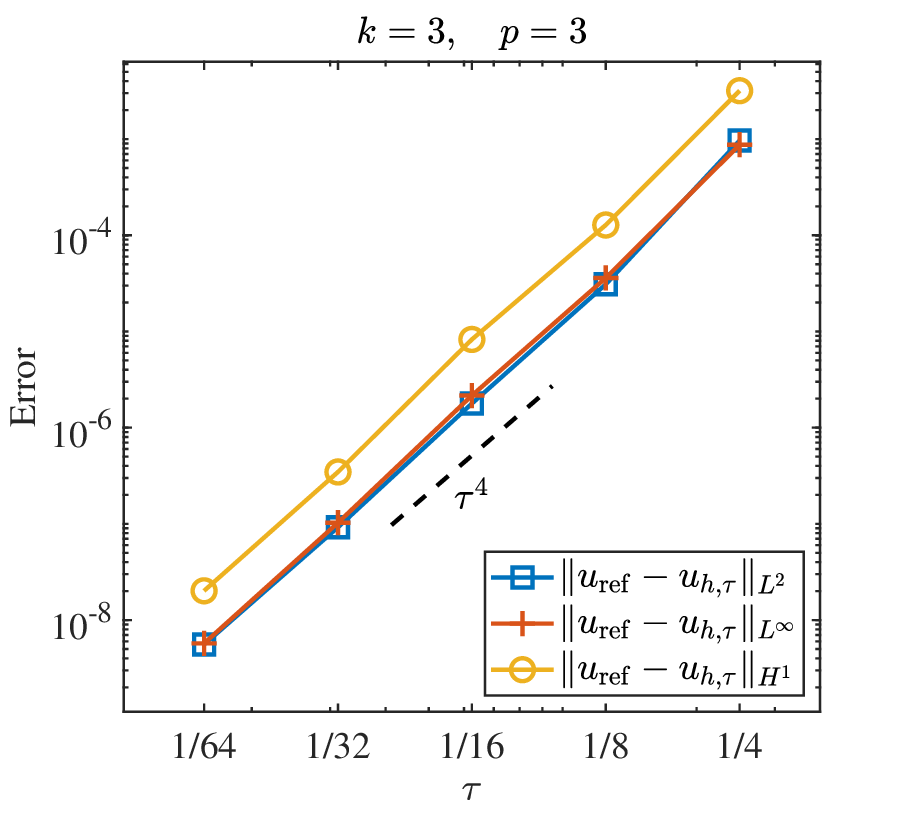}
	\caption{Error estimates and temporal convergence rates for $p=3$ and $k=1,2,3$. (Example 3)}
	\label{fig:lg3_time_convergence}
\end{figure}

\begin{example}
	[Accuracy and structure-preservation tests for the GSSNLSE]\label{example_3}
	In this example, we examine the convergence and structure-preserving properties of the proposed method for the GSSNLSE \eqref{eqn:gmnls}. We choose the logarithmic nonlinearity 
	\[
	f(s)=s\ln s.
	\]
	The corresponding primitive is
	\[
	F(s)=\int_0^s f(r)\,\mathrm{d}r
	=\frac12s^2\ln s-\frac14s^2.
	\]
	Thus, the energy functional becomes
	\begin{align}
		E[u]=\int_{\Omega}\left[
		\left|\partial_xu \right|^2
		+\frac32\beta\operatorname{Im}
		\left(|u|^2u\partial_x\overline{u}\right)
		+\frac12\beta^2|u|^6 + \frac{\alpha}{2}|u|^4\ln\left(|u|^2\right)
		-\frac{\alpha}{4}|u|^4
		\right]\,\mathrm{d}x.
		\label{eq:lg3_energy}
	\end{align}
	Here, the logarithmic terms at zero are defined by continuity. The mass and momentum functionals remain as defined in \eqref{eqn:gmass} and \eqref{eqn:gmomentum}, respectively.
	
	The initial condition $u_0$, the computational domain $\Omega$,
	the parameters $\alpha$ and $\beta$, and the final time $T$ are
	the same as those specified in Example~\ref{example_2}.
	To decouple the spatial and temporal discretization errors,
	the parameter kept constant in each test is chosen to be
	sufficiently small, ensuring that its associated error does not
	affect the measurement of the convergence order with respect
	to the parameter being refined.
	We conduct the following convergence tests:
	\begin{itemize}
		\item [i)] The first test examines the spatial convergence rates. 
		We fix $k=3$ and $\tau=1/100$, and vary the spatial mesh size $h=2/N_h$ with $N_h\in\{16, 24, 36, 56, 84\}$ for $p =1$ and $N_h\in\{8, 12, 18, 28, 42\}$ for $p=2,3$. 
		Fig.\ref{fig:lg3_space_convergence} presents the numerical errors together with the reference slopes. The $H^1$-norm errors demonstrate $p$-th order accuracy, while the $L^2$-norm and $L^\infty$-norm errors both achieve $(p+1)$-th order accuracy. The error curves closely follow the reference slopes.
		\item [ii)] The second test examines the temporal convergence rates. 
		With $p=3$ and a sufficiently fine spatial mesh $h = 1/100$ fixed, we choose $N_{\tau}\in\{8,16,32,64,128\}$ for $k=1,2$, and $N_{\tau}\in\{4,8,16,32,64\}$ for $k=3$, to evaluate the temporal convergence behavior. 
		As shown in Fig.\ref{fig:lg3_time_convergence}, the numerical errors in all three norms decrease at a rate proportional to $\tau^{k+1}$. In particular, the tests for $k=1,2,3$ exhibit second-, third-, and fourth-order temporal accuracy, respectively.
	\end{itemize}
	
	\begin{figure}[H]
		\centering
		\includegraphics[width=0.32\linewidth]{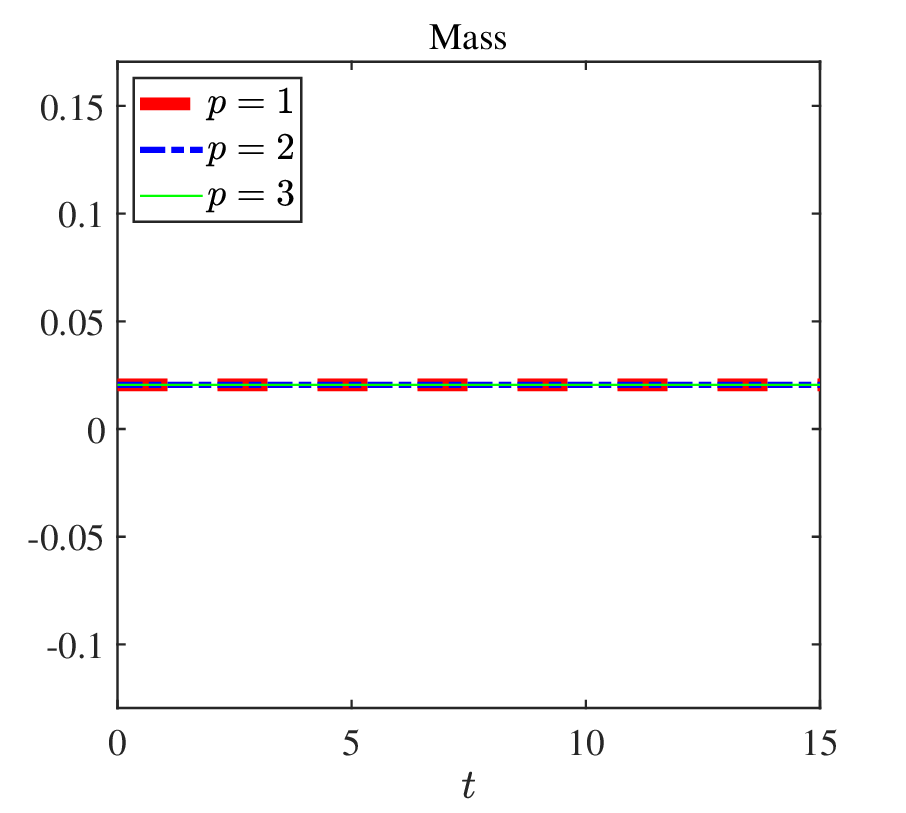}  \hfill
		\includegraphics[width=0.32\linewidth]{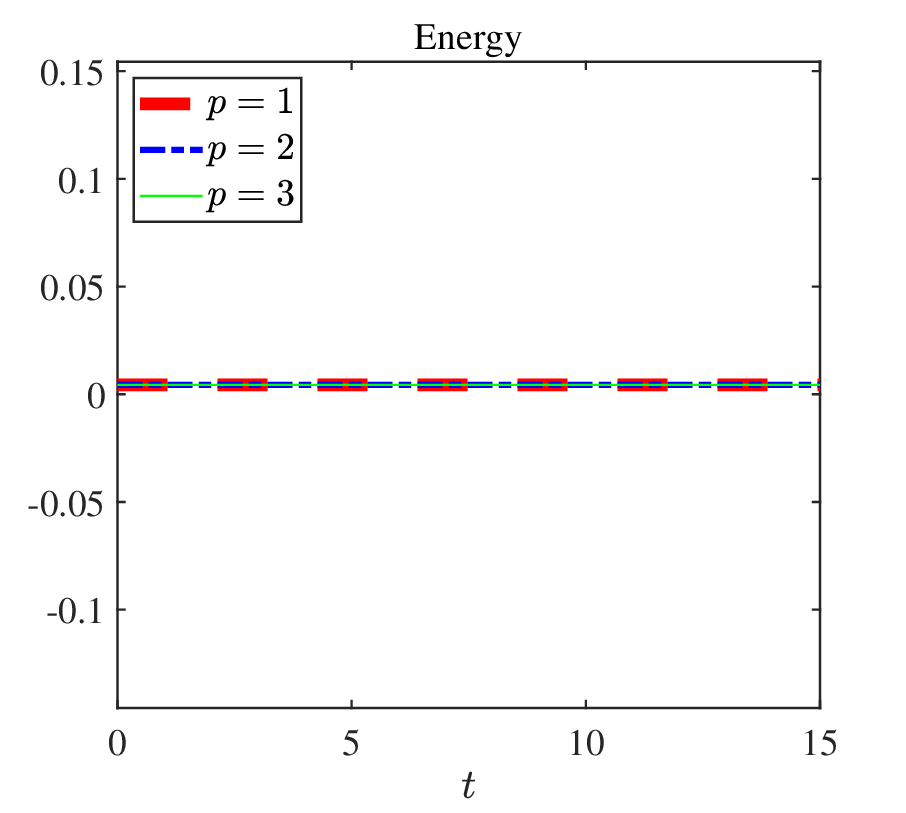} \hfill
		\includegraphics[width=0.32\linewidth]{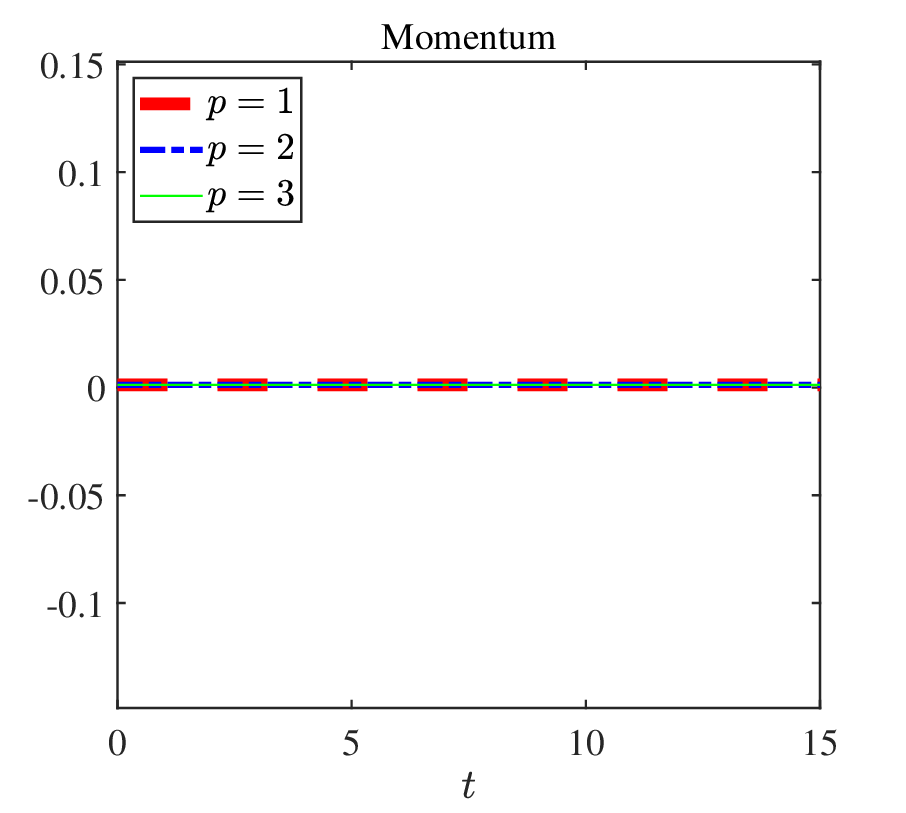} \par
		\smallskip
		\includegraphics[width=0.32\linewidth]{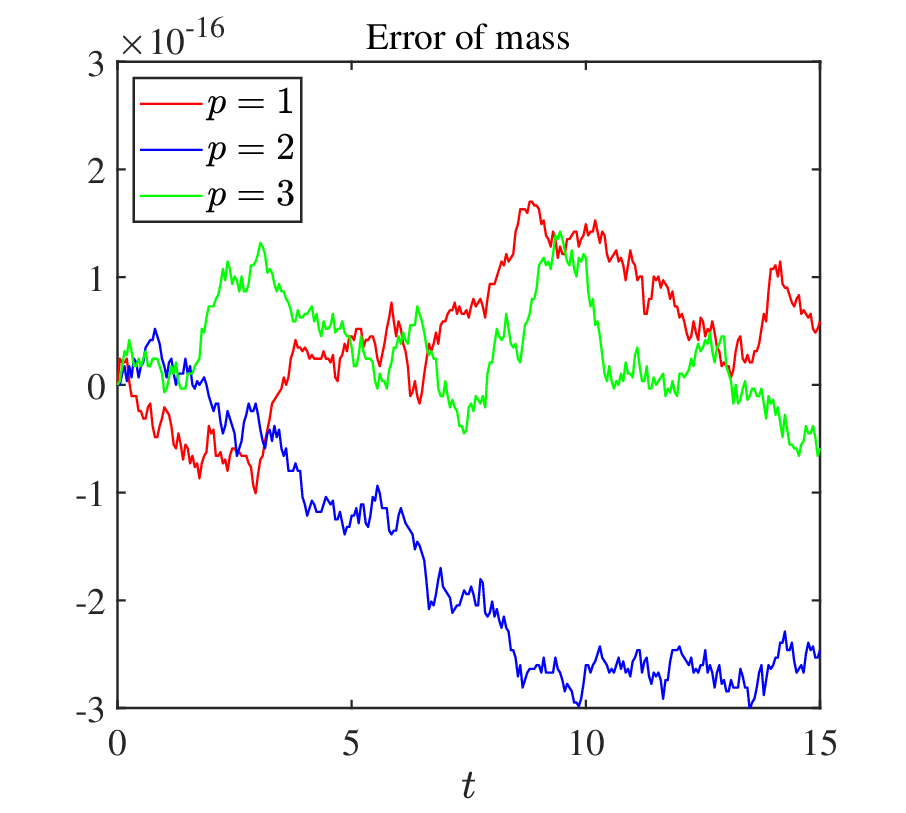} \hfill
		\includegraphics[width=0.32\linewidth]{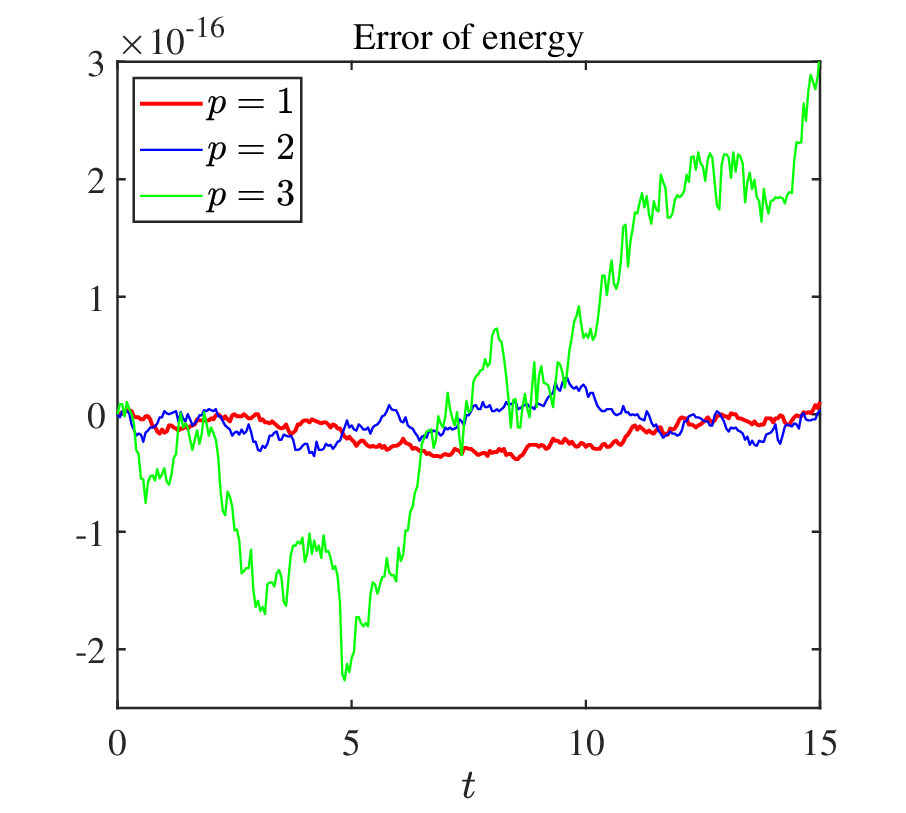} \hfill
		\includegraphics[width=0.32\linewidth]{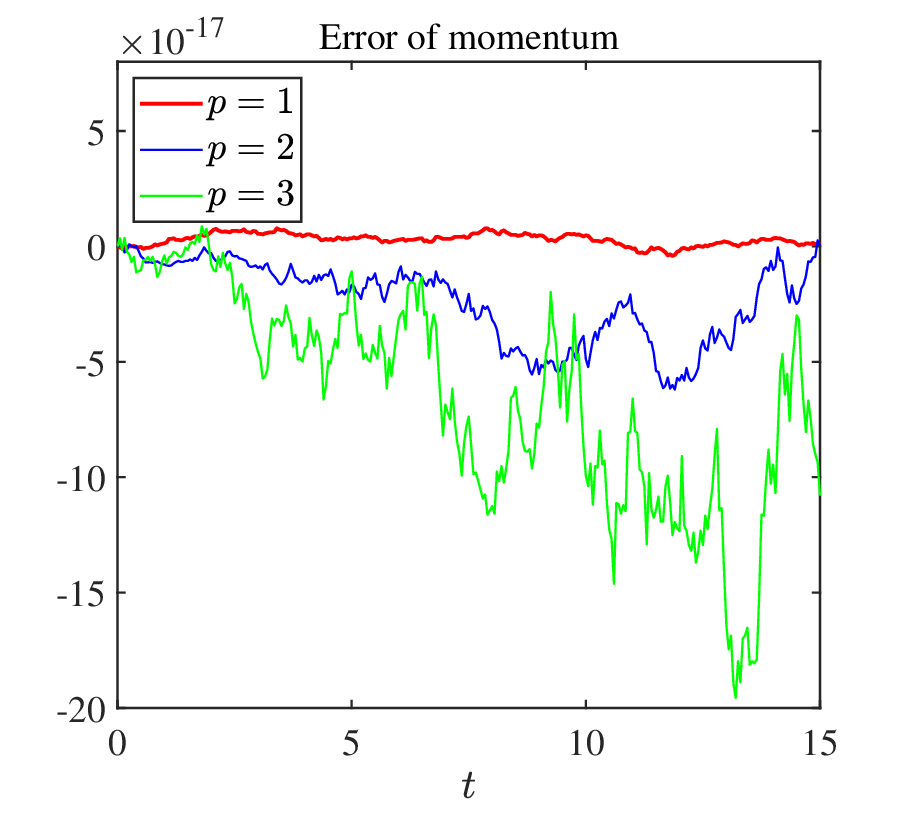} 
		\caption{Discrete mass, energy, and momentum (top, left to right) for
			$k=3$ and $p=1,2,3$.
			The bottom row gives the signed deviations from the initial value of each run. (Example 3)}
		\label{fig:conserved_quantities_and_error_p_without_source_lg3}
	\end{figure}
	
	We next examine the conservation of mass, energy, and momentum. As in Example~\ref{example_2}, we extend the final time to $T=15$ and take $h = 10^{-2}$ and $\tau=1/20$. We consider $k=1,2,3$ with $p=3$ fixed, and $p=1,2,3$ with $k=3$ fixed. Following the same definitions as in Example~2, the corresponding conservation errors are evaluated at each time node. 
	
	The first line of Figs.\ref{fig:conserved_quantities_and_error_p_without_source_lg3} and \ref{fig:conserved_quantities_and_error_k_without_source_lg3} demonstrate the evolution of the three discrete invariants, showing that they remain nearly constant over the simulated time interval. Furthermore, the second line of Figs.\ref{fig:conserved_quantities_and_error_p_without_source_lg3} and \ref{fig:conserved_quantities_and_error_k_without_source_lg3} display the corresponding conservation errors. Specifically, the mass and energy errors remain at the level of $10^{-16}$, whereas the momentum errors are bounded by $10^{-16}$--$10^{-17}$. Such behavior is fully consistent with the discrete conservation properties of the proposed method for the GSSNLSE with logarithmic nonlinearity.
	
	\begin{figure}[H]
		\centering
		\includegraphics[width=0.32\linewidth]{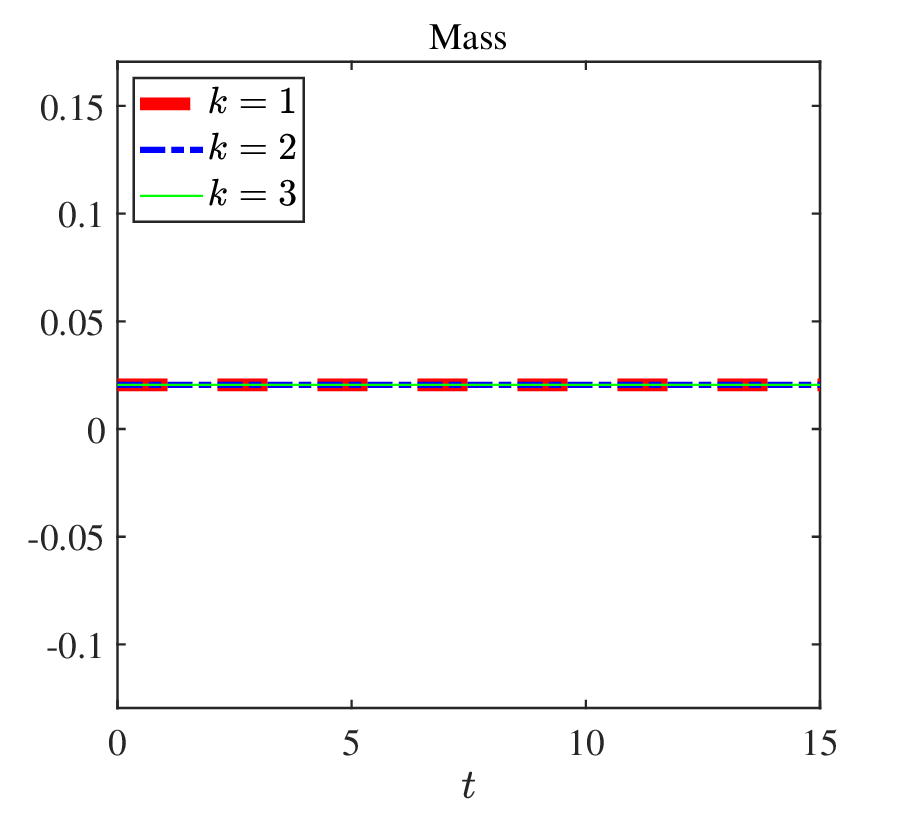} \hfill
		\includegraphics[width=0.32\linewidth]{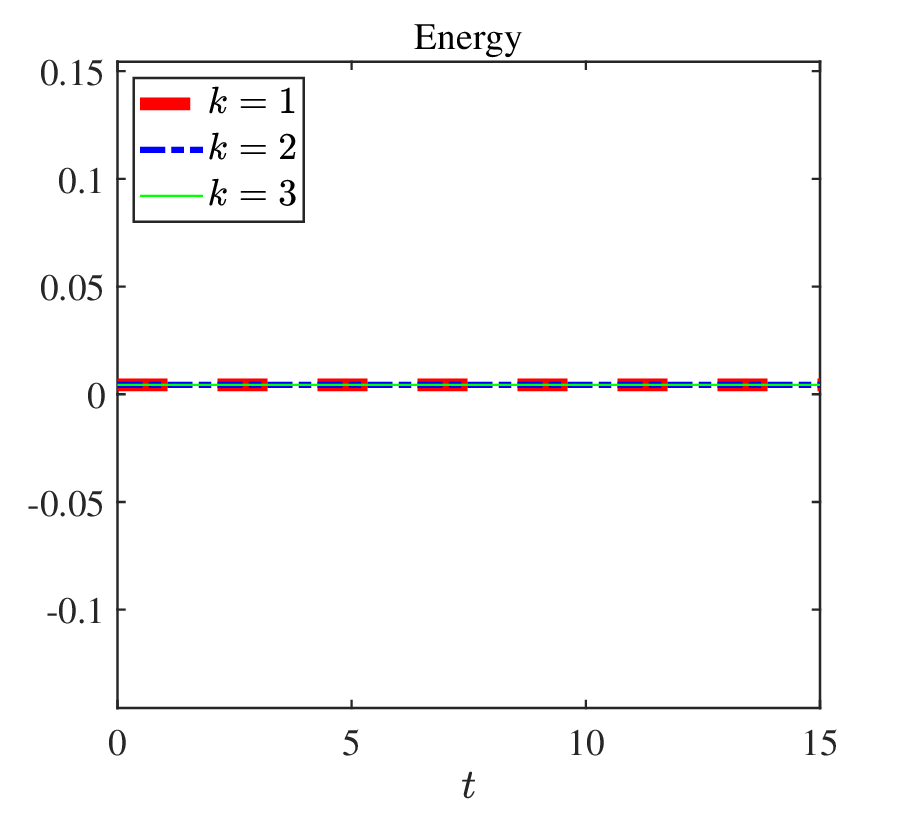} \hfill
		\includegraphics[width=0.32\linewidth]{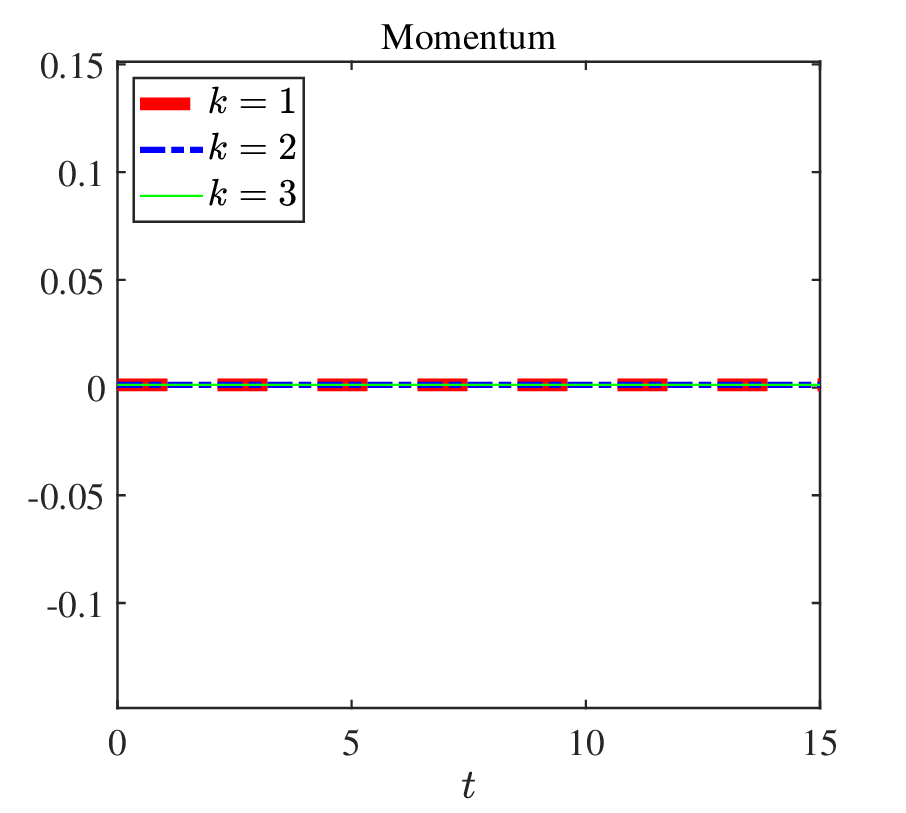} \par
		\smallskip
		\includegraphics[width=0.32\linewidth]{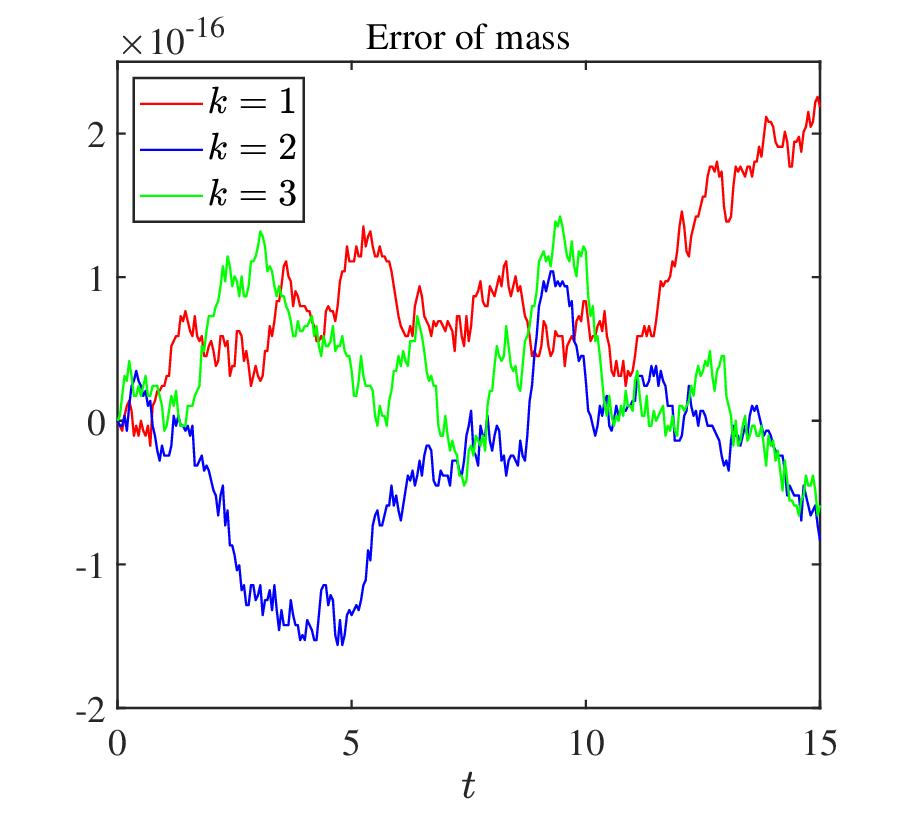} \hfill
		\includegraphics[width=0.32\linewidth]{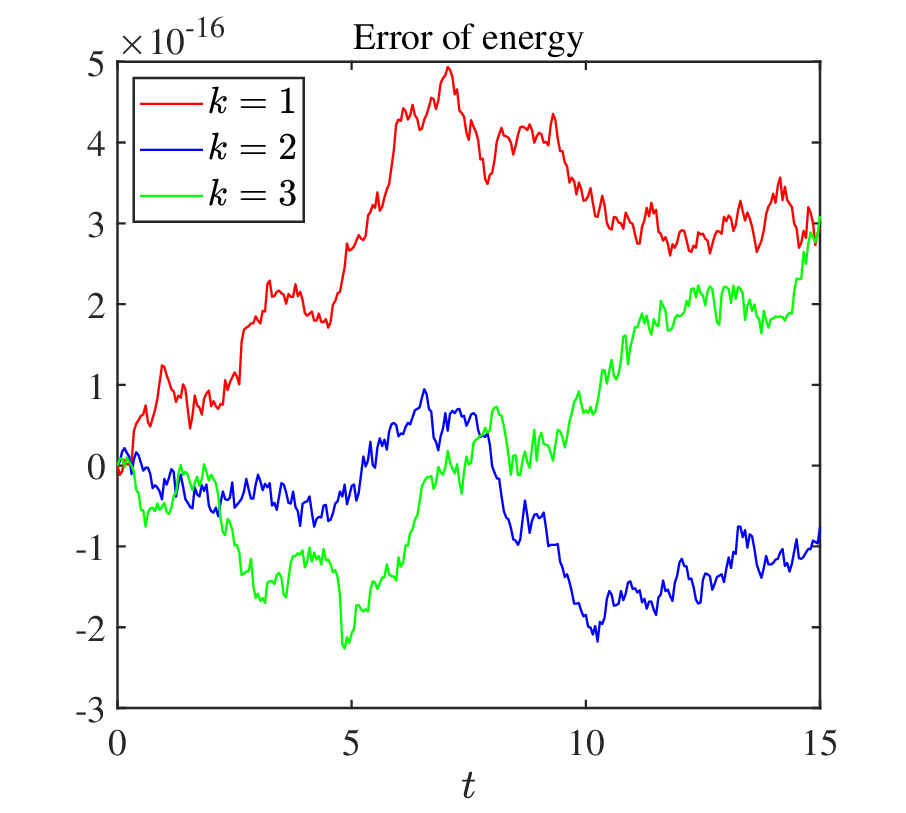} \hfill
		\includegraphics[width=0.32\linewidth]{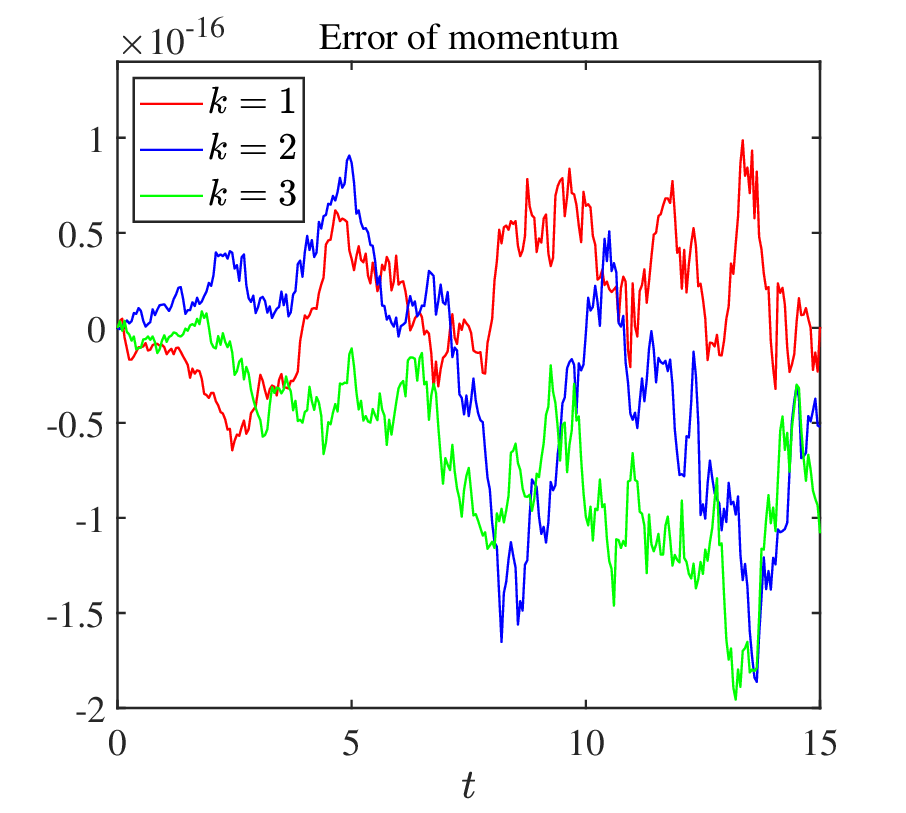}
		\caption{Discrete mass, energy, and momentum (top, left to right) for
			$p=3$ and $k=1,2,3$.
			The bottom row gives the signed deviations from the initial value of each run. (Example 3)}
		\label{fig:conserved_quantities_and_error_k_without_source_lg3}
	\end{figure}
\end{example}
\subsection{Effect of self-steepening on peak drift}
\label{sec:peak_drift}

In this subsection, we use a plane-wave linearization
to obtain a reference drift velocity and then compare it with the
velocity of intensity peaks computed by the proposed space-time FEM.
\par

\paragraph{\textbf{Linear prediction}}
For a constant $A>0$, the plane wave
$u_{\rm b}(t)=Ae^{-\mathrm{i}\alpha A^2 t}$ solves \eqref{eqn:ssnls}. To examine its stability, we set
$u=(A+w)e^{-\mathrm{i}\alpha A^2 t}$ with $w=r+\mathrm{i}s$, where
$r$ and $s$ are real, and use the expansion
\begin{align*}
	|A+w|^2(A+w)=A^3+A^2(2w+\overline w)+O(|w|^2).
\end{align*}
Retaining the terms linear in $w$ gives
\begin{align}
	\mathrm{i}w_t+w_{xx}-\alpha A^2(w+\overline w)
	-\mathrm{i}\beta A^2(2w_x+\overline w_x)=0.
	\label{eqn:drift_linear}
\end{align}
Taking the real and imaginary parts and setting $B=\beta A^2$, we
obtain
\begin{align}
	r_t-3Br_x+s_{xx}&=0,\nn\\
	s_t-Bs_x-r_{xx}+2\alpha A^2r&=0.
	\label{eqn:drift_real}
\end{align}
For a given wave number $q>0$, we look for a mode of the form
\begin{align*}
	\begin{pmatrix}r\\s\end{pmatrix}
	=\operatorname{Re}\left[
	\begin{pmatrix}P\\Q\end{pmatrix}
	e^{\mathrm{i}(qx-\omega t)}\right],
	\qquad P, Q\in\mathbb{C}.
\end{align*}
Substituting this expression into \eqref{eqn:drift_real} yields
\begin{align*}
	\begin{pmatrix}
		-\mathrm{i}(3Bq+\omega)&-q^2\\
		q^2+2\alpha A^2&-\mathrm{i}(Bq+\omega)
	\end{pmatrix}
	\begin{pmatrix}P\\Q\end{pmatrix}=0.
\end{align*}
The determinant must vanish for a nontrivial mode. Hence,
\begin{align}
	(\omega+2Bq)^2=q^2\bigl(q^2+B^2+2\alpha A^2\bigr).
	\label{eqn:drift_dispersion}
\end{align}
If $0<q^2<-2\alpha A^2-B^2$, the two branches are
$\omega_\pm=-2Bq\pm\mathrm{i}\gamma$, where
\begin{align}
	\gamma=q\sqrt{-2\alpha A^2-B^2-q^2}>0.
	\label{eqn:drift_growth}
\end{align}
For the growing branch \(\omega_+=-2Bq+\mathrm{i}\gamma\), the corresponding Fourier mode can be written as
\[
e^{\mathrm{i}(qx-\omega_+t)}
=e^{\gamma t}e^{\mathrm{i}q(x+2Bt)}.
\]
Moreover, substituting \(\omega=\omega_+\) into the first row of the algebraic system yields
\[
\frac{Q}{P}=\frac{\gamma-\mathrm{i}Bq}{q^2}.
\]
Thus, writing \(P=Ce^{\mathrm{i}\phi}\) with \(C>0\) and \(\phi \in \mathbb{R}\) , we obtain
\[
Q=\frac{C}{q^2}(\gamma-\mathrm{i}Bq)e^{\mathrm{i}\phi}.
\]
Substituting these expressions into the Fourier mode ansatz and taking the real parts, we obtain
\[
\begin{aligned}
	r&=Ce^{\gamma t}\cos\theta,\\
	s&=\frac{Ce^{\gamma t}}{q^2}
	\bigl(\gamma\cos\theta+Bq\sin\theta\bigr),
\end{aligned}
\]
where \(\theta=q(x+2Bt)+\phi\).
Since
\[
u=\left(A+r+\mathrm{i}s\right)e^{-\mathrm{i}\alpha A^2t},
\]
and the exponential factor has unit modulus, the intensity can be expressed as
\[
\begin{aligned}
	|u|^2
	&=\left|A+r+\mathrm{i}s\right|^2\\
	&=(A+r)^2+s^2\\
	&=A^2+2Ar+r^2+s^2.
\end{aligned}
\]
Under the linearization assumption, the perturbations \(r\) and \(s\) are sufficiently small, so the quadratic terms \(r^2+s^2\) can be neglected. Consequently, the first-order approximation of the intensity is given by
\[
I_{\rm lin}(x,t):=A^2+2Ar.
\]
Then from $r=Ce^{\gamma t}\cos\theta$ and 
$\theta=q(x+2Bt)+\phi$, 
we obtain
\begin{align}
	I_{\rm lin}(x,t)
	=A^2+2ACe^{\gamma t}
	\cos\left(q(x+2Bt)+\phi\right).
	\label{eqn:drift_intensity}
\end{align}
We next determine the motion of the intensity maxima predicted by the linearized solution. Since \(A>0\), \(C>0\), and \(e^{\gamma t}>0\), the coefficient of the cosine term in \eqref{eqn:drift_intensity} is strictly positive. Therefore, the intensity attains its maxima when the cosine function takes its maximum value, that is,
\[
\cos\bigl(q(x+2Bt)+\phi\bigr)=1.
\]
Equivalently, the locations of the intensity maxima satisfy
\[
q(x+2Bt)+\phi=2m\pi,
\qquad m\in\mathbb Z.
\]
For a fixed integer \(m\), denoting the corresponding peak location by \(x_{{\rm p},m}^{\rm lin}(t)\), we have
\[
q\bigl(x_{{\rm p},m}^{\rm lin}(t)+2Bt\bigr)+\phi
=2m\pi.
\]
Solving for \(x_{{\rm p},m}^{\rm lin}(t)\) gives
\[
x_{{\rm p},m}^{\rm lin}(t)
=-2Bt+\frac{2m\pi-\phi}{q}.
\]
Differentiating this expression with respect to time, while keeping \(m\), \(q\), \(B\), and \(\phi\) fixed, yields the corresponding peak drift velocity:
\[
v_{\rm lin}
=\frac{\mathrm{d}x_{{\rm p},m}^{\rm lin}}{\mathrm{d}t}
=-2B.
\]
Recalling that \(B=\beta A^2\), we finally obtain
\begin{align}
	x_{{\rm p},m}^{\rm lin}(t)
	=-2\beta A^2t+\frac{2m\pi-\phi}{q},
	\qquad v_{\rm lin}
	=-2\beta A^2.
	\label{eqn:drift_speed}
\end{align}

\begin{rem}
	The above linear stability analysis reveals that the self-steepening
	parameter $\beta$ plays a distinct role in the drift dynamics of the
	wave peaks. More precisely, for a fixed background amplitude $A$,
	the predicted peak drift velocity
	$v_{\rm lin}=-2\beta A^2$ is independent of the cubic nonlinear
	coefficient $\alpha$, whereas the unstable wave-number band and
	the corresponding growth rate depend explicitly on $\alpha$.
	This distinction provides a theoretical reference for investigating
	the influence of the self-steepening effect on the drift dynamics
	of nonlinear wave peaks. In the following numerical experiments,
	we examine the accuracy of this linear prediction by comparing
	the numerically measured peak drift velocities with
	$v_{\rm lin}=-2\beta A^2$ for different values of $\alpha$ and $\beta$.
\end{rem}

\begin{example}[Numerical verification of the peak drift behavior]\label{ex:peak_drift}
	We perturb a plane wave of amplitude $A=1$ by the growing mode of
	wave number $q=\pi/4$. With $B=\beta A^2$ and
	$\gamma=q\sqrt{-2\alpha A^2-B^2-q^2}$, the initial condition is
	\[
	u_0(x)=A+\delta\cos(qx)
	+\mathrm{i}\,\frac{\delta}{q^2}
	\bigl[\gamma\cos(qx)+Bq\sin(qx)\bigr],
	\qquad \delta=10^{-3}.
	\]
	The real and imaginary parts of the perturbation thus have the phase
	relation of the growing mode for each pair $(\alpha,\beta)$. We use
	periodic boundary conditions, spatial degree $p=3$, temporal degree
	$k=2$, mesh size $h=1/10$, and time step $\tau=1/100$.
	
	We first take $\alpha=-1$ on $[-4,4]$ and evolve the solution to $T=10$.
	Fig.\ref{fig:drift_evolution} shows the reconstructed intensity
	$I_i^n=|u_h^n(x_i)|^2$ for six values of $\beta$.
	We sample each spatial element at spacing $\Delta x=h/20$ and define
	$t_*$ as the time of the largest sampled intensity over $3\leq t_n\leq8.5$.
	Starting at this maximum, we follow the nearest local intensity maximum
	in both time directions over $[t_*-1,t_*+1]$, using periodic distance
	and a search radius of one spatial unit. At each time level, we refine
	the peak position using the two neighboring samples,
	\[
		x_{\rm p}^n=x_i+\frac{\Delta x}{2}
		\frac{I_{i-1}^n-I_{i+1}^n}{I_{i-1}^n-2I_i^n+I_{i+1}^n}.
		\label{eqn:drift_peak_refinement}
	\]
	The white curve in each panel of Fig.\ref{fig:drift_evolution} traces the intensity peak over $[t_*-1,t_*+1]$. For $\beta=0$, the peak remains at $x=0$ through the focusing event.
	As $\beta$ decreases to $-0.10$, the peak shifts to the right and reaches
	$x\simeq1.59$ at maximum compression. Over the six runs, the focusing
	time varies only from $7.51$ to $7.54$, and the maximum intensity stays
	close to $7.09$. In this parameter range, the main visible effect of
	self-steepening is the displacement of the focusing peak.	
	
	To measure the drift velocity, we fit a straight line with a free intercept to the peak positions \(x_{\rm p}^n\) over the interval \([0, 1.5]\). Denote the corresponding set of time indices by
	\begin{align*}
	\mathcal J = \{ n : t_n \in [0,1.5] \}. 
	\end{align*} 
    Then we approximate the peak positions by the linear model 
	\[x_{\rm p}^n \approx a + v_{\rm peak} t_n,\]
	where \(\rm{v_{peak}}\) is the drift velocity to be measured and \(a\) is a simultaneously fitted intercept. The free intercept means that \(a\) is allowed to take any value, so the line is not required to pass through the origin. To obtain the optimal \(a\) and \(\rm{v_{peak}}\), the least-squares method minimizes the sum of squared position deviations, i.e,
	\[\min_{a, v} \sum_{n\in\mathcal J} [x_{\rm p}^n - (a + v t_n)]^2. \] 
	Denoting the averages of time and peak position over this interval by \(\overline{t} = \frac{1}{|\mathcal J|}\sum_{n\in\mathcal J}t_n\) and \(\overline{x}_{\rm p} = \frac{1}{|\mathcal J|}\sum_{n\in\mathcal J}x_{\rm p}^n\), respectively, we differentiate the above sum of squares with respect to \(a\) and \(v\) and set the derivatives to zero, which yields the formula for the drift velocity
	\begin{align*}
	{\rm{v_{peak}}} = \frac{\sum_{n\in\mathcal J} (t_n-\overline t)(x_{\rm p}^n-\overline x_{\rm p})}{\sum_{n\in\mathcal J} (t_n-\overline t)^2}.
	\end{align*}
	Since the intercept is fitted freely, the numerator uses the centered quantities \((t_n-\overline t)\) and \((x_{\rm p}^n-\overline x_{\rm p})\), which removes the influence of an unknown absolute reference point (constant offset) on the slope estimate, so that the drift velocity is accurately estimated from the rate of change of the position relative to its mean. 
	
	\begin{figure}[H]
		\centering
		\includegraphics[width=0.32\linewidth]{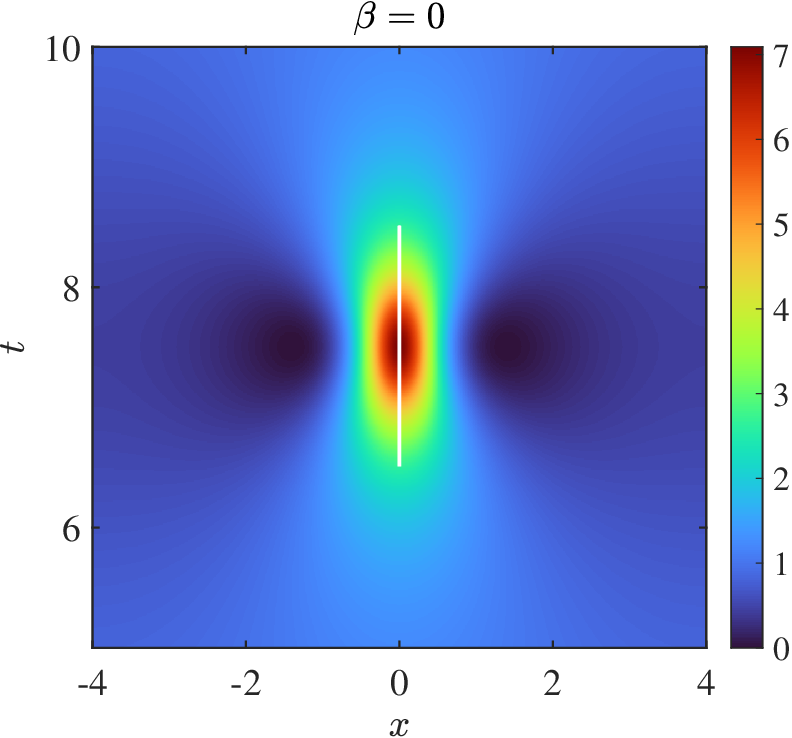}\hfill
		\includegraphics[width=0.32\linewidth]{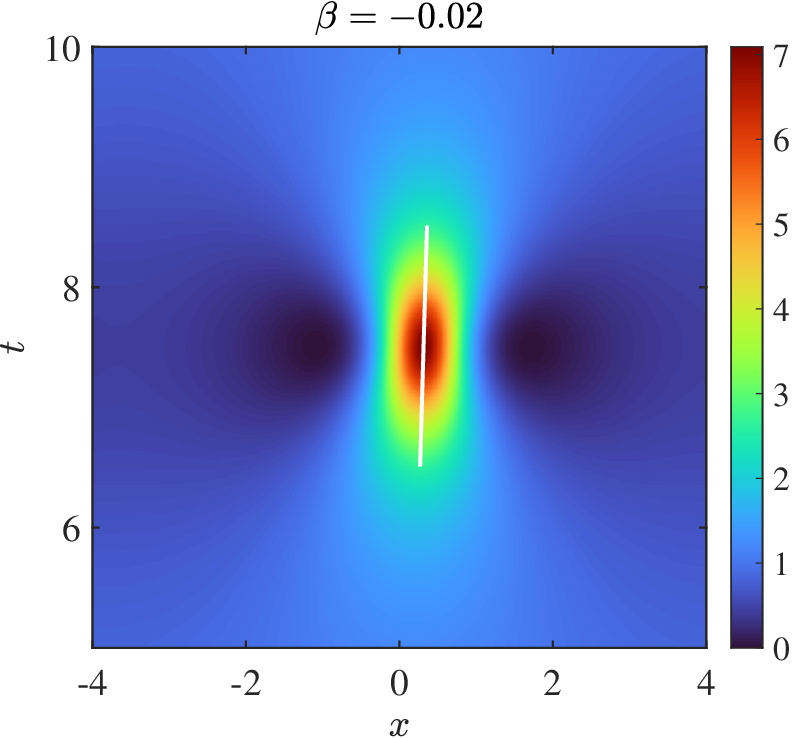}\hfill
		\includegraphics[width=0.32\linewidth]{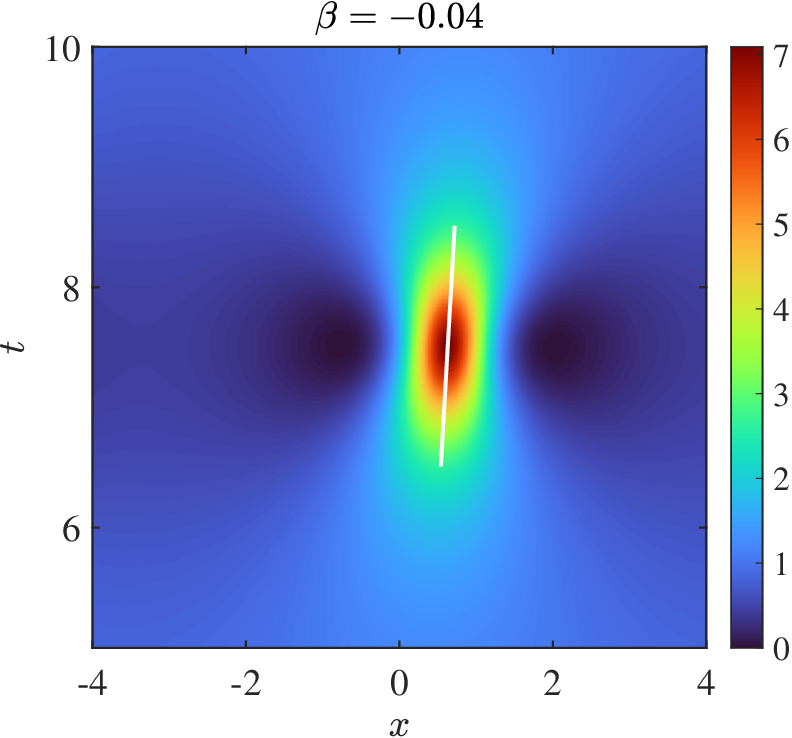}\par
		\smallskip
		\includegraphics[width=0.32\linewidth]{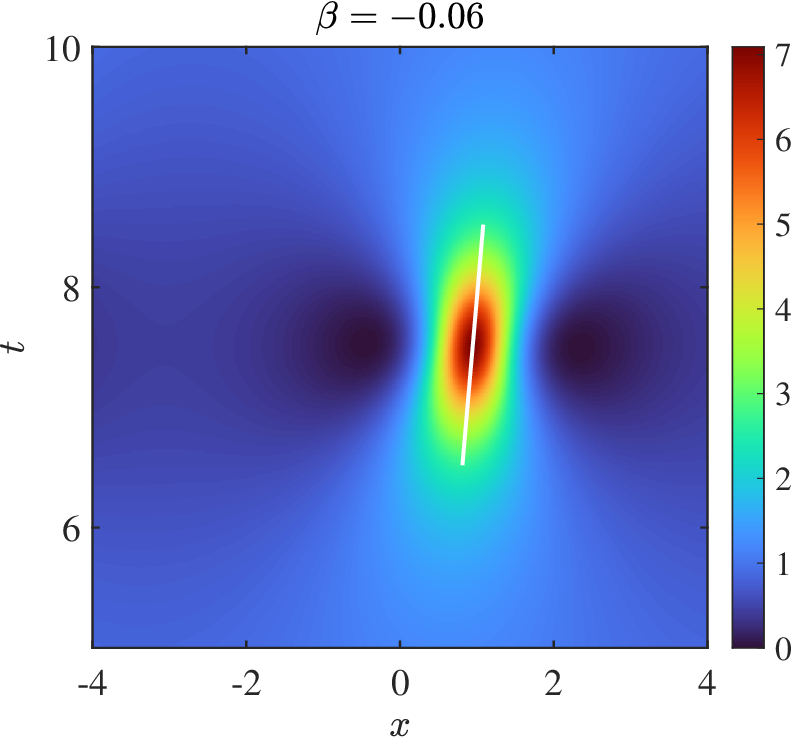}\hfill
		\includegraphics[width=0.32\linewidth]{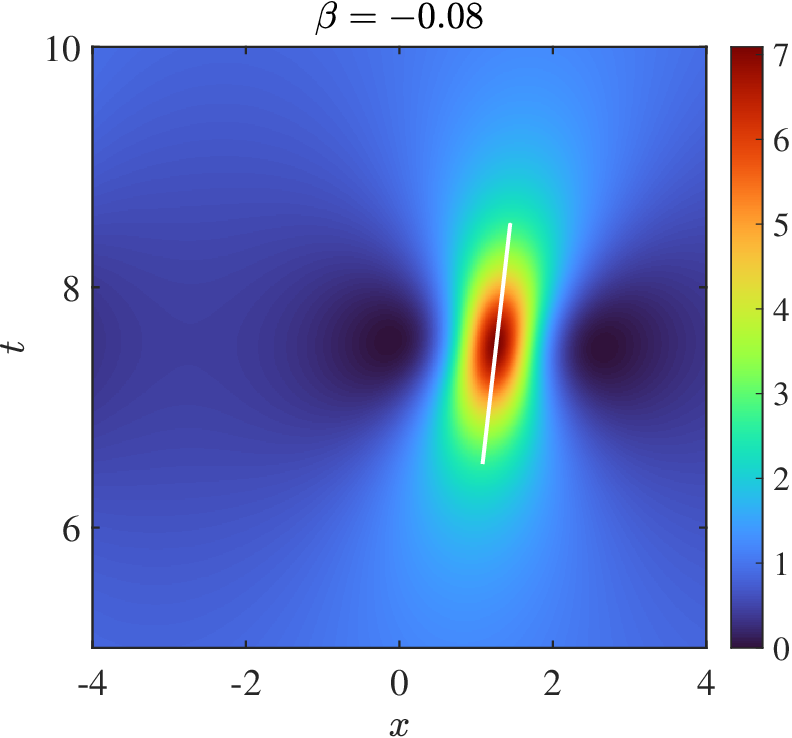}\hfill
		\includegraphics[width=0.32\linewidth]{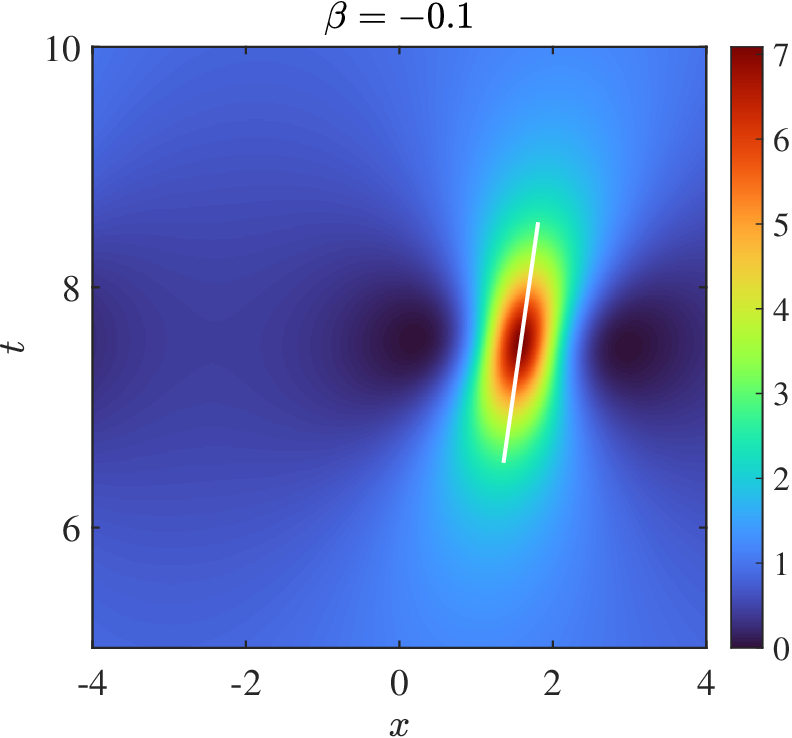}
		\caption{Intensity $|u_h(x,t)|^2$ for $\alpha=-1$ and
			$\beta=0,-0.02,-0.04$ (top row) and $-0.06,-0.08,-0.1$ (bottom row),
			from left to right. Time increases upward over $5\leq t\leq10$.
			The white curve follows the peak over $[t_*-1,t_*+1]$. Each color
			scale extends from zero to the maximum intensity of that run. (Example 4)}
		\label{fig:drift_evolution}
	\end{figure}
	
	Fig.\ref{fig:drift_velocity} compares four values of $\alpha$ at
	$-\beta=0,0.01,\ldots,0.5$. The measured velocities lie close to
	$\rm{v_{peak}}=-2\beta$ for all four values of $\alpha$. The signed
	residual $\rm{v_{peak}}+2\beta$ resolves differences that are barely visible
	in the velocity plot. At $\beta=-0.5$, the residual is approximately
	$10^{-3}$ for $\alpha=-0.5$ and $8.1\times10^{-3}$ for
	$\alpha=-2$.
	
	Beyond the peak drift dynamics, we also evaluate the structure-preserving properties of the proposed method. 
	Fig.\ref{fig:drift_conservation_beta} displays the three conserved quantities and their deviations over $[0,10]$. The mass curves almost coincide because all four cases share the same initial value and spatial discretization, whereas the energy and momentum have different initial values since their functionals depend explicitly on $\beta$. The deviations in mass and momentum remain on the order of $10^{-14}$, while those in energy remain on the order of $10^{-13}$. These results indicate that the proposed method preserves the three invariants for the tested values of the self-steepening coefficient $\beta$, including $\beta=0$, for which the model reduces to the classical cubic NLSE.

\begin{figure}[H]
	\centering
	\includegraphics[width=0.48\linewidth]{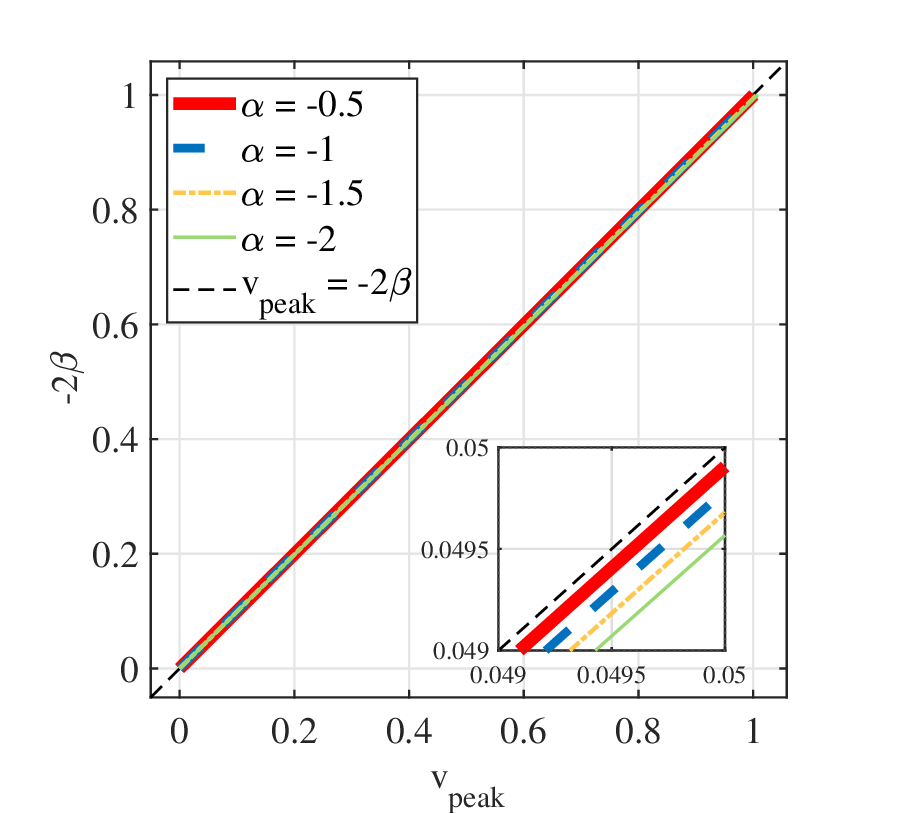}\hspace{0.03\linewidth}
	\includegraphics[width=0.48\linewidth]{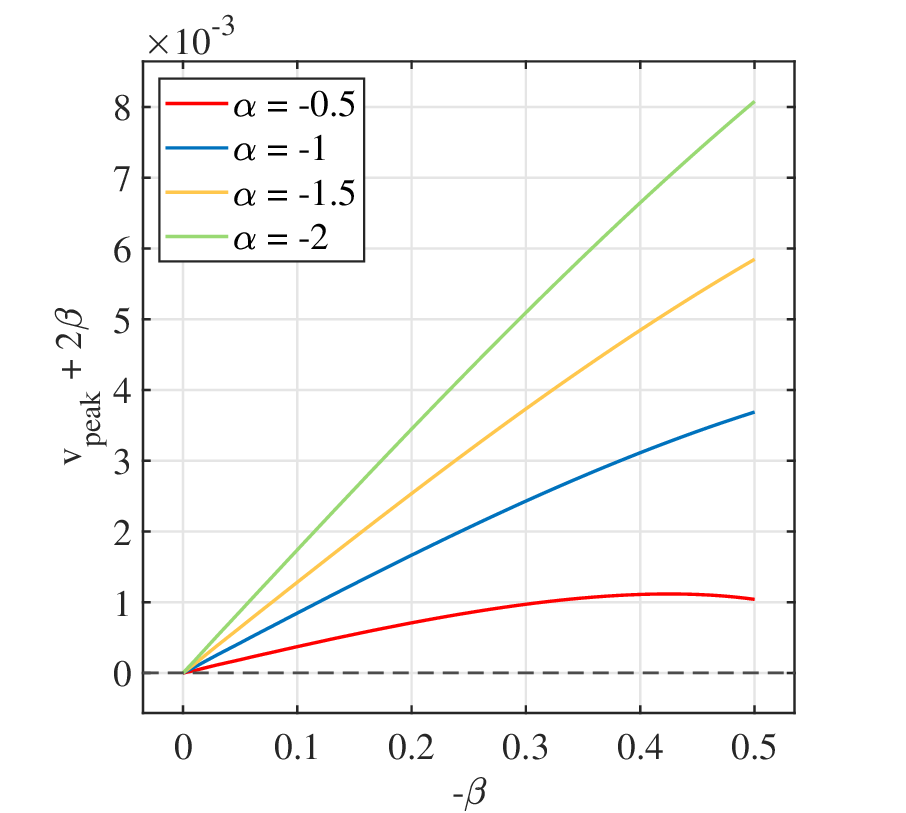}
	\caption{Early-time peak drift for $\alpha=-0.5,-1,-1.5,-2$ and
		$\beta=0,-0.01,\ldots,-0.5$. Left, the fitted velocity $\rm{v_{peak}}$
		(horizontal axis) and the linear prediction $-2\beta$ (vertical axis).
		The black dashed line marks equality, and the inset enlarges the comparison
		near $\rm{v_{peak}}=0.05$. Right, the signed residual
		$\rm{v_{peak}}+2\beta$ as a function of $-\beta$. (Example 4)}
	\label{fig:drift_velocity}
\end{figure}

\begin{figure}[htbp]
	\centering
	\includegraphics[width=0.32\linewidth]{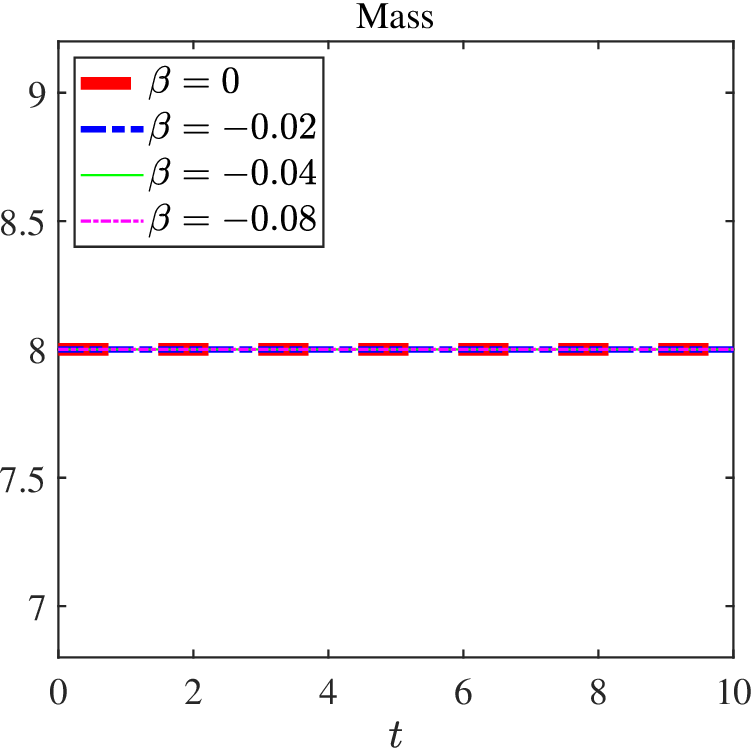}\hfill
	\includegraphics[width=0.32\linewidth]{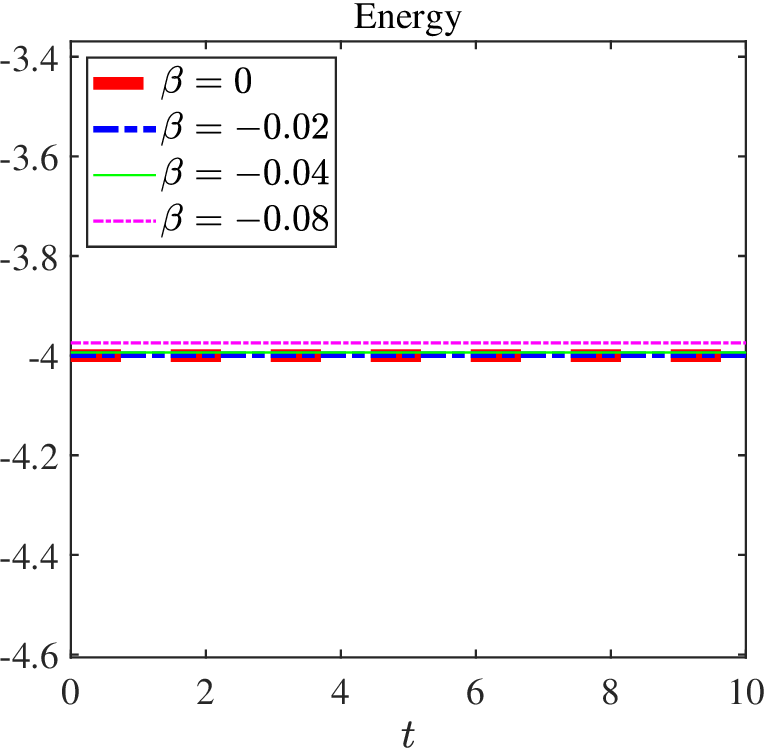}\hfill
	\includegraphics[width=0.32\linewidth]{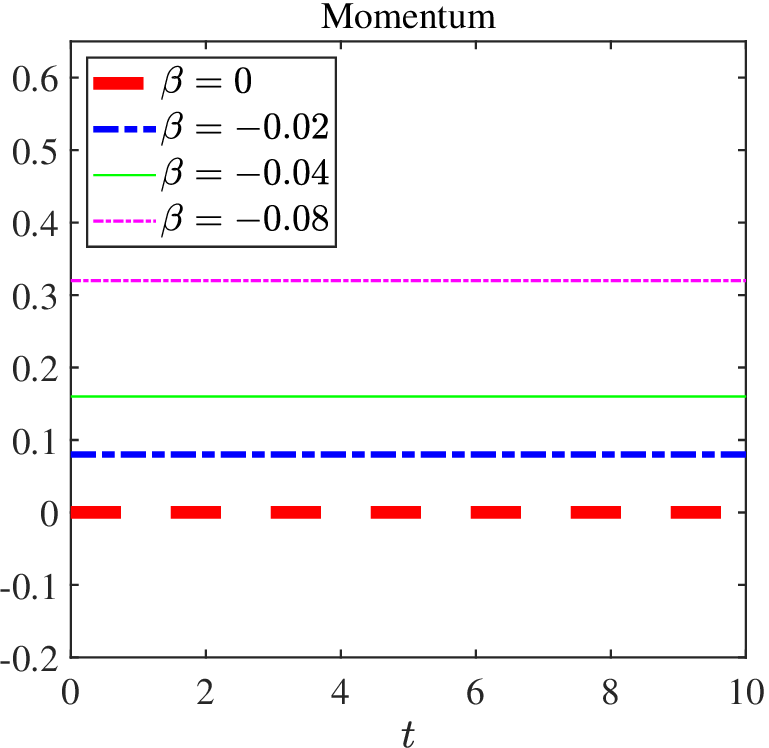}\par
	\smallskip
	\includegraphics[width=0.32\linewidth]{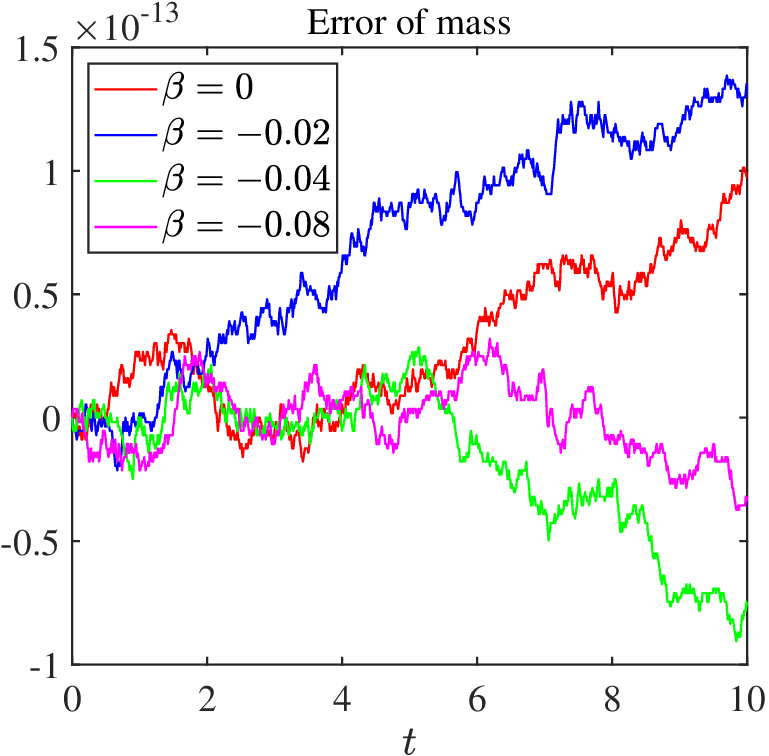}\hfill
	\includegraphics[width=0.32\linewidth]{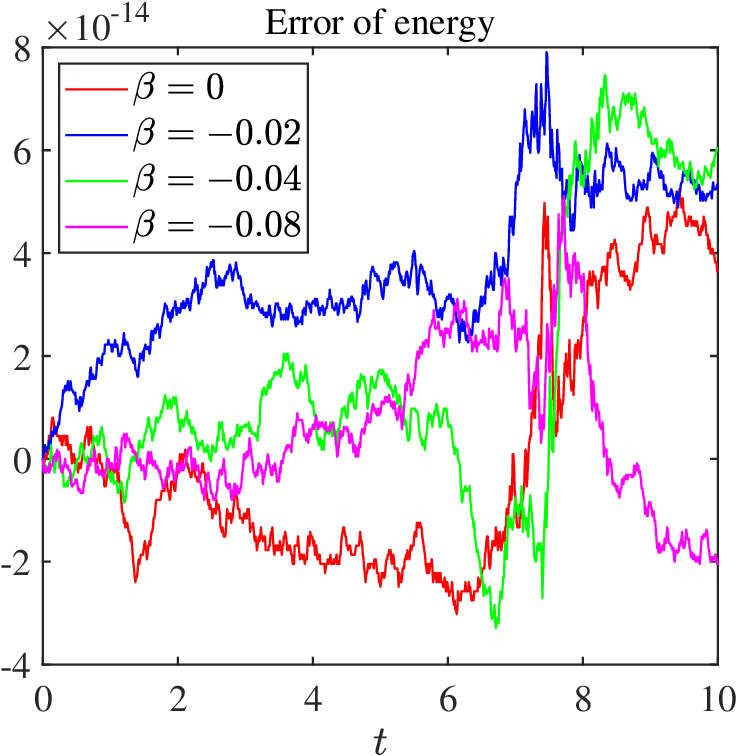}\hfill
	\includegraphics[width=0.32\linewidth]{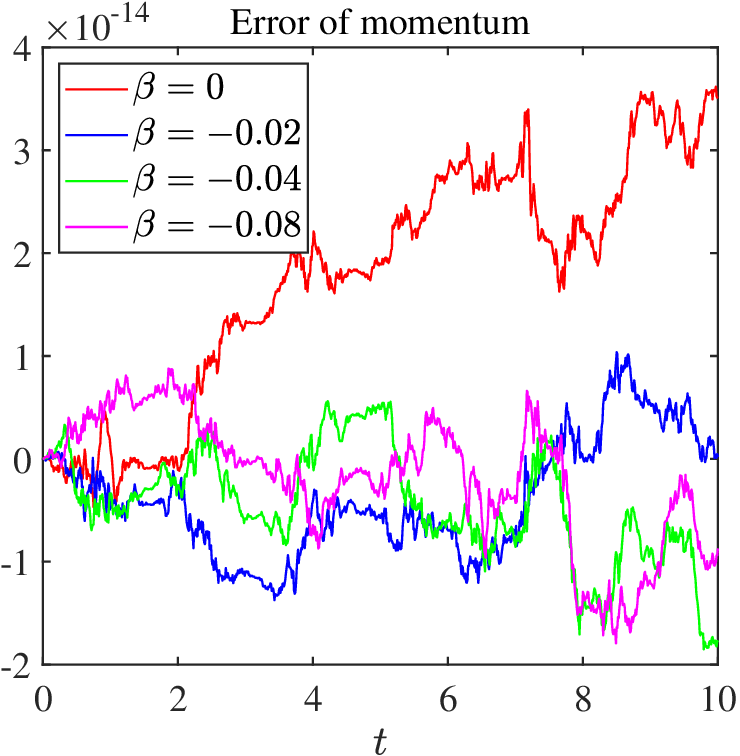}
	\caption{Discrete mass, energy, and momentum (top, left to right) for
		$\alpha=-1$ and $\beta=0,-0.02,-0.04,-0.08$.
		The bottom row gives the signed deviations
		from the initial value of each run. (Example 4)}
	\label{fig:drift_conservation_beta}
\end{figure}

\end{example}

\subsection{Integrable turbulence and rogue waves: evolution and statistics}
\label{sec:lg5_random_wave}

\begin{example}[Integrable turbulence and rogue wave simulations under initial condition \eqref{random_1}]\label{ex:lg5_gaussian}
	We consider the periodic interval
	$\Omega=(-L/2,L/2)$ with $L=100$ and $T=50$, take $\alpha=-1$ and
	$\beta=-0.07$ in \eqref{eqn:ssnls}. 
	We take as the initial value a unit background perturbed by a Gaussian-like wave with a random phase
	\begin{align*}
		u_0(x)&=1+\gamma_0 e^{-\gamma_1 x^2}
		e^{\mathrm{i}\phi},
	\end{align*}
	where $\gamma_1=\pi$, and $\phi$ is a random phase. We apply the proposed
	scheme \eqref{eqn:itfem_ssnls} with $p=3$, $k=2$, $h=0.05$ and
	$\tau=0.01$.

	\begin{figure}[H]
	\centering
	\includegraphics[width=0.32\linewidth]{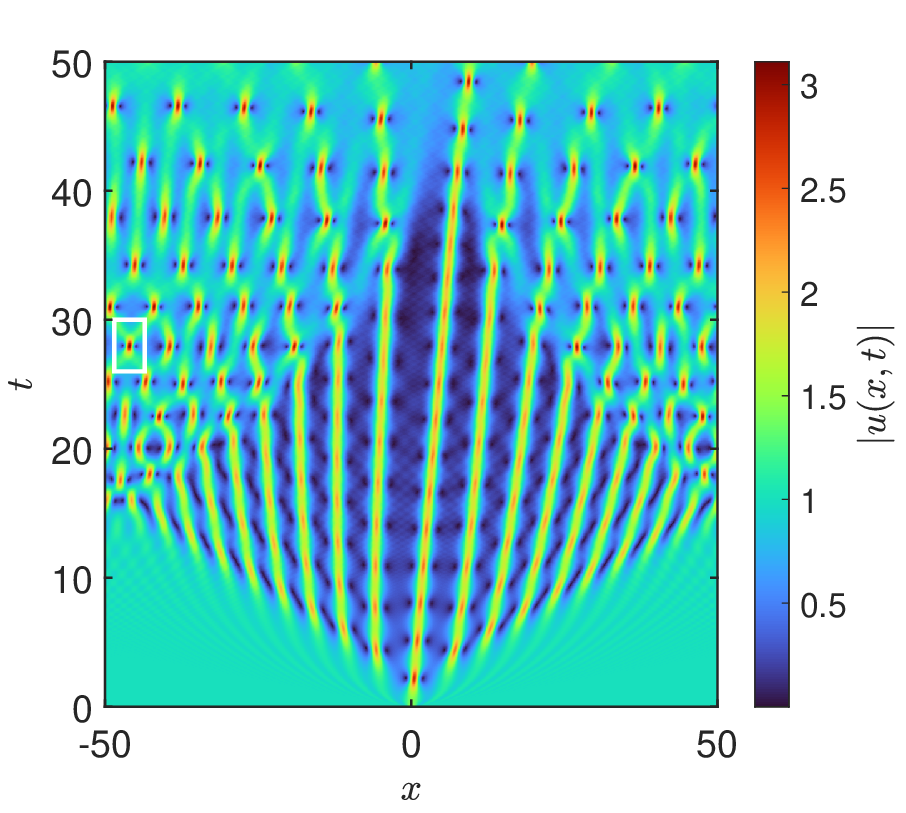}\hfill
	\includegraphics[width=0.32\linewidth]{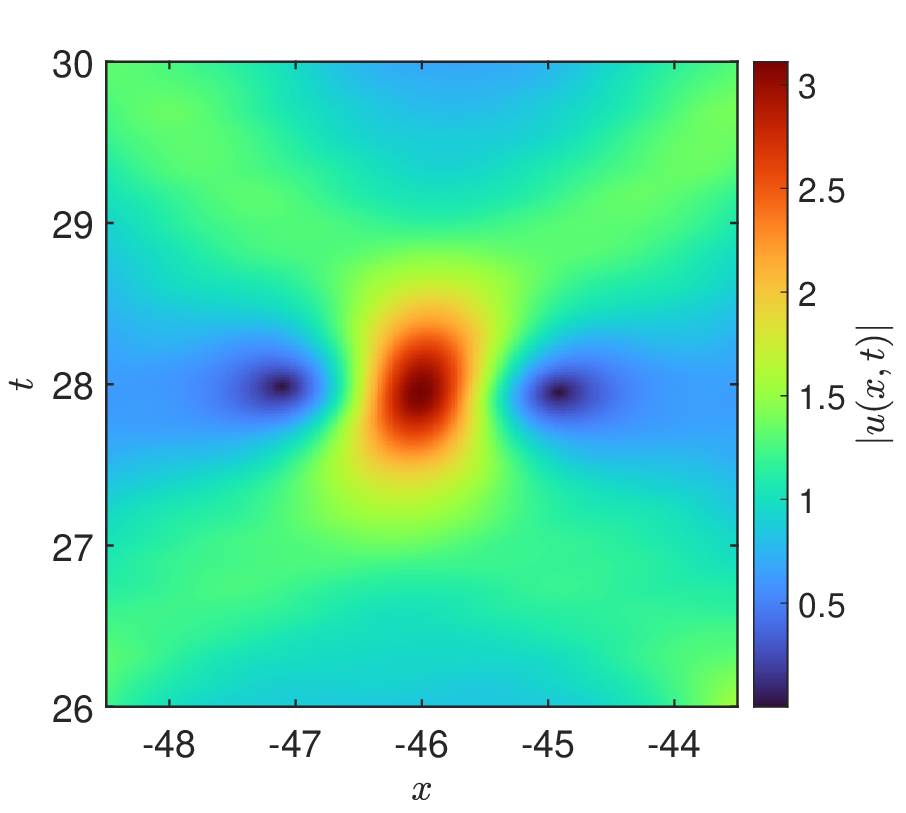}\hfill
	\includegraphics[width=0.32\linewidth]{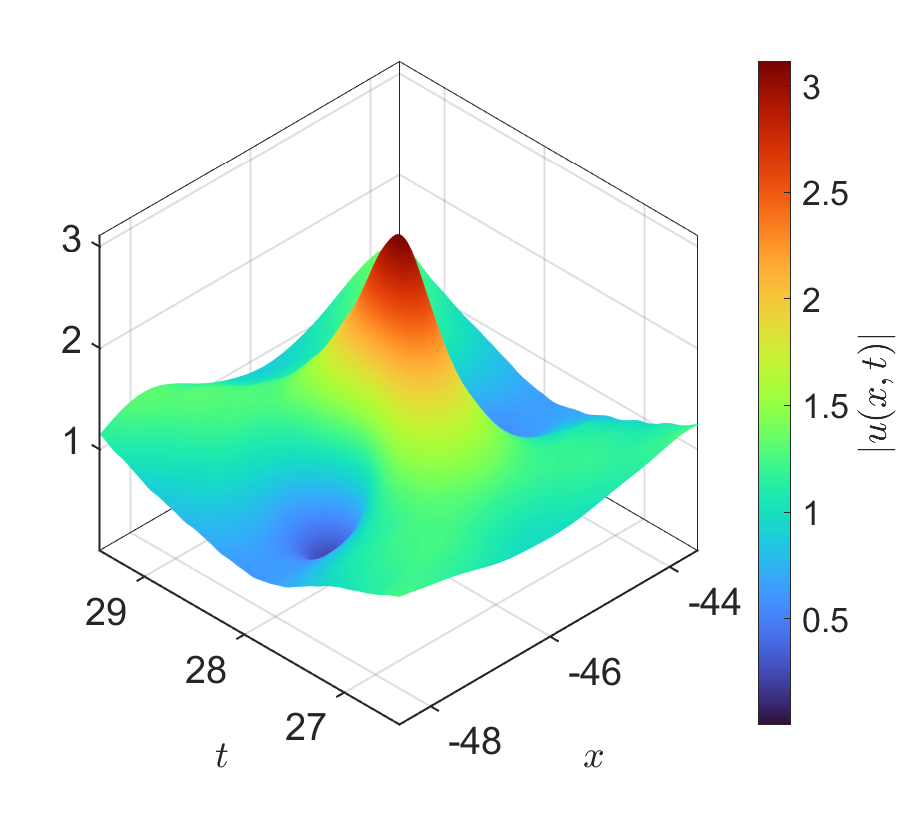}
	\caption{A rogue wave like peak for $\gamma_0=0.6$. Left, white rectangle marks $[-48.5,-43.5]\times[26,30]$ ; Middle, enlarged view of the marked region. Right, The 3D surface. (Example 5)}
	\label{fig:lg5_gaussian_rw}
\end{figure}
\begin{figure}[H]
	\centering
	\includegraphics[width=0.32\linewidth]{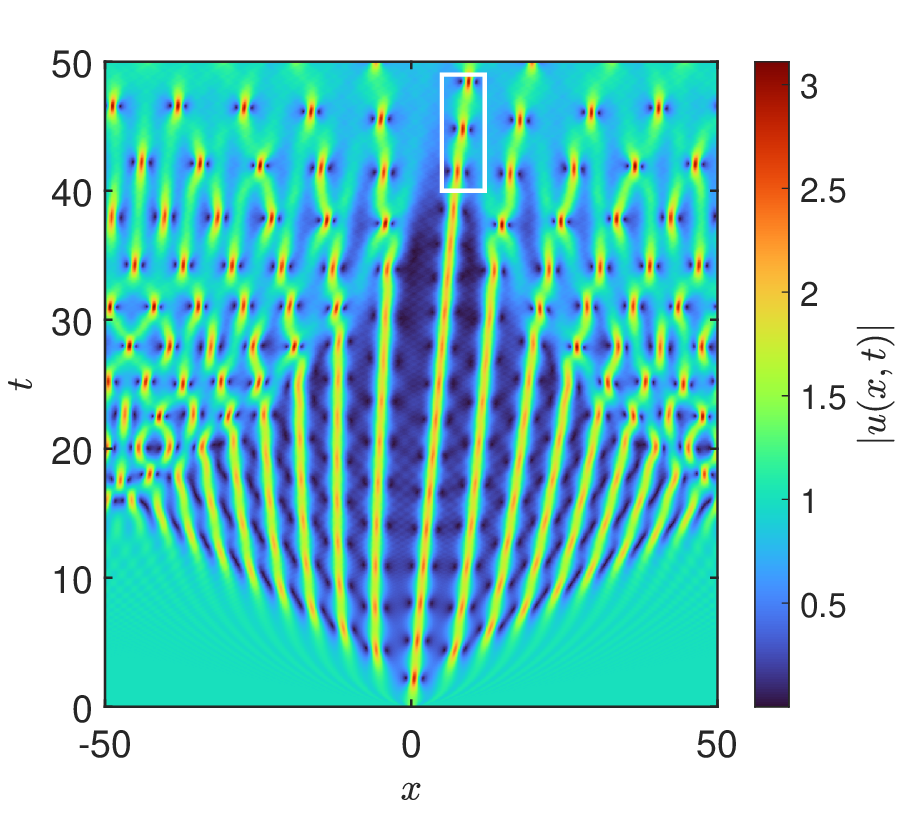}\hfill
	\includegraphics[width=0.32\linewidth]{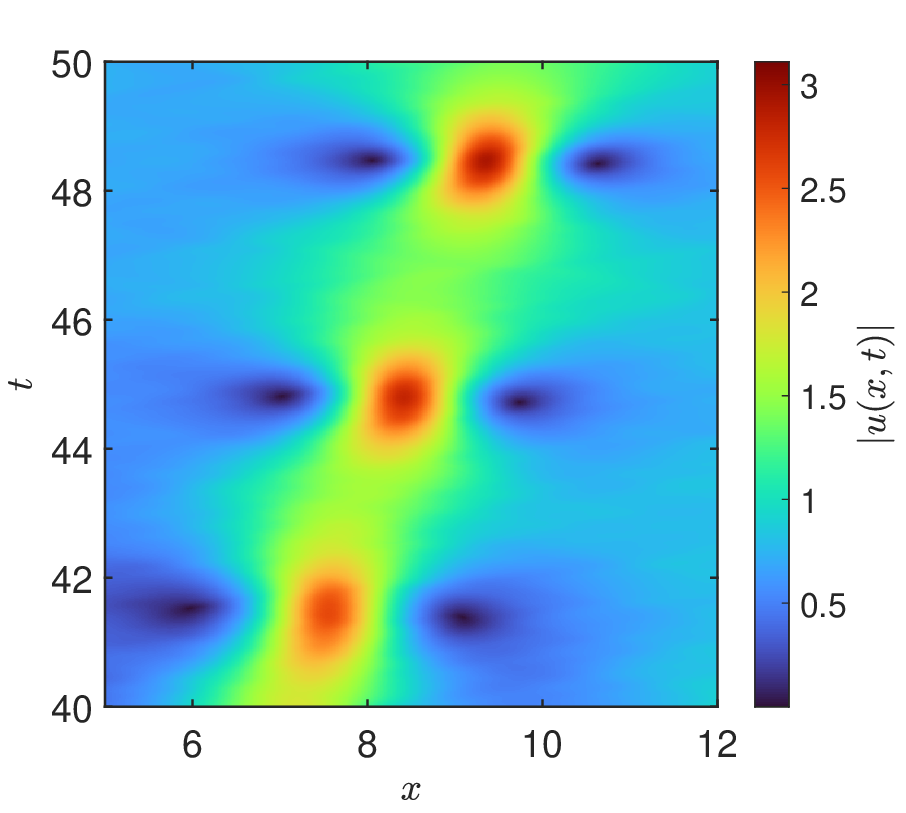}\hfill
	\includegraphics[width=0.32\linewidth]{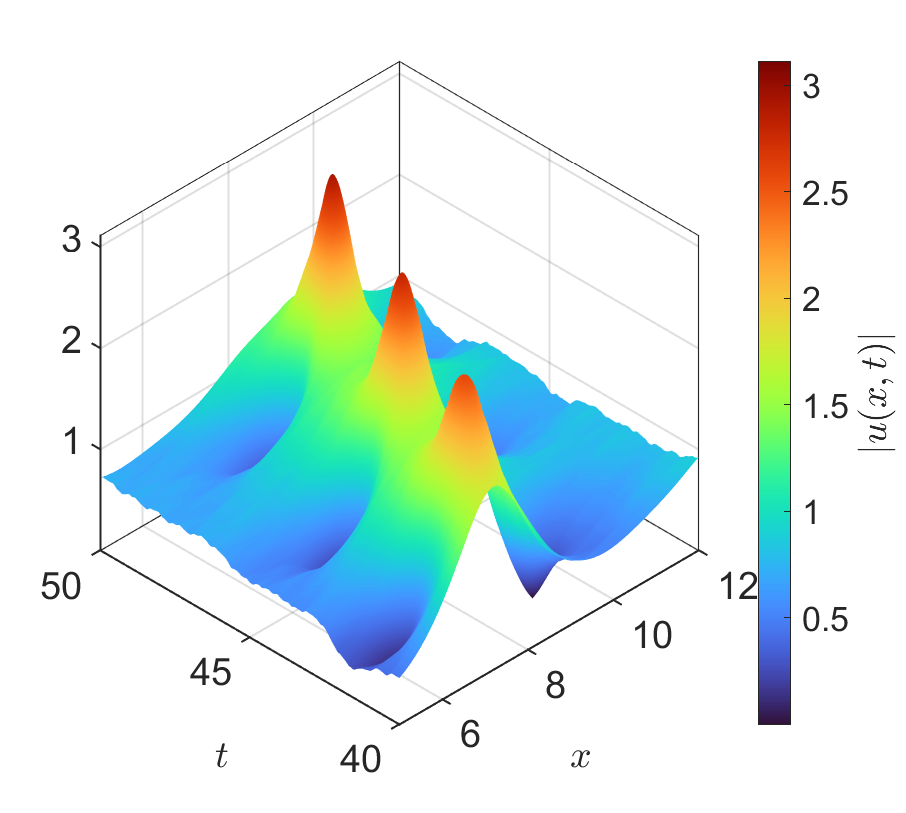}
	\caption{KM-like breather for $\gamma_0=0.6$. Left, the white rectangle marks $[5,12]\times[40,50]$; Middle, enlarged view of the marked region. Right, The 3D surface. (Example 5)}
	\label{fig:lg5_gaussian_km}
\end{figure}
\begin{figure}[H]
	\centering
	\includegraphics[width=0.32\linewidth]{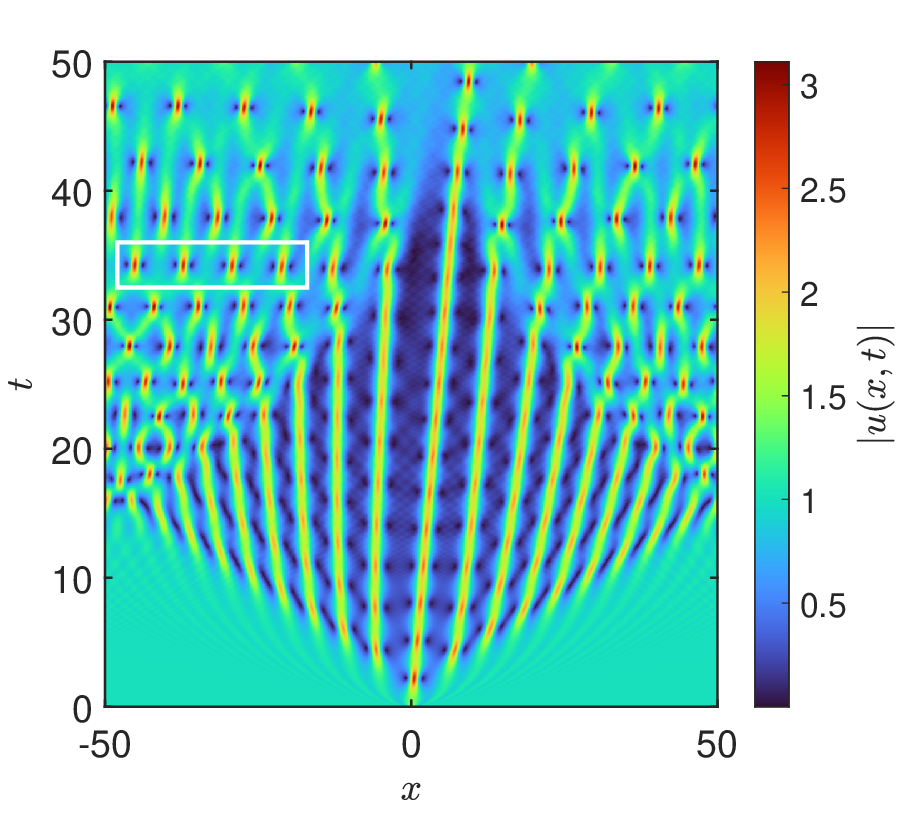}\hfill
	\includegraphics[width=0.32\linewidth]{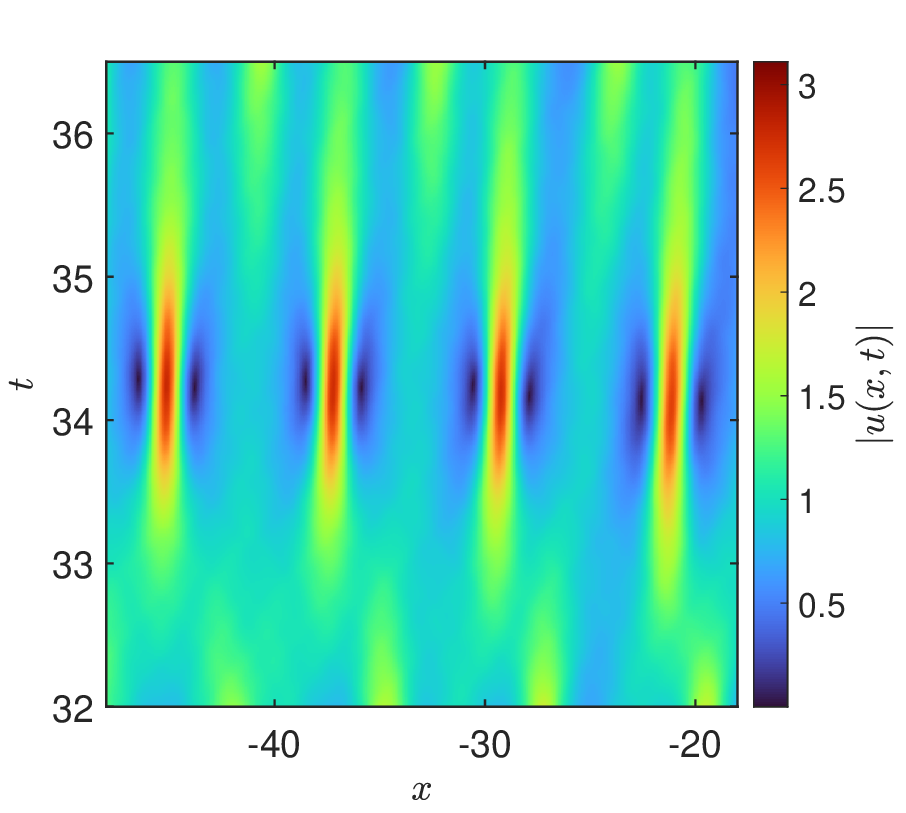}\hfill
	\includegraphics[width=0.32\linewidth]{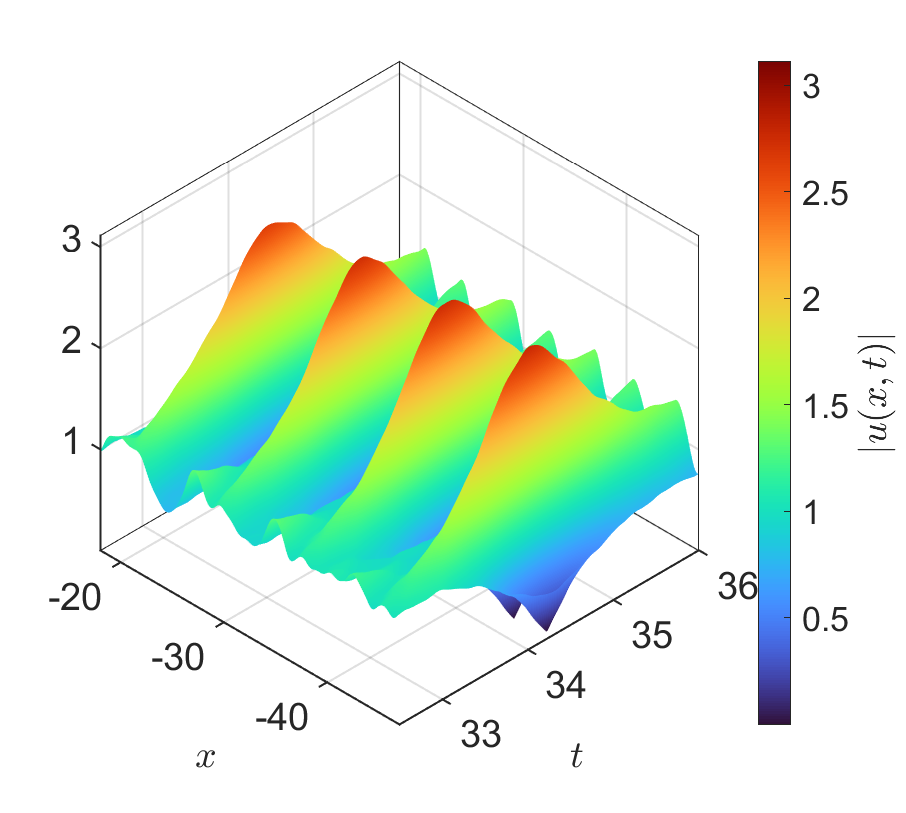}
	\caption{An AKM-like breather for $\gamma_0=0.6$. Left, the white rectangle marks $[-48,-17]\times[32.5,36]$. Middle, enlarged view of the marked region. Right, The 3D surface. (Example 5)}
	\label{fig:lg5_gaussian_akm}
\end{figure}
We first take $\gamma_0=0.6$. The perturbation initially confined to a neighborhood of $x=0$ spreads in both directions. A sequence of narrow ridges develops. We examine three regions of the same wave field. In Figs.\ref{fig:lg5_gaussian_rw}-\ref{fig:lg5_gaussian_akm}, the white rectangles mark these regions in the space-time plot of $|u_h(x,t)|$. The middle and right panels show the local amplitude maps and the corresponding surfaces, respectively.

In Fig.\ref{fig:lg5_gaussian_rw}, a single peak rises to approximately three times the background amplitude near $(x,t)=(-46,28)$. At $t\approx28$, two pronounced troughs flank the peak. This localization in both space $x$ and time $t$ is characteristic of a rogue wave.

In Fig.\ref{fig:lg5_gaussian_km}, the peak moves towards increasing $x$, and the time interval between successive peaks is approximately $3.5$. Such a wave, periodic in both space and time, is characteristic of a Kuznetsov-Ma (KM) breather.

Fig.\ref{fig:lg5_gaussian_akm} shows four peaks that attain
their maxima at nearly the same time, $t\approx34.3$, near
$x=-45,-37,-29$ and $-21$. The distance between neighboring peaks
is approximately $8$. The nearly periodic arrangement in space
is typical of an
Akhmediev-Kuznetsov-Ma (AKM) breather.

By taking different perturbation strengths $\gamma_0 = 0.3, 0.6$ and $1.2$, Fig.\ref{fig:lg5_gaussian_invariants and error} demonstrates that our numerical scheme precisely preserves the three conserved quantities (mass, energy, and momentum) over the time interval $[0,50]$, with deviations reaching the order of $10^{-10}$, $10^{-11}$, and $10^{-12}$, respectively.
	\begin{figure}[!htbp]
		\centering
		\includegraphics[width=0.32\linewidth]{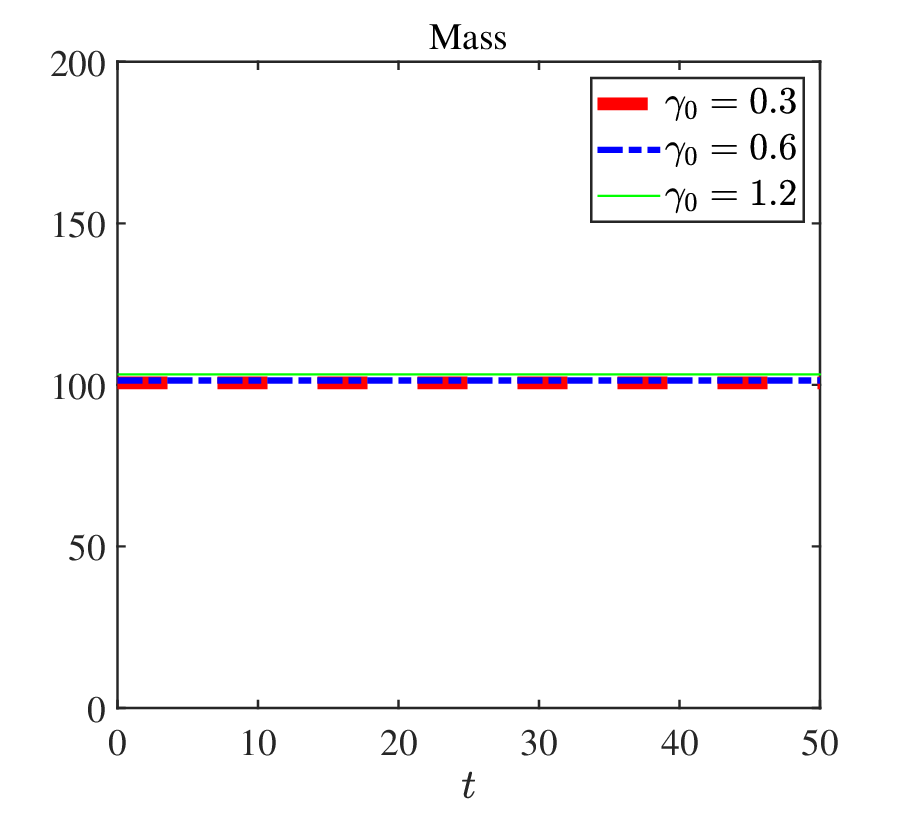}\hfill
		\includegraphics[width=0.32\linewidth]{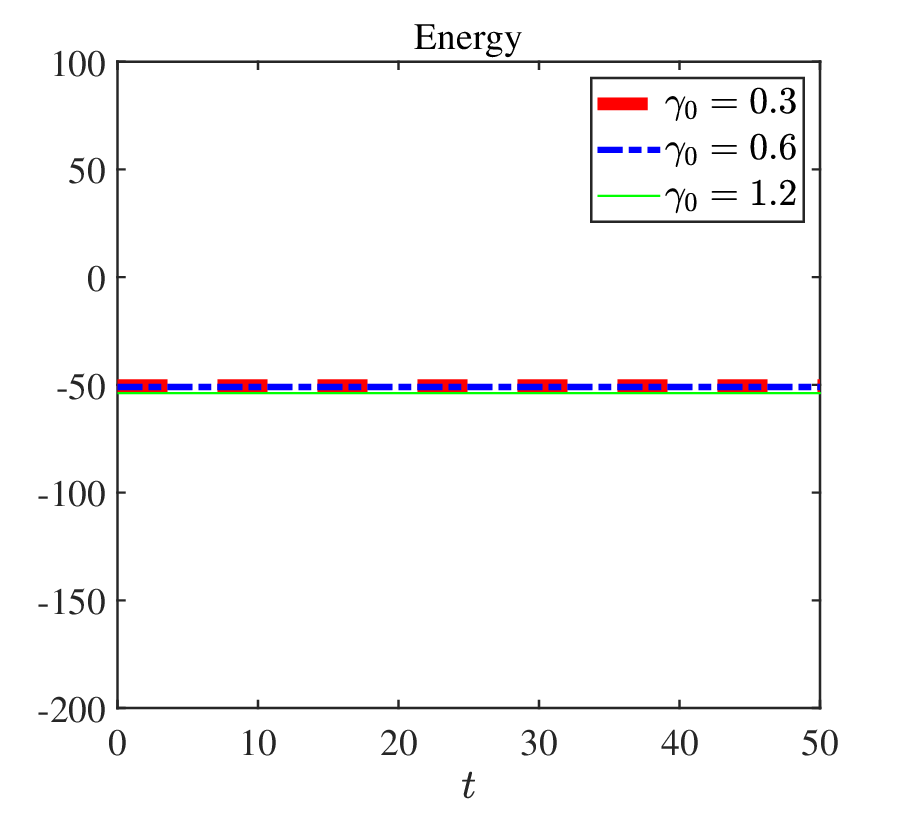}\hfill
		\includegraphics[width=0.32\linewidth]{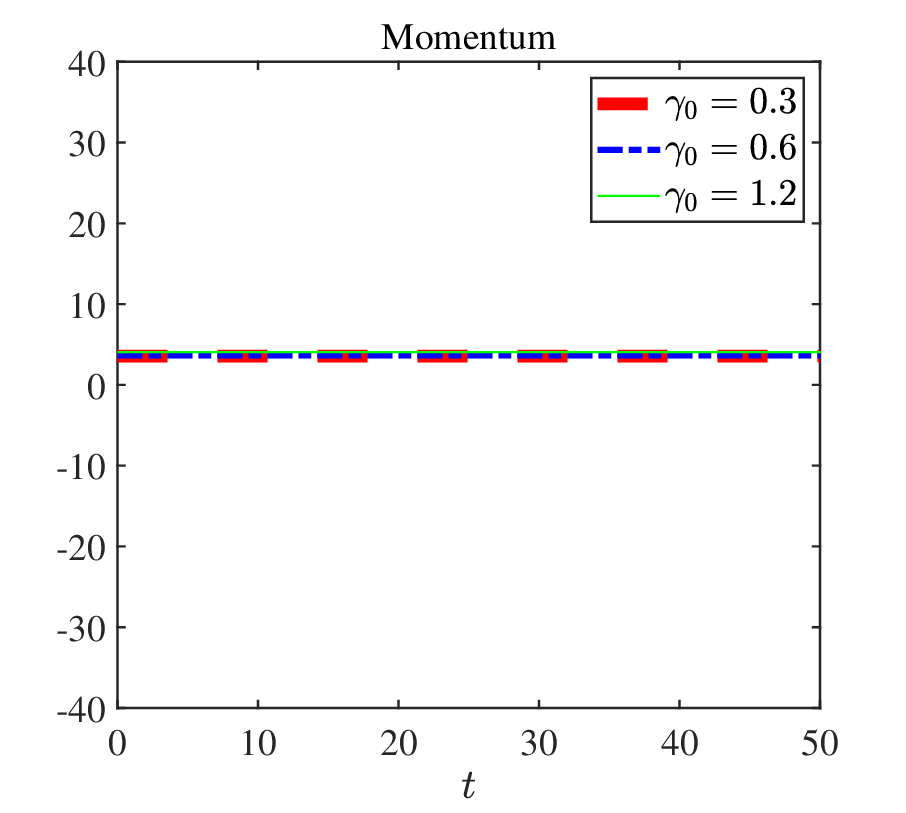}
		\vspace{0.4em}
		\centering
		\includegraphics[width=0.32\linewidth]{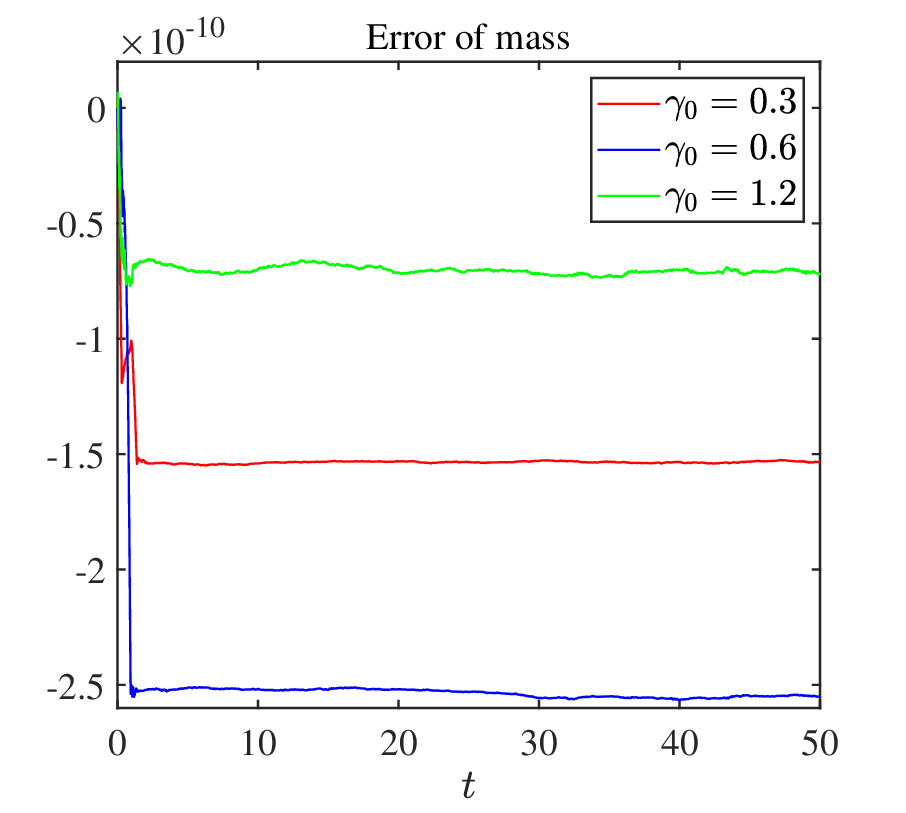}\hfill
		\includegraphics[width=0.32\linewidth]{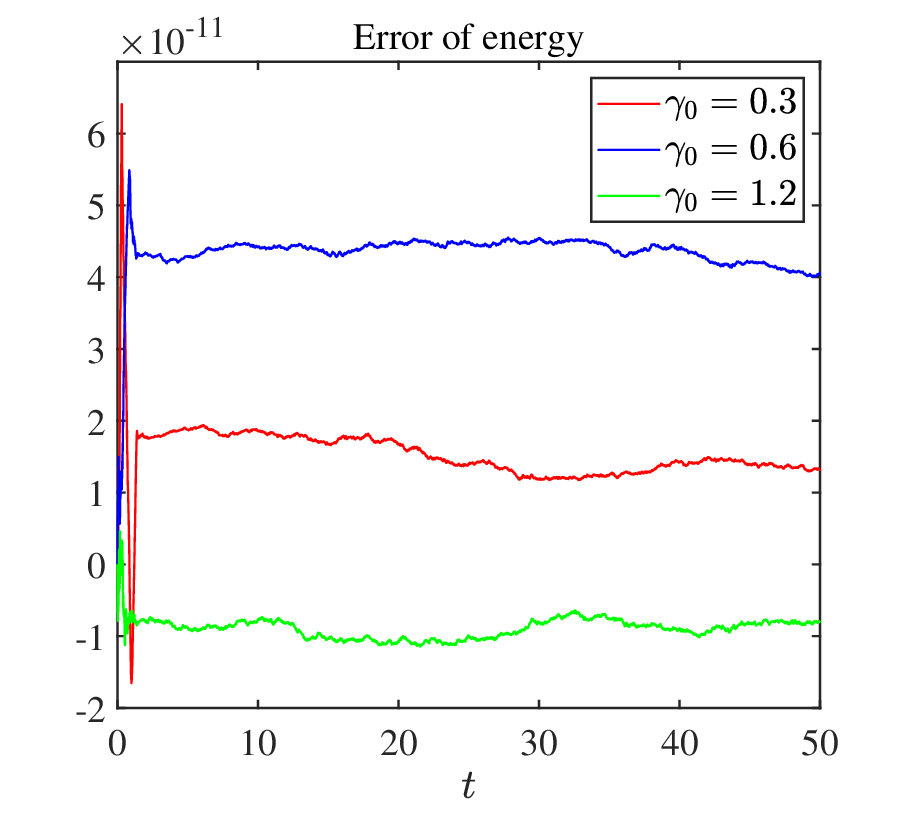}\hfill
		\includegraphics[width=0.32\linewidth]{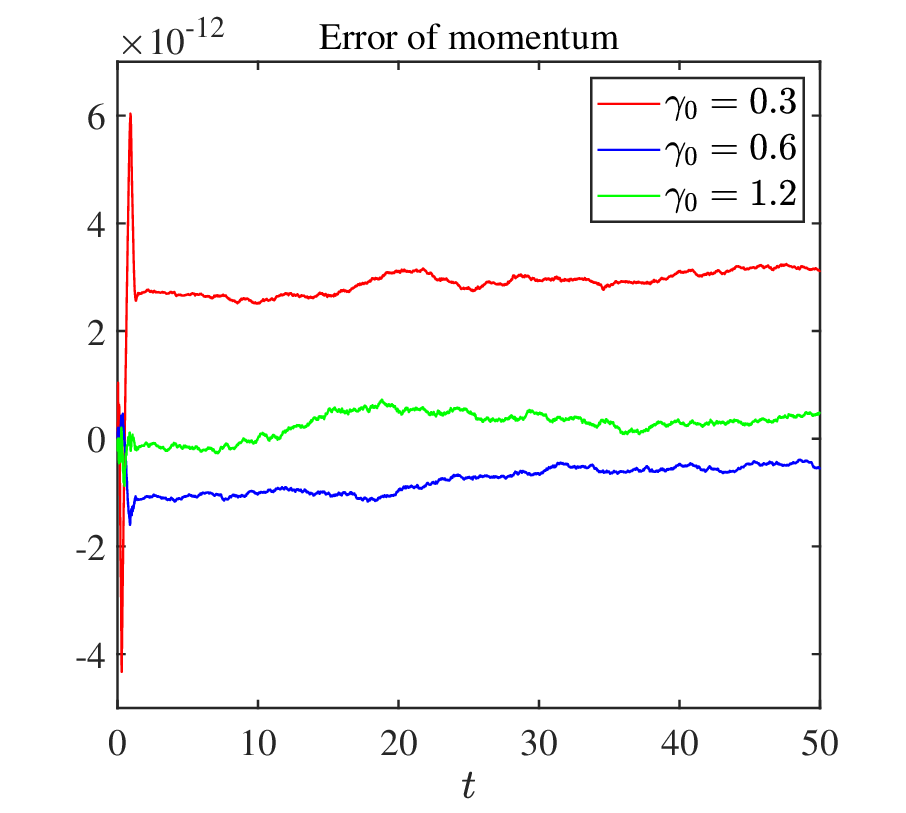}
		\caption{
			Discrete mass, energy, and momentum (top, left to right) for
			$\gamma_0 = 0.3,0.6$ and $1.2$.
			The bottom row gives the signed deviations
			from the initial value of each run. (Example 5)}
		\label{fig:lg5_gaussian_invariants and error}
	\end{figure}
	
\end{example}

\begin{example}[Statistical properties of rogue waves under initial condition \eqref{random_2}]\label{ex:lg5_random_wave}
	In this example, we consider the
	SSNLSE \eqref{eqn:ssnls} on $\Omega=(-L/2,L/2)$ with the initial value
	\begin{align*}
		u_0(x)=1+\mu\mathbb{I}(x).
	\end{align*}
	The real and imaginary parts of $\mathbb{I}(x)$  are taken as $N(0,1)-$Gaussian distributed and Gaussian correlated functions \cite{rosenblatt2000gaussian} with variable correlation length $L_c$. Unless otherwise specified, we take $L_c=1.2$, $\alpha=-1$ and
	$\beta=-0.07$. We apply the proposed scheme
	\eqref{eqn:itfem_ssnls} with $p=3$, $k=2$, $\tau=0.01$ and $T=50$. We primarily investigate the influence of the initial perturbation strength $\mu$ and correlation length $L_c$ on rogue wave formation, as well as the effect of self-steepening $\beta$ on the wave spectrum $S_k$. Additionally, we test the structure-preserving properties of the proposed method.
	
	\begin{itemize}
		\item [i)] \textbf{Structure-preserving test.} By taking different random perturbation strengths $\mu = 0.1, 0.5$ and $1$, Fig.\ref{fig:lg5_conservation} demonstrates that our numerical scheme precisely preserves the three conserved quantities (mass, energy, and momentum) over the time interval $[0, 50]$, with deviations reaching the order of $10^{-11}$, $10^{-11}$, and $10^{-12}$, respectively.
		\begin{figure}[htbp]
			\centering
			\includegraphics[width=0.32\linewidth]{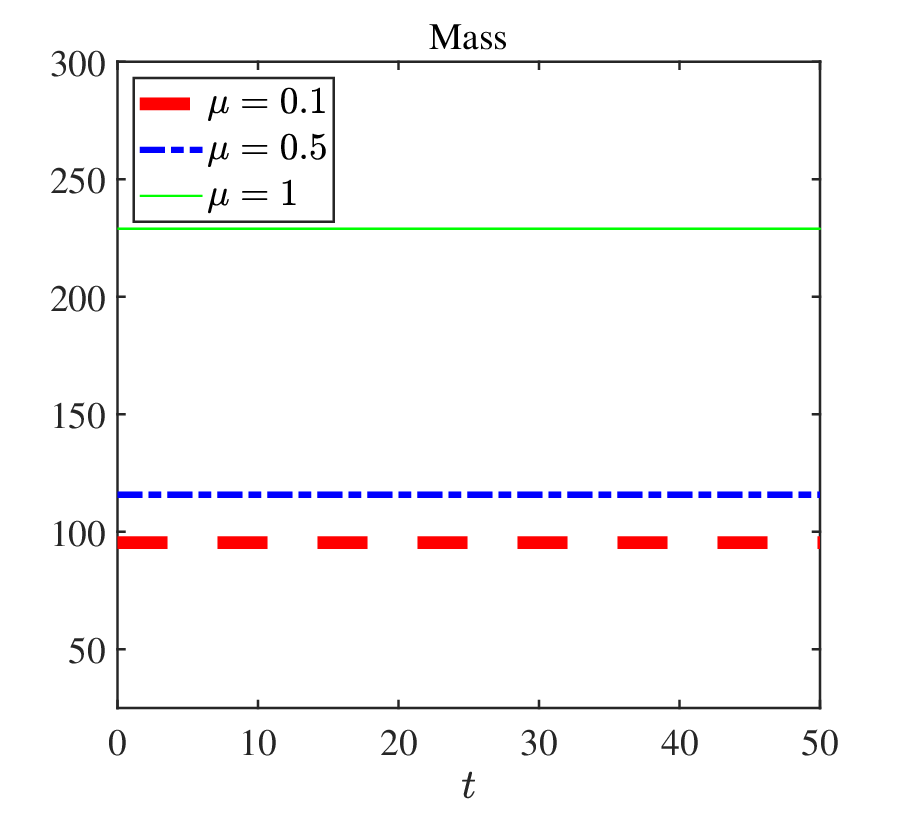}\hfill
			\includegraphics[width=0.32\linewidth]{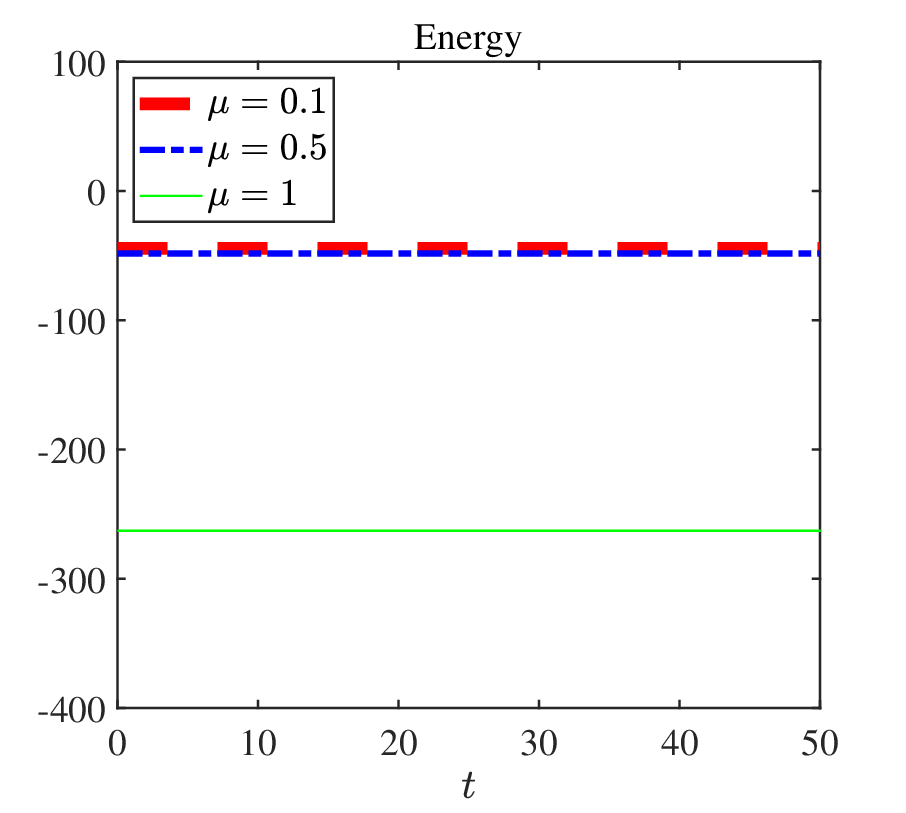}\hfill
			\includegraphics[width=0.32\linewidth]{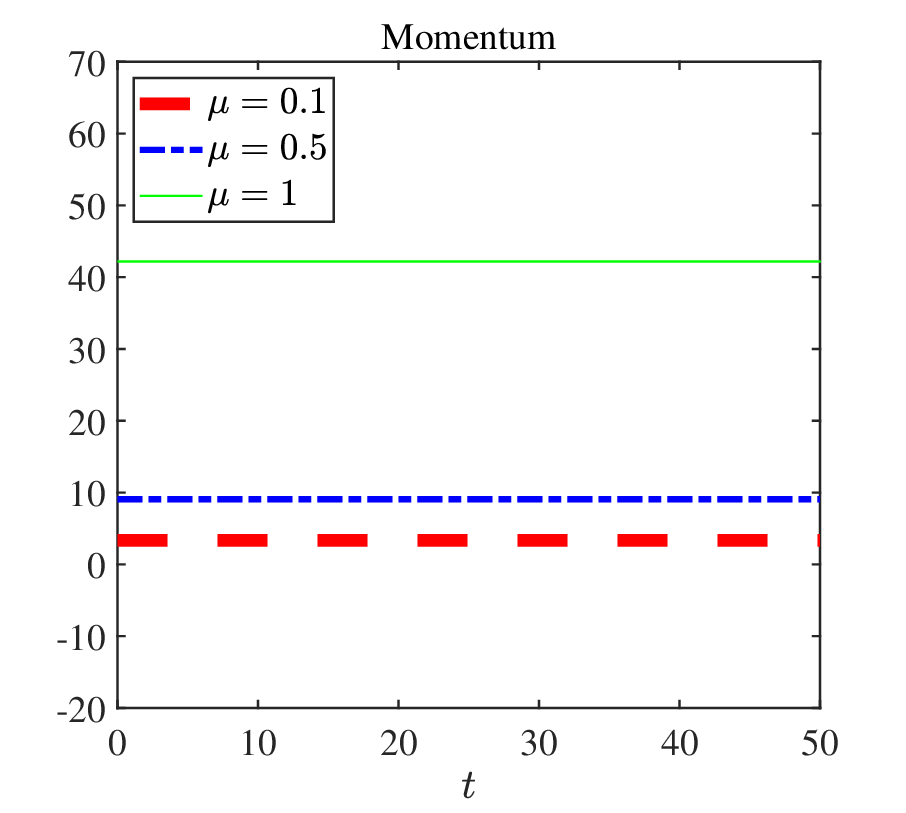}
			
			\smallskip
			\includegraphics[width=0.32\linewidth]{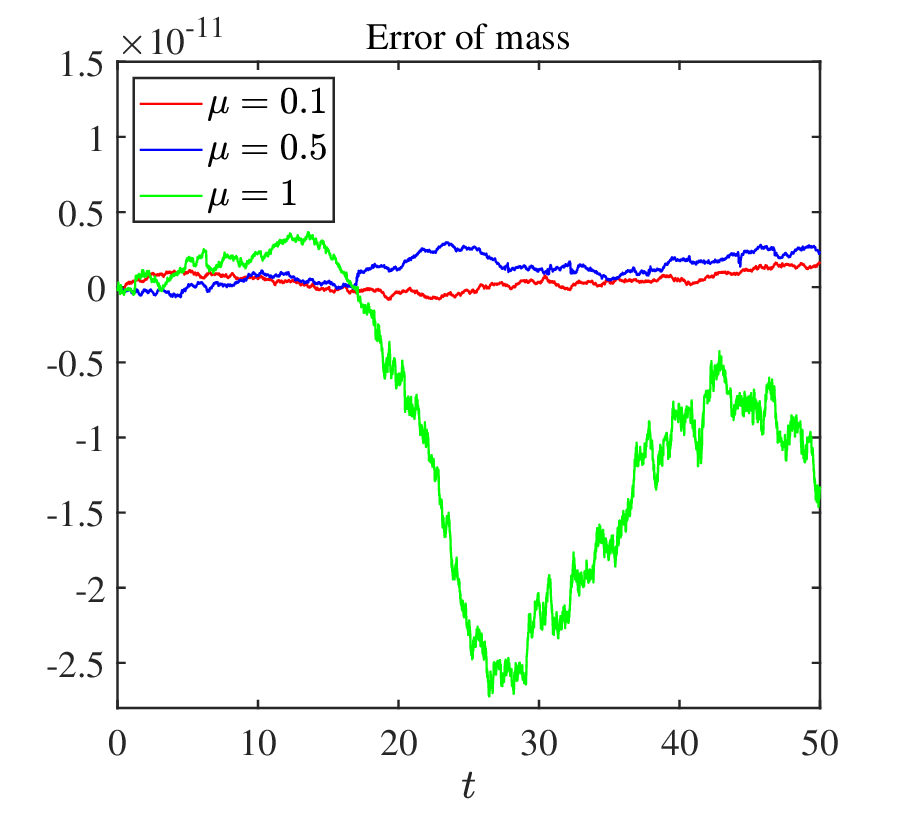}\hfill
			\includegraphics[width=0.32\linewidth]{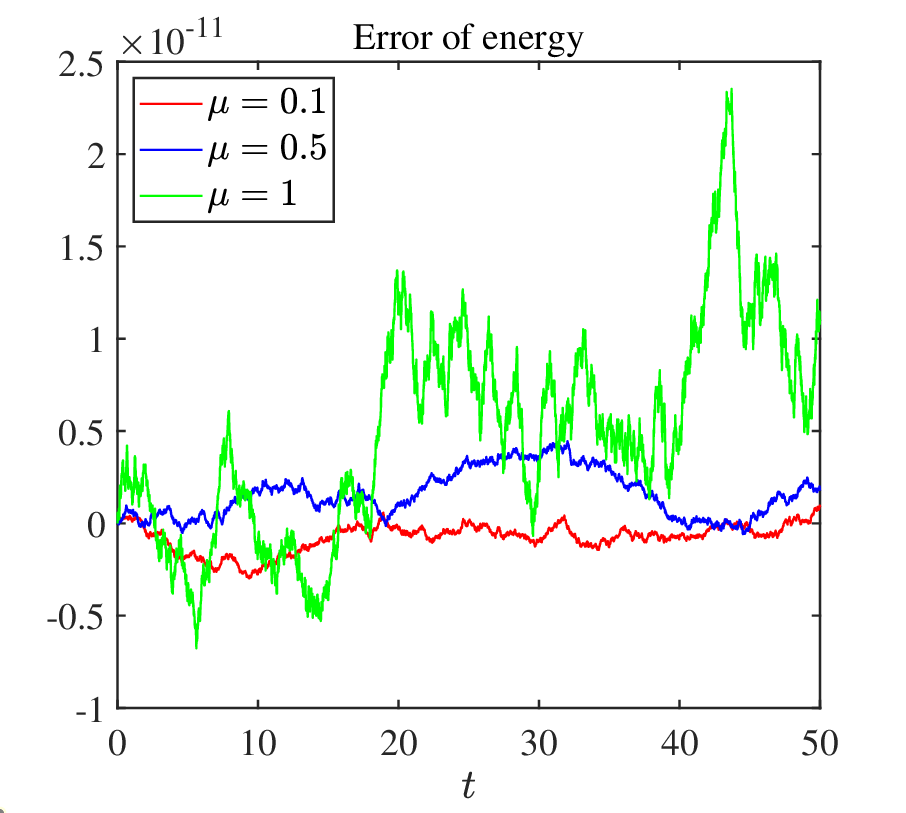}\hfill
			\includegraphics[width=0.32\linewidth]{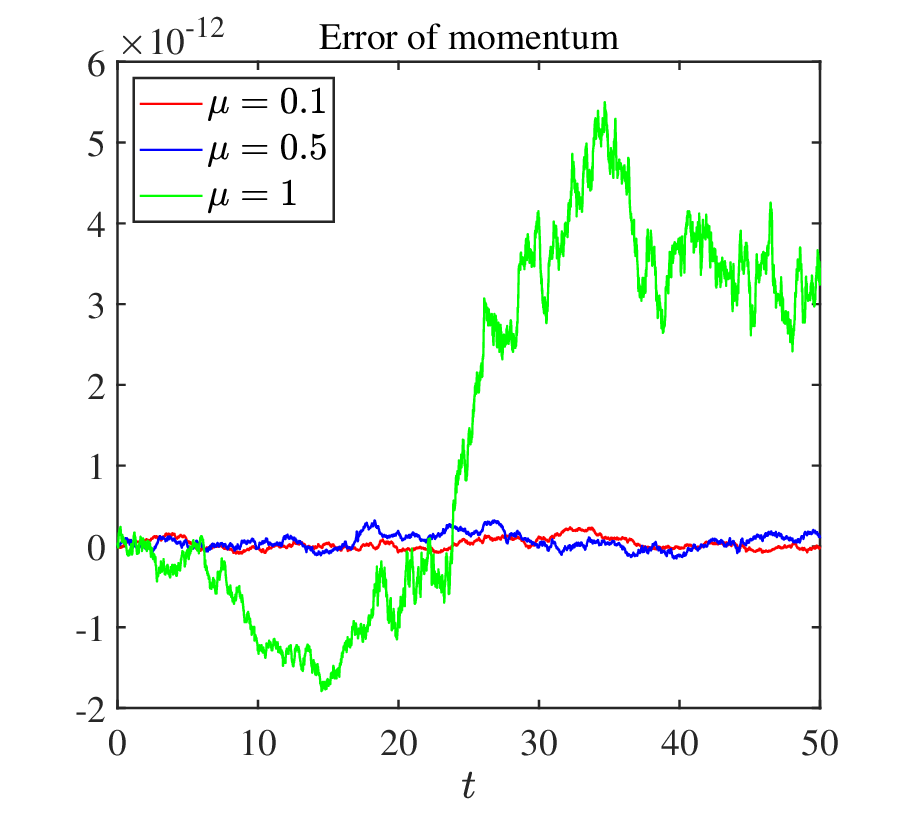}
			\caption{
			Discrete mass, energy, and momentum (top, left to right) for
			$\mu = 0.1,0.5$ and $1$.
			The bottom row gives the signed deviations
			from the initial value of each run. (Example 6)}
			\label{fig:lg5_conservation}
		\end{figure}
		
		\item [ii)] \textbf{\upshape Evolution of the wave field and local wave profiles.}
		We take $L=100$ and $h=0.05$. For the same realization of
		$\mathbb{I}(x)$, we take $\mu=0.1$, $0.5$ and $1$ in the left,
		middle and right columns of Fig.\ref{fig:lg5_evolution},
		respectively. The upper panels show the evolution of
		$|u_h(x,t)|$, while the lower panels give
		3D views of some local wave profiles.
		
		As can be seen from Fig.\ref{fig:lg5_evolution} (top row), the evolution of the field is determined by the relative populations of breathers and solitons within the chaotic wave field. For $\mu = 0.1$ (left), the chaotic wave field is dominated by breathers (indicated by the white rectangular regions). For $\mu = 0.5$ (middle), the chaotic wave field is jointly dominated by breathers (indicated by the white rectangular regions) and solitons (indicated by the red rectangular regions). For $\mu = 1$ (right), the chaotic wave field is dominated by solitons (indicated by the red rectangular regions). Throughout this process, the transition of the wave components from breathers to solitons alters the chaotic pattern.
		
		Rogue waves arise from the mutual interactions between breathers or solitons. As can be seen from the lower row of Fig.\ref{fig:lg5_evolution}, for $\mu = 0.1$ (left), a peak with an amplitude of approximately $3.38$ appears near $(x,t)=(32,14)$ and subsequently subsides. Its amplitude exceeds three times the unit background value, which is characteristic of a rogue wave. For $\mu = 0.5$ (middle), the highest amplitude in the region reaches $5.12$. For $\mu = 1$ (right), the highest amplitude in the region reaches $6.9$. These panels clearly demonstrate that solitons generate the highest-amplitude waves within the chaotic pattern. Over the entire space-time grid, the maximum amplitudes are $3.63$, $5.77$, and $10.16$, respectively. This phenomenon indicates that as $\mu$ increases, the peaks become higher.

\begin{figure}[H]
	\centering
	\includegraphics[width=0.32\linewidth]{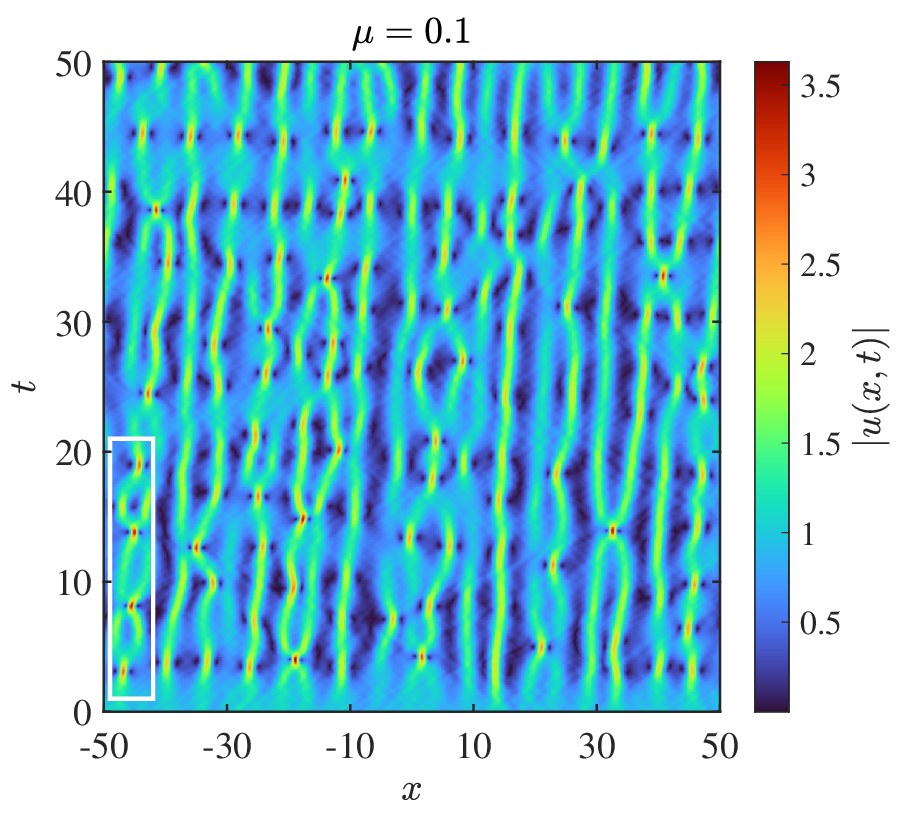}\hfill
	\includegraphics[width=0.32\linewidth]{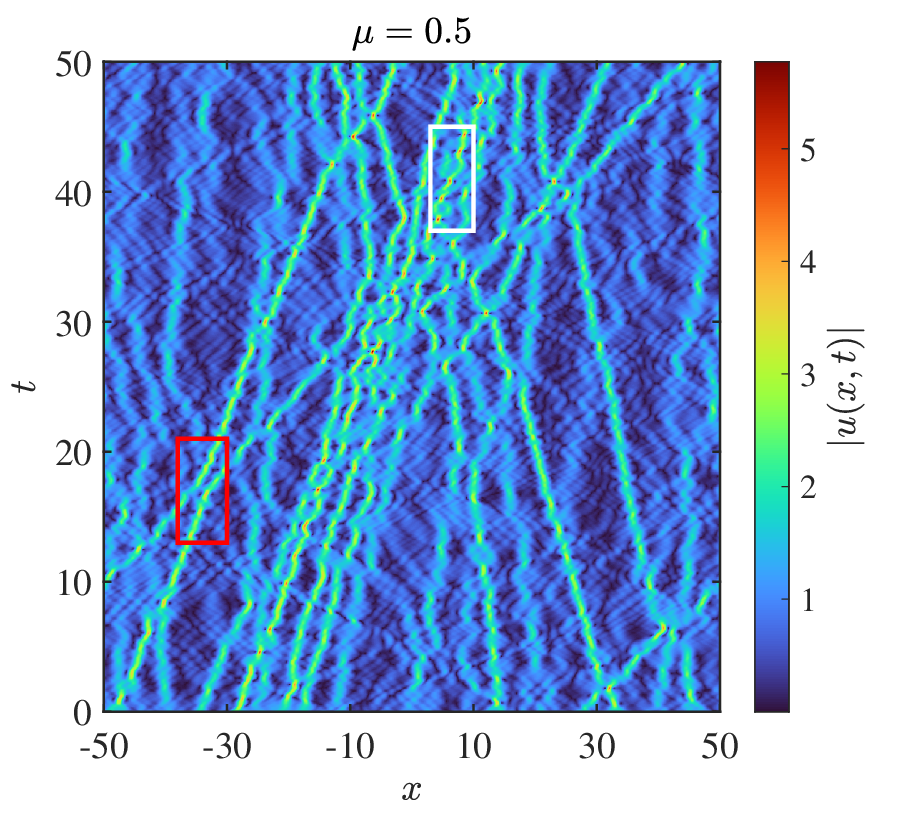}\hfill
	\includegraphics[width=0.32\linewidth]{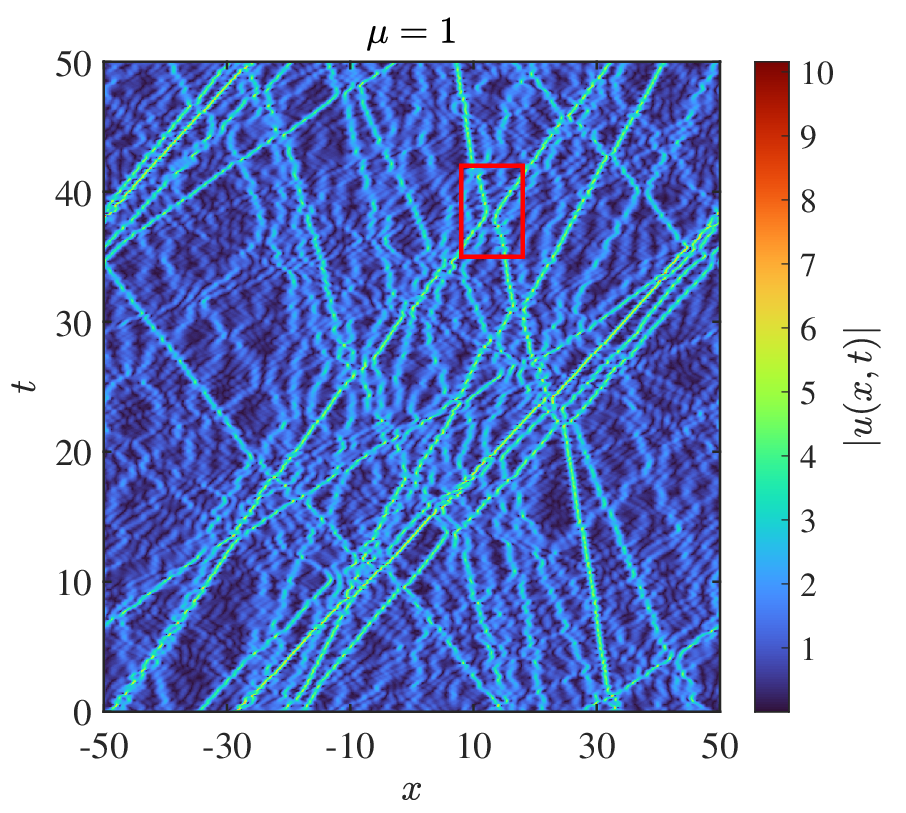}
	
	\smallskip
	\includegraphics[width=0.32\linewidth]{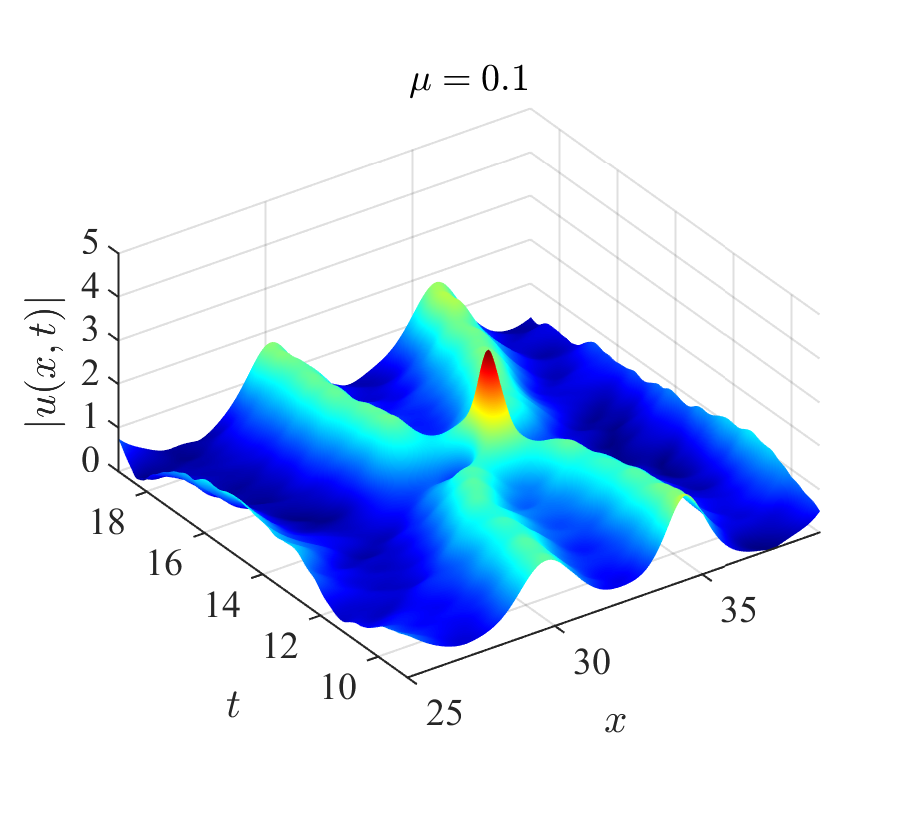}\hfill
	\includegraphics[width=0.32\linewidth]{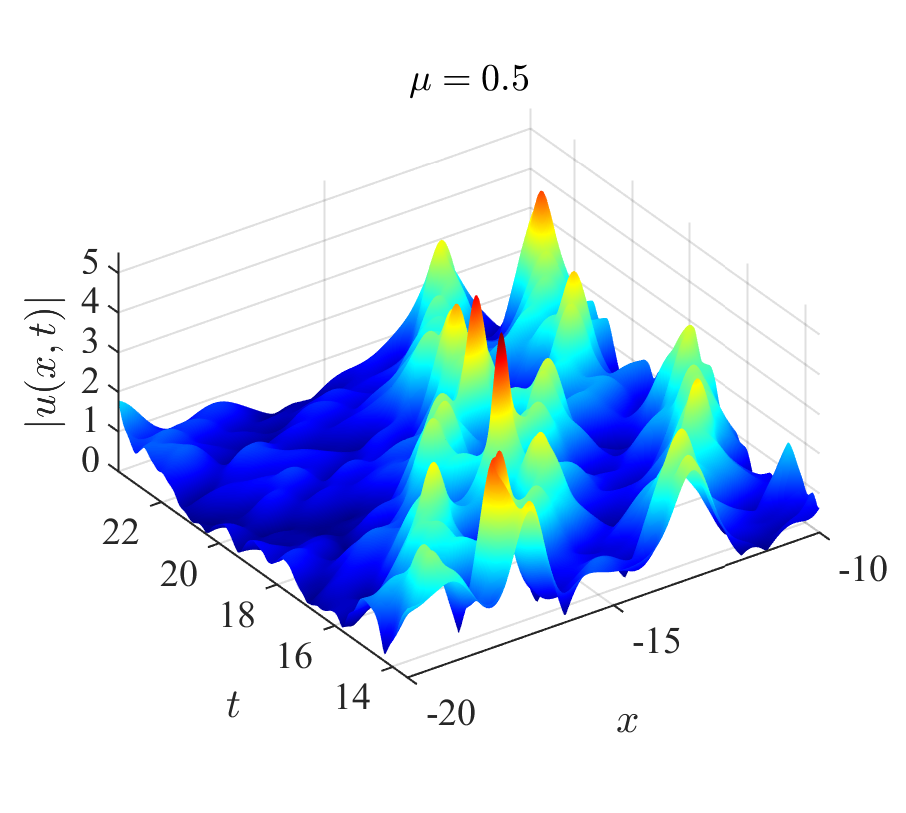}\hfill
	\includegraphics[width=0.32\linewidth]{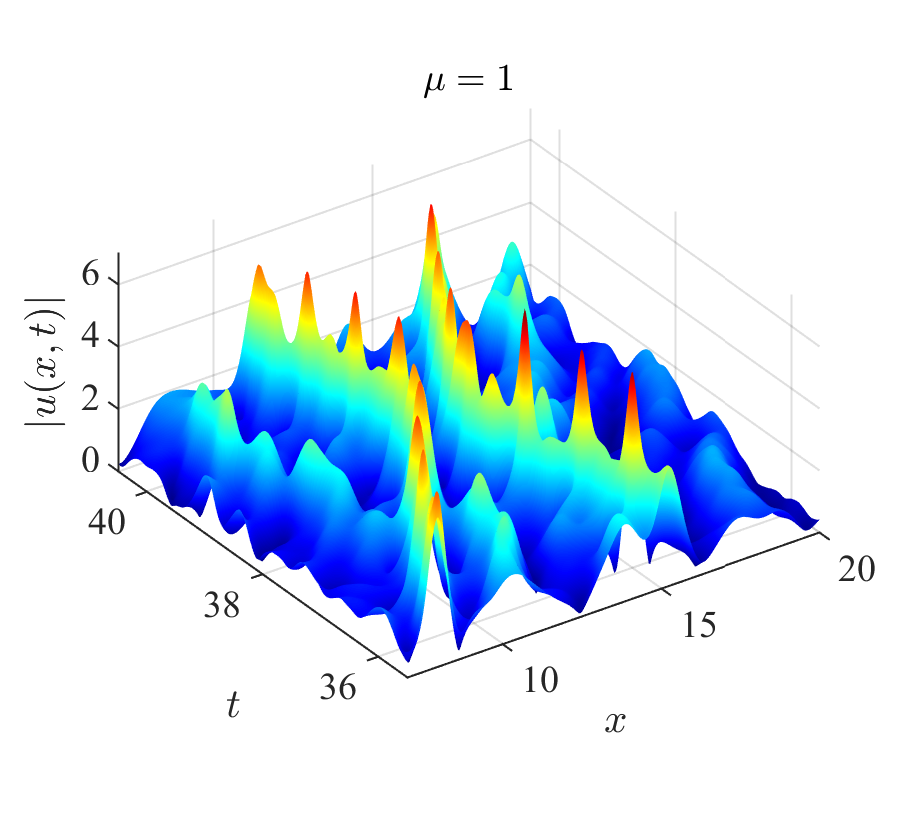}
	\caption{Amplitude $|u_h(x,t)|$ for $\mu=0.1$, $0.5$, and $1$
		(top, left to right). The lower row shows the windows
		$[25,39]\times[9,19]$, $[-20,-10]\times[13.5,23.5]$, and
		$[7,20]\times[35.5,40.5]$ in the $(x,t)$ plane. (Example 6)}
	\label{fig:lg5_evolution}
\end{figure}

		\item [iii)] \textbf{\upshape Evolution of the mean peak amplitude.}
		We define the expression for the mean peak amplitude as follows 
		\begin{align*}
			\langle A_{\rm peak}(t)\rangle
			=\frac{1}{V}\sum_{m=1}^{V}\max_i |u_h^{(m)}(x_i,t)|,
		\end{align*}
		where $\langle\cdot \rangle$ denotes averaging over the ensemble of 
		initial conditions, $x_i$ are the finite element nodes and $u_h^{(m)}$ means the numerical solution for the $m-$th realization. In this test, we take $L=24$, $h=0.1$, $V=1000$ and
		$\mu=0.2,0.4,0.6,0.8,1$. The curve trends in Fig.\ref{fig:lg5_statistics} (upper left) indicate that, for different $\mu$, the maximum field amplitude initially exhibits exponential growth until reaching its maximum, which is consistent with the theory of MI \cite{congy2024statistics}. Finally, all curves reach an asymptotically stable state after a certain time, reflecting the separation process between solitons and radiation waves. Furthermore, a larger $\mu$ results in an earlier arrival at the steady state and a higher maximum amplitude.
		
		\item [iv)] \textbf{\upshape Skewness and kurtosis.} 
		To describe the evolution of the turbulent wave field, we further compute the skewness  $M_3$ (Normalized third-order moments) and kurtosis $M_4$ (Normalized fourth-order moments) \cite{agafontsev2015integrable,zhang2024dynamical}
		\begin{align*}
			M_3(t)=\frac{\sigma_3(t)}{\sigma_2^{3/2}(t)},\qquad
			M_4(t)=\frac{\sigma_4(t)}{\sigma_2^2(t)},
		\end{align*}
		where $\sigma_j(t)=\left\langle\widehat{|u_h(\cdot,t)|^j}\right\rangle$, and $\widehat{u}=\frac{1}{L}\int_{-L/2}^{L/2} u(x)\mathrm{d}x$.
		The upper right and lower left panels of Fig.\ref{fig:lg5_statistics} indicate that, for different perturbation strengths $\mu$, the initial skewness and kurtosis exhibit exponential growth, which is consistent with MI theory. Furthermore, larger values of $\mu$ result in higher skewness and kurtosis, indicating an increase in right-skewness and heavier tails in the wave amplitude distribution, which implies a higher probability of rogue wave events.
		
		\item [v)] \textbf{\upshape Effect of the initial perturbation strength $\mu$ on $\mathcal{P}(I)$.} We investigate the probability density function $\mathcal{P}(I)$ of the field intensity at $t = 50$. As shown in Fig.\ref{fig:lg5_statistics} (bottom right) , the curves intersect at small values of $I$ and gradually separate at larger values of $I$. The $\mathcal{P}(I)$ decays more slowly under stronger perturbations $\mu$; that is, an increase in $\mu$ elevates the tail of the corresponding $\mathcal{P}(I)$. Combined with Fig.\ref{fig:lg5_evolution}, this indicates that a higher relative density of solitons leads to an increased probability of rogue wave occurrence.
		
		\begin{figure}[H]
			\centering
			\includegraphics[width=0.42\linewidth]{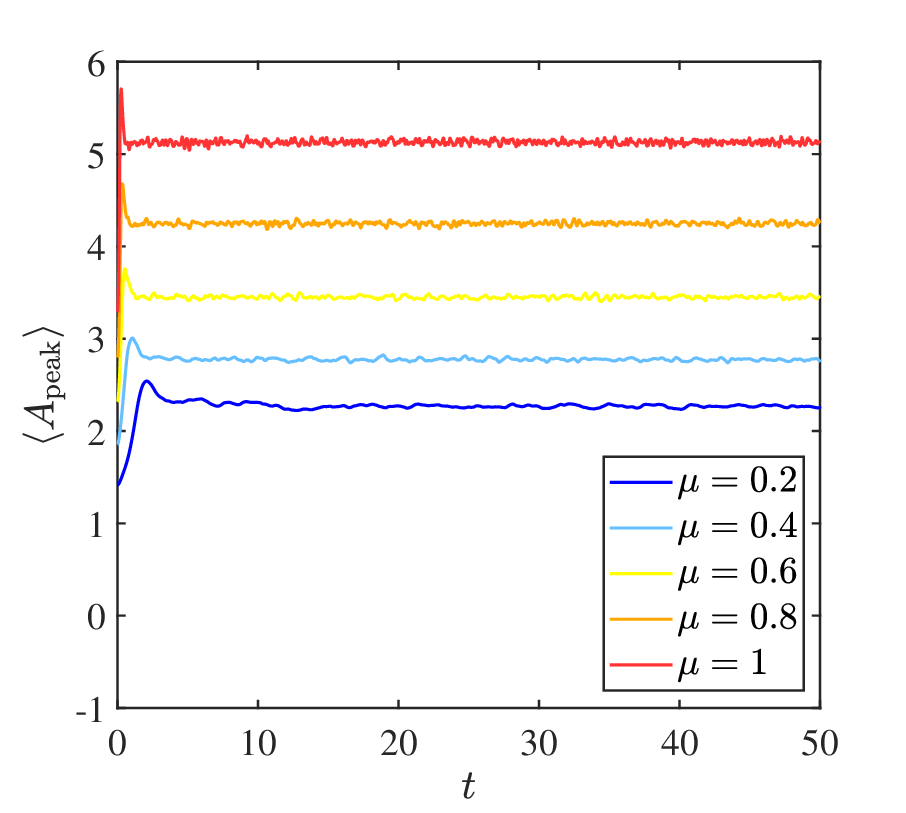}\hspace{0.03\linewidth}
			\includegraphics[width=0.42\linewidth]{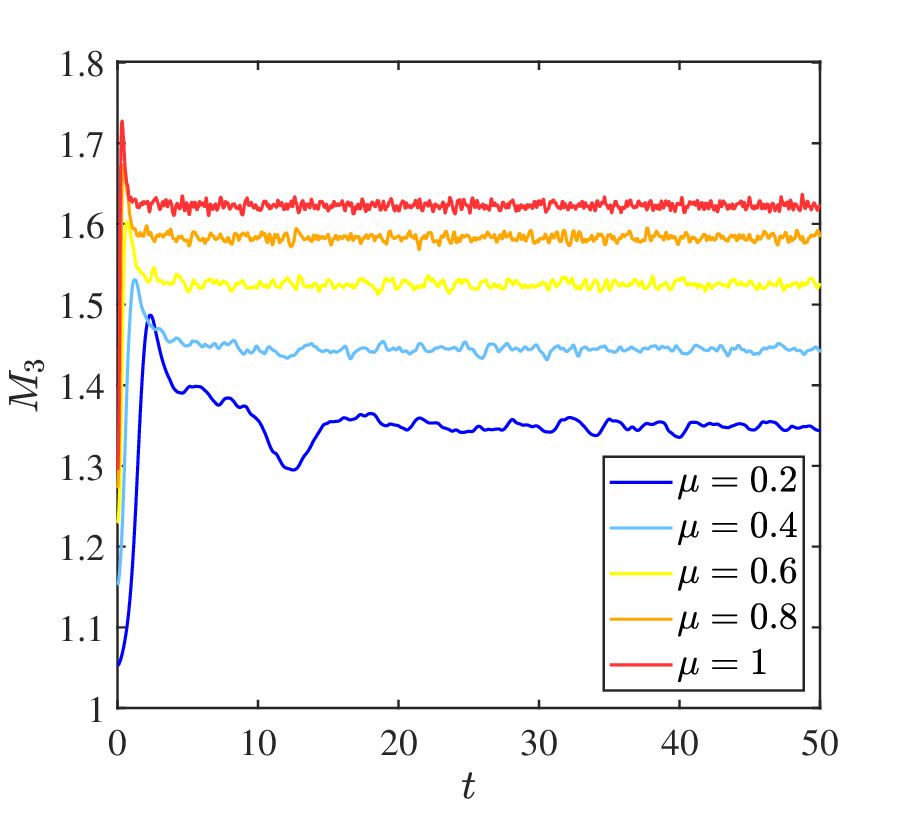}
			\smallskip
			\includegraphics[width=0.42\linewidth]{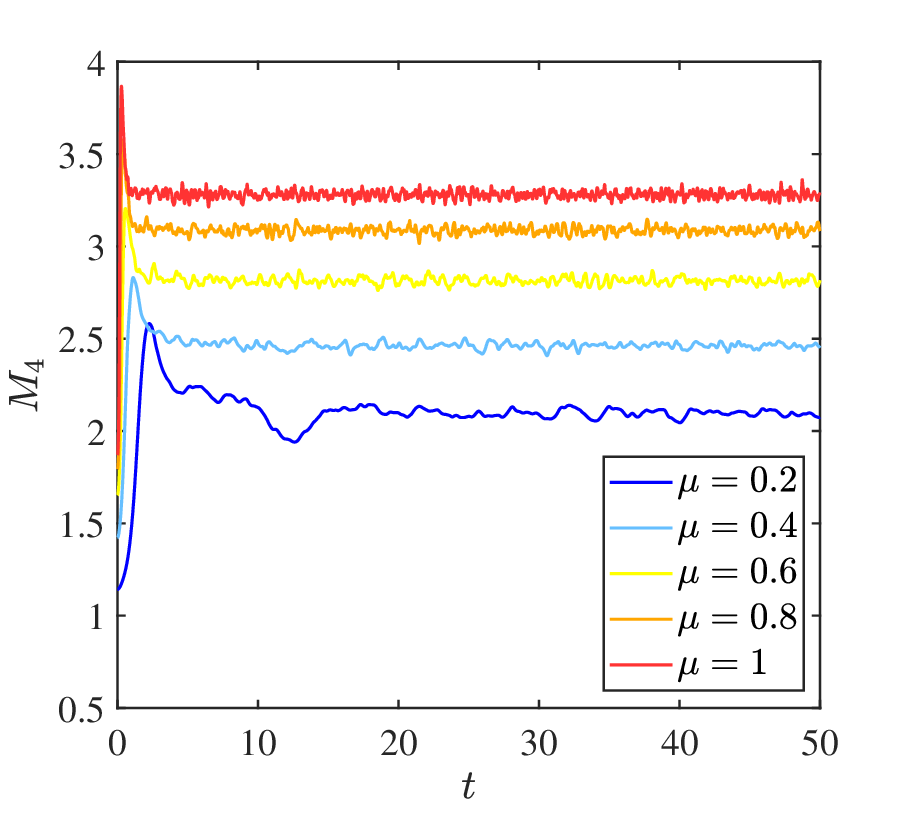}\hspace{0.03\linewidth}
			\includegraphics[width=0.42\linewidth]{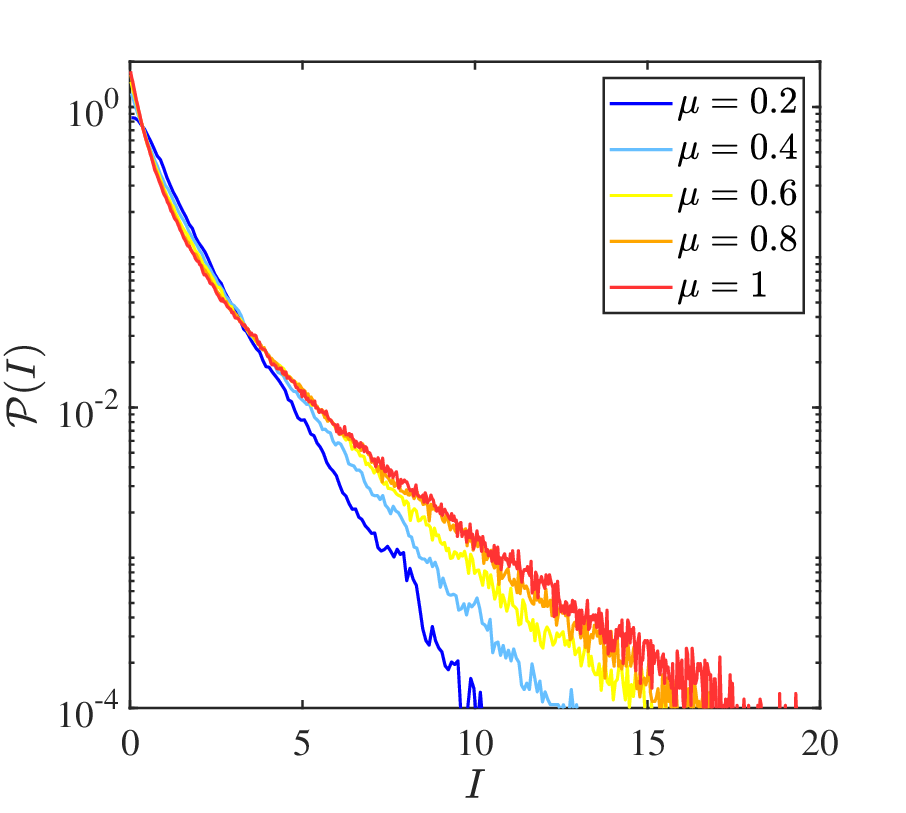}
			\caption{Mean peak amplitude (upper left), skewness $M_3$ (upper right), kurtosis $M_4$ (lower left) and probability density function of $I=|u_h(x,50)|^2$ (lower right) for $\mu=0.2,0.4,0.6,0.8,1$ with $L_c=1.2$ and $\beta=-0.07$. The vertical axis in the lower right panel is logarithmic. (Example 6)}
			\label{fig:lg5_statistics}
		\end{figure}
		
		\item [vi)] \textbf{\upshape Autocorrelation function of the wave intensity.}
		In order to explore the nonlinear stage of the MI, we examine the autocorrelation function of the field intensity $I = |\psi(x,t)|^2$, i.e.,
		\begin{align}
			g^{(2)}(x) =
			\frac{\langle \corrhat{I(\eta,t)I(\eta-x,t)} \rangle}
			{\langle \widehat{I(\eta,t)} \rangle^2},
			\label{Autocorrelation_function}
		\end{align}
		which represents the second-order degree of coherence \cite{gelash2019bound}. Comparing the definition of $M_4$ with the expression \eqref{Autocorrelation_function} reveals that, when $x = 0$, the autocorrelation function $g^{(2)}(0)$ is equal to the kurtosis $M_4$. As shown in Fig.\ref{fig:lg5_correlation}(upper left), the initial autocorrelation function exhibits only a slight oscillation at $x = 0$. During the evolution process, it presents an oscillatory structure around unity, and the oscillation amplitude gradually increases (see Figs.\ref{fig:lg5_correlation}(lower left)-\ref{fig:lg5_correlation}(lower right)). After $t = 20$, the oscillatory structure remains stable, which reveals the robustness of the quasi-periodicity of the MI process. Moreover, the function values at $x = 0$ across the six panels are consistent with the corresponding values of $M_4$ at six different times shown in the lower left corner of Fig.\ref{fig:lg5_statistics} for $\mu = 0.2$, which is consistent with the analysis at the beginning of this paragraph.
		
		\begin{figure}[H]
			\centering
			\includegraphics[width=0.32\linewidth]{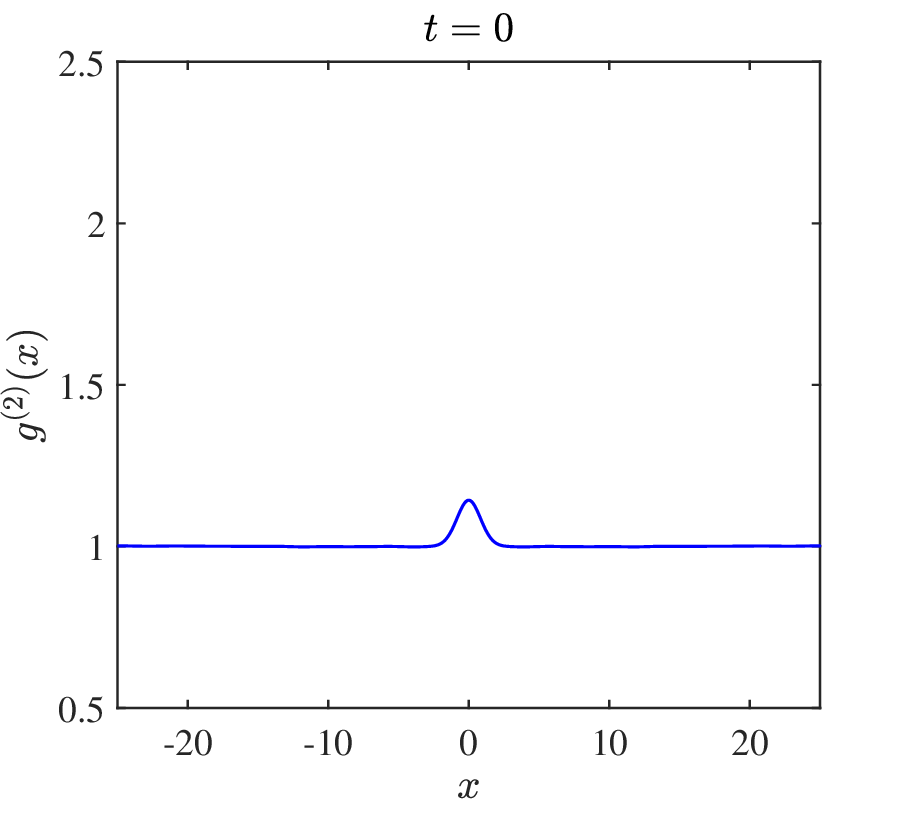}\hfill
			\includegraphics[width=0.32\linewidth]{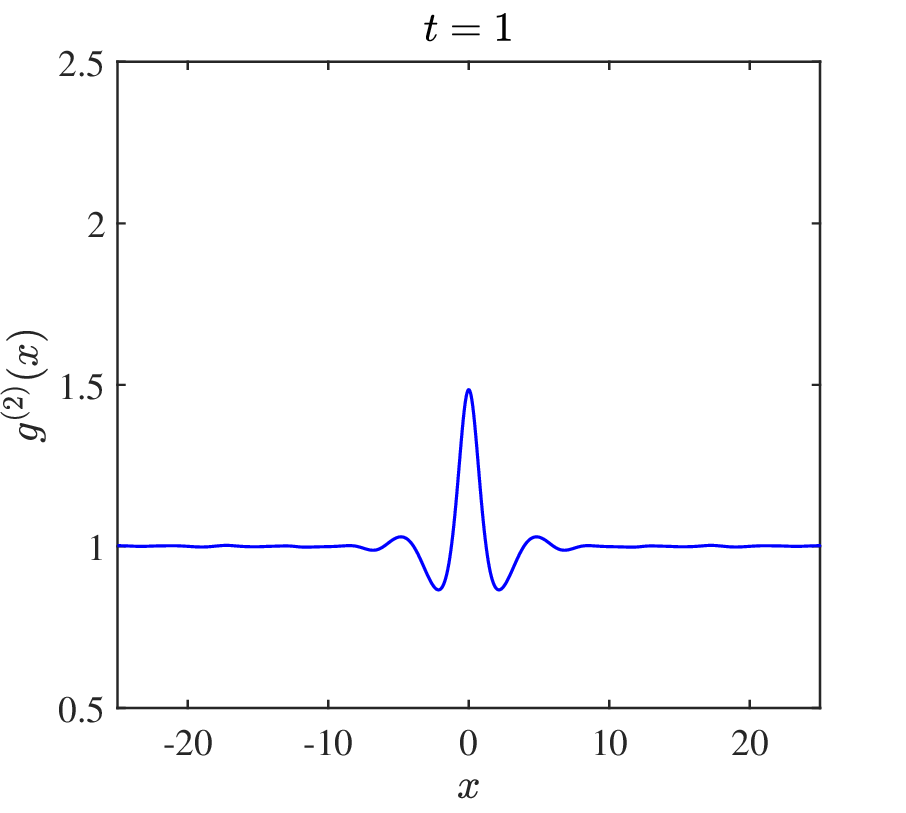}\hfill
			\includegraphics[width=0.32\linewidth]{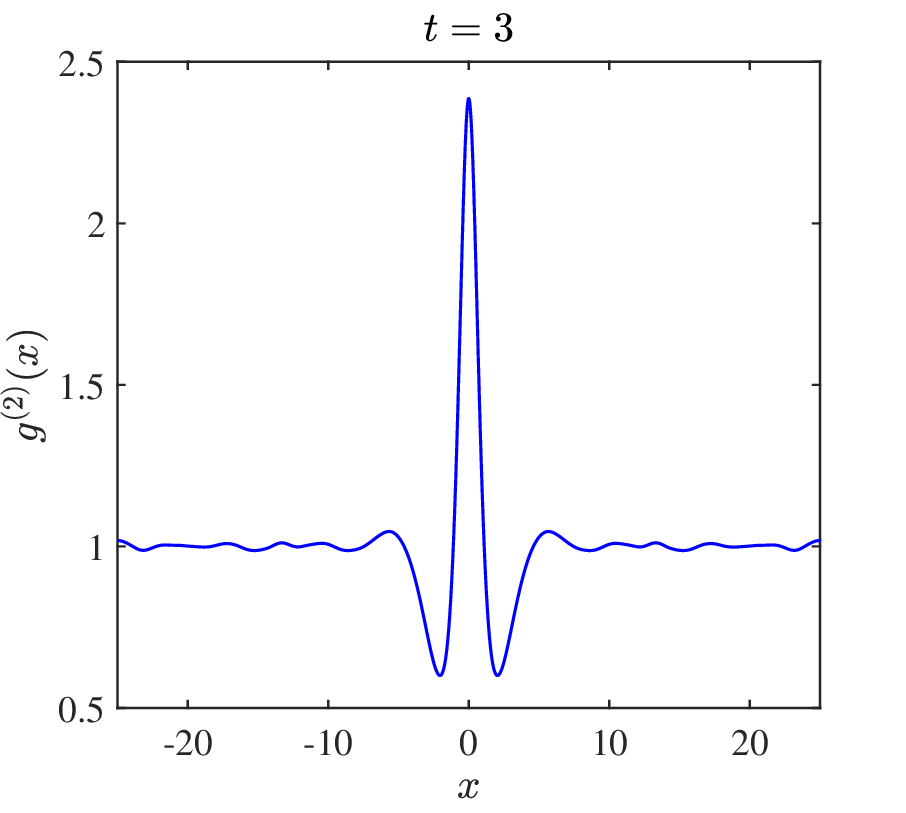}
			
			\smallskip
			\includegraphics[width=0.32\linewidth]{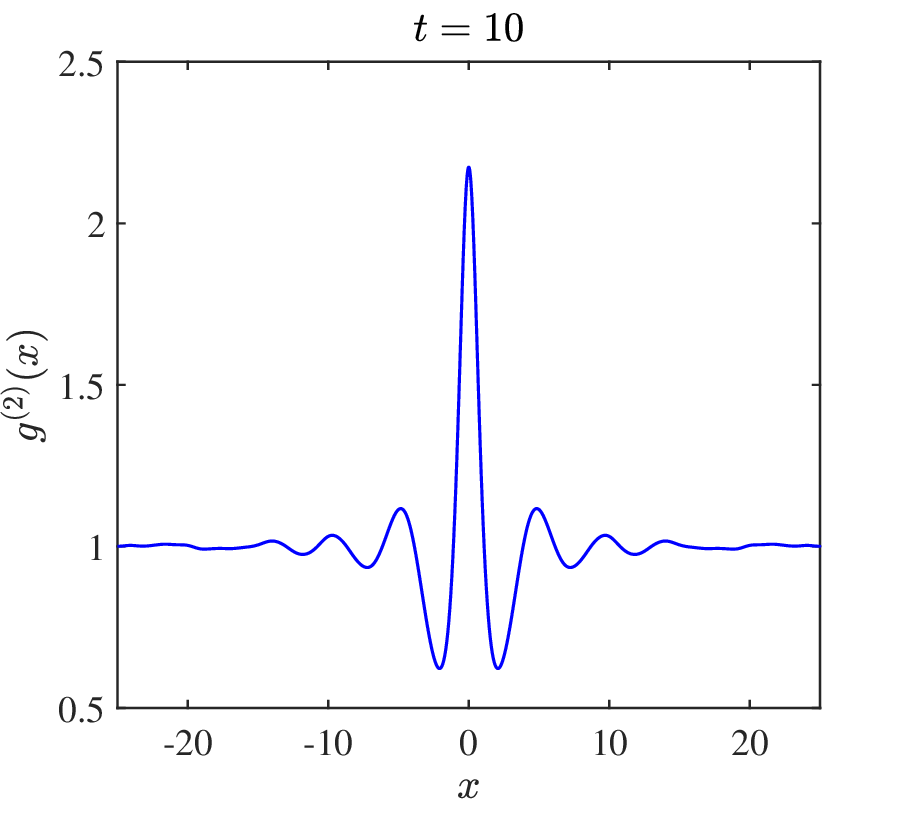}\hfill
			\includegraphics[width=0.32\linewidth]{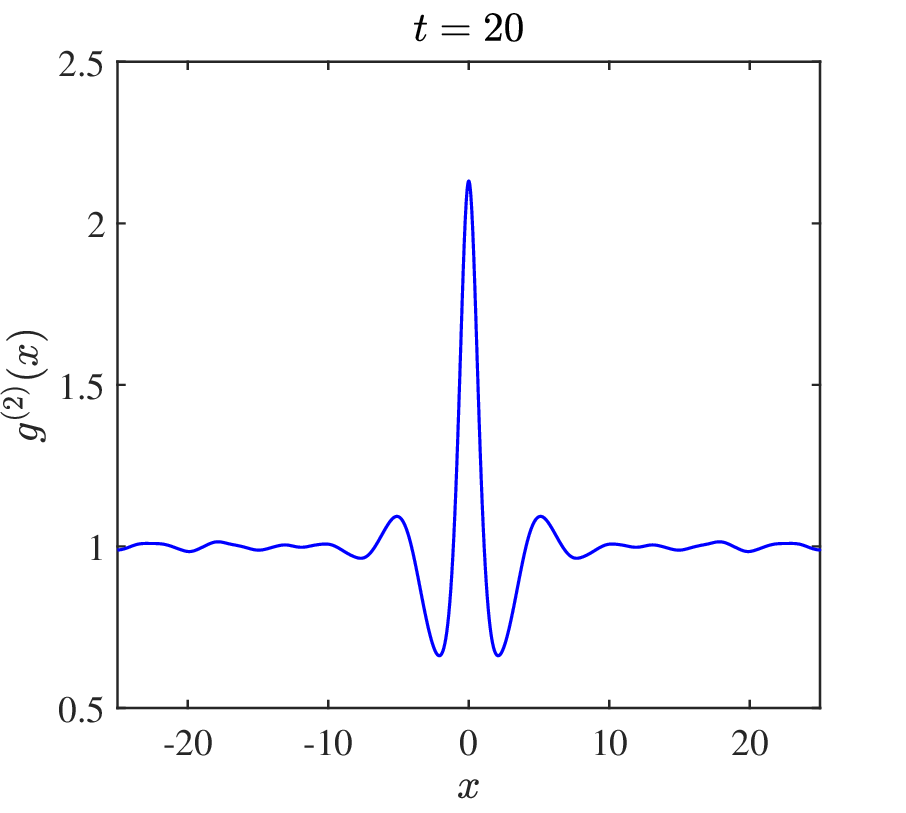}\hfill
			\includegraphics[width=0.32\linewidth]{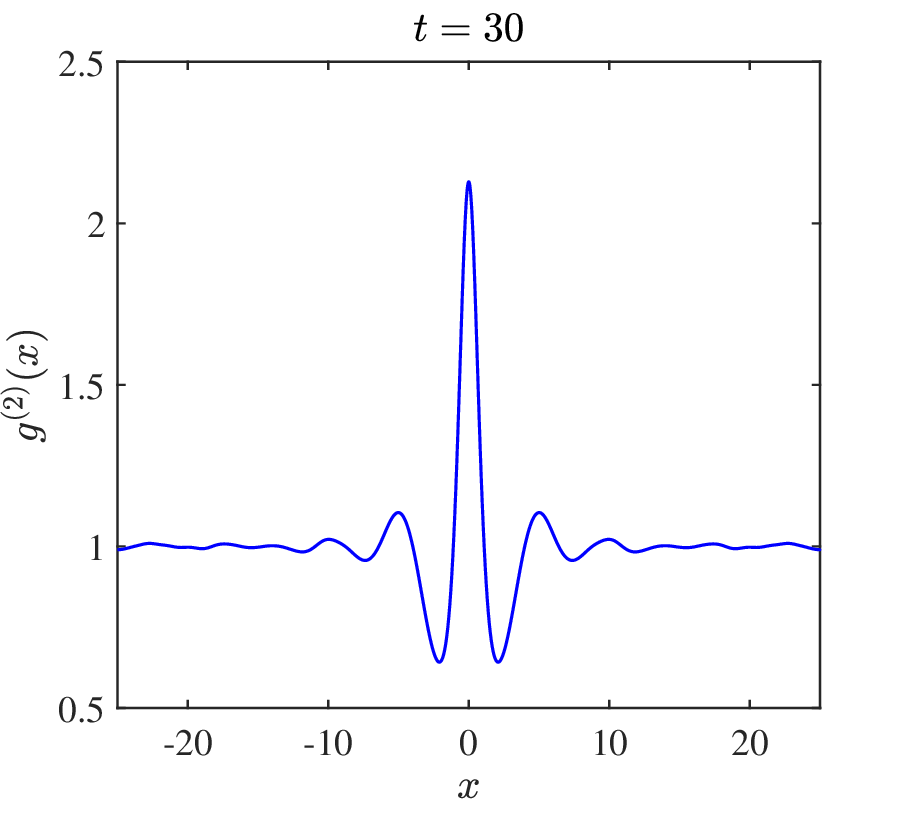}
			\caption{Intensity autocorrelation $g^{(2)}(x)$ for $\mu=0.2$, $L_c=1.2$ and $\beta=-0.07$.
				From left to right, $t=0,1,3$ in the upper row and
				$t=10,20,30$ in the lower row. (Example 6)}
			\label{fig:lg5_correlation}
		\end{figure}
		
		\item [vii)] \textbf{\upshape Evolution of the wave spectrum.}
		The wave-action spectrum $S_k(t)$ describes how the power of the wave field
		is distributed among the spatial Fourier modes. For a wave field $u(x,t)$
		with spatial period $L$, the spectrum is proportional to the ensemble
		mean of the squared modulus of each Fourier coefficient,
		\[
		S_k(t) \propto
		\left\langle \left|\tilde{u}_k(t)\right|^2 \right\rangle,
		\qquad
		\tilde{u}_k(t)
		= \frac{1}{L}\int_{-L/2}^{L/2}
		u(x,t)e^{-\mathrm{i}kx}\,\mathrm{d}x,
		\qquad
		k = \frac{2\pi n}{L},\quad n\in\mathbb{Z}.
		\]
		Here, $\tilde{u}_k(t)$ is the Fourier coefficient at wave number $k$.
		
		Fig.\ref{fig:lg5_spectrum} (left) shows the wave-action spectrum at $t=0,3,15,50$ for the
		initial condition $u(x,0)=1+\mu\mathbb{I}(x)$, with perturbation strength
		$\mu=0.2$, correlation length $L_c=1.2$, and self-steepening coefficient
		$\beta=-0.07$. Initially, the unit-amplitude plane-wave background produces
		a sharp peak at $k=0$, and the spectral power decays rapidly as $|k|$
		increases. By $t=3$, the central peak has decreased and the sidebands
		have gained power. This broadening is consistent with the redistribution
		of power from the background to the sidebands as MI
		develops. As the field evolves, the central peak takes on an
		onion-dome shape, and the two spectral tails form a roughly triangular
		profile. The spectra at $t=15$ and $t=50$ nearly coincide over the
		displayed wave-number range, indicating that the ensemble-averaged
		spectral shape changes little over this interval.
		
		Fig.\ref{fig:lg5_spectrum} (middle) compares the spectra at $t=50$ for different initial
		perturbation strengths. As $\mu$ increases from $0.2$ to $1$, the
		curves remain close near $k=0$ but separate in both spectral wings.
		At $k\approx-10$, for example, the spectral power at $\mu=1$ is about
		three and a half orders of magnitude higher than at $\mu=0.2$.
		Thus, stronger initial perturbations produce more power at short spatial
		scales. The tails also exhibit an asymmetry at $\beta=-0.07$: for the
		same $|k|$, the spectral power is higher on the negative-wave-number
		side than on the positive-wave-number side.
		
		\item [viii)] \textbf{\upshape Effect of self-steepening on the wave spectrum.}
		To distinguish the effects of the initial perturbation strength $\mu$ and the self-steepening coefficient $\beta$ on the wave
		spectrum, we fix $\mu = 0.05$ and take $\beta = 0, -0.04$, and $-0.07$, respectively. As shown in Fig.\ref{fig:lg5_spectrum} (right), at $t = 50$, the spectra corresponding to the three values of $\beta$ nearly coincide in the vicinity of $k = 0$. As $|k|$ increases, the self-steepening effect becomes more pronounced. Specifically, as $\beta$ decreases from $0$ to $-0.07$, the spectral level $S_k$ increases for $k \in [-10, -5]$, whereas $S_k$ decreases for $k \in [5, 10]$. Consequently, it can be concluded that the self-steepening effect enhances the negative-wavenumber tail and attenuates the positive one, thereby inducing asymmetry in the spectrum, which is consistent with the asymmetric physical effects reported in Ref.~\cite{liu2021exact}.
		
		\begin{figure}[H]
			\centering
			\includegraphics[width=0.32\linewidth]{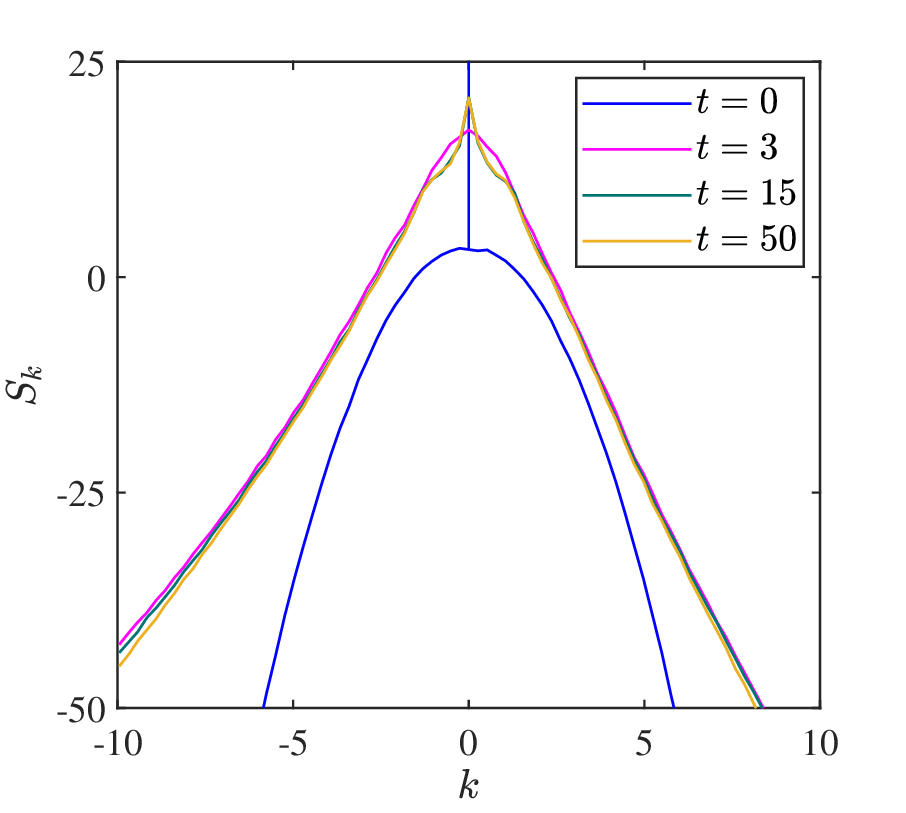}\hfill
			\includegraphics[width=0.32\linewidth]{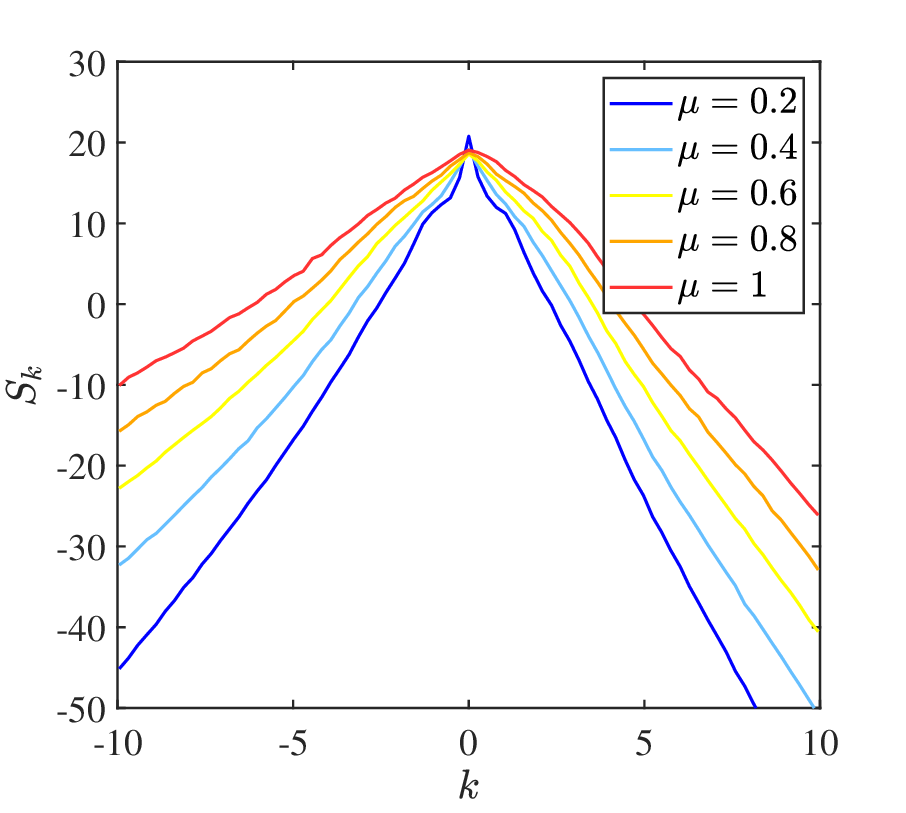}\hfill
			\includegraphics[width=0.32\linewidth]{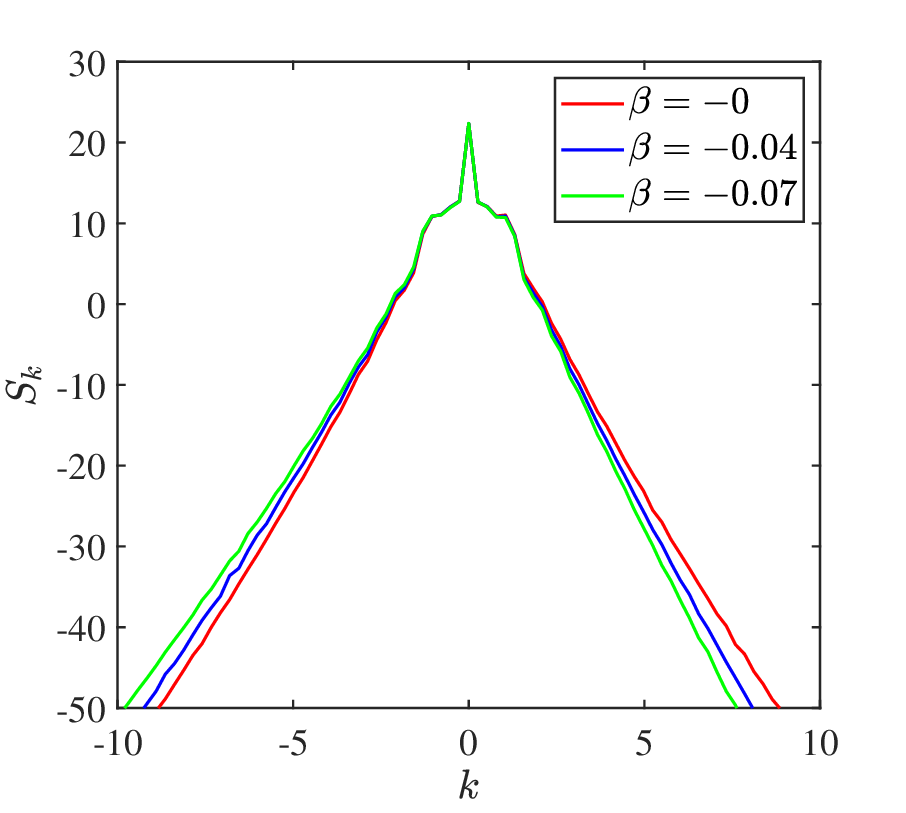}
			\caption{Ensemble-averaged power spectra in dB for $L_c=1.2$.
				Left, evolution for $\mu=0.20$ and $\beta=-0.07$.
				Middle, spectra at $t=50$ for $\mu=0.2,0.4,0.6,0.8,1$
				and $\beta=-0.07$. Right, spectra at $t=50$ for $\mu=0.05$
				and $\beta=0,-0.04,-0.07$ in the notation of \eqref{eqn:ssnls}. (Example 6)}
			\label{fig:lg5_spectrum}
		\end{figure}
		
		\item [ix)] \textbf{\upshape Effect of the correlation length on $\mathcal{P}(I)$.}
		By comparing the three panels in Fig.\ref{fig:lg5_intensity_pdf_Lc}, the effect of the initial perturbation strength $\mu$ on $\mathcal{P}(I)$ can be obtained, and the conclusion drawn is consistent with that in item (v) of Example 6. Fixing $\mu$, we compare the probability density functions of $I$ for $L_c = 0.5, 1.0, 1.5$. When $\mu = 0.05$, the three curves almost coincide with each other, clearly demonstrating that for small initial perturbations, the choice of $L_c$ has a negligible effect on the probability of breather occurrence induced by MI. When $\mu = 0.5$, an increase in $L_c$ raises the tail of $\mathcal{P}(I)$. Moreover, when $\mu = 1$, this elevation becomes more pronounced. In other words, for larger $\mu$, a greater $L_c$ leads to a higher probability of generating large-amplitude waves, i.e., a higher occurrence probability of rogue wave events, which also implies that the correlation length has a strong influence on soliton turbulence.
		
		\begin{figure}[H]
			\centering
			\includegraphics[width=0.32\linewidth]{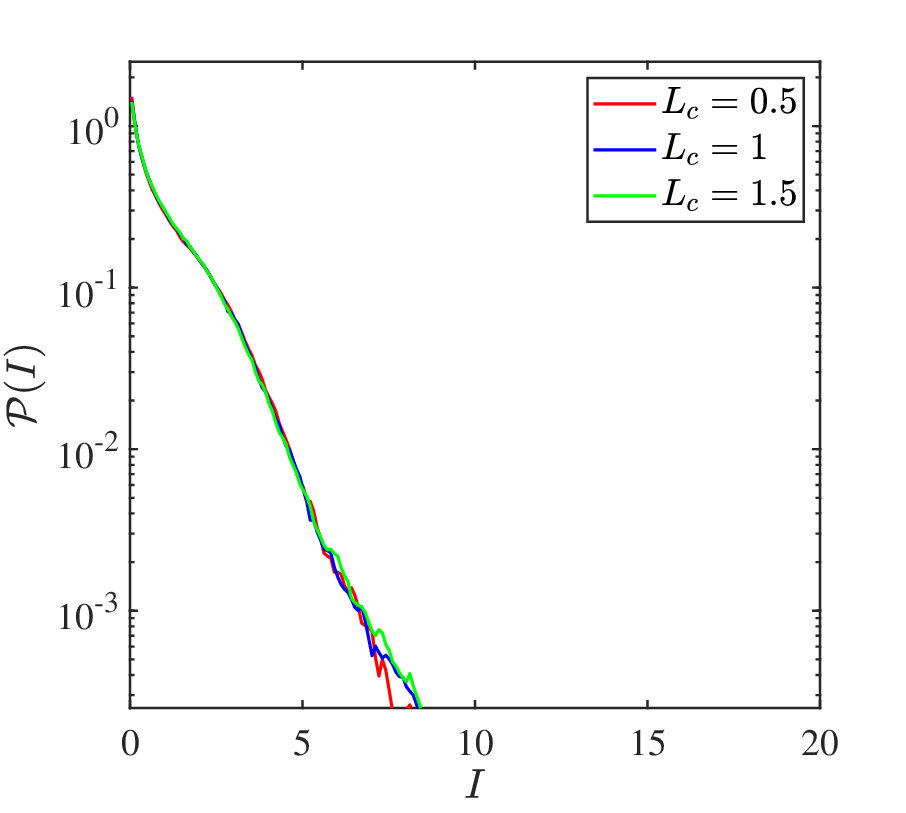}\hfill
			\includegraphics[width=0.32\linewidth]{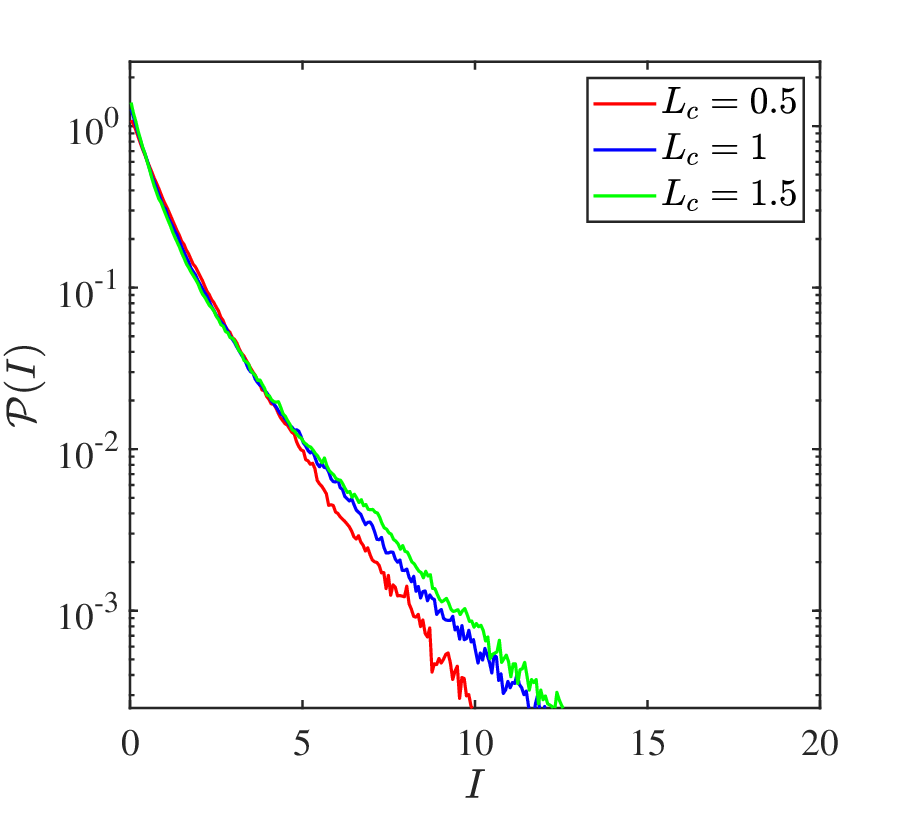}\hfill
			\includegraphics[width=0.32\linewidth]{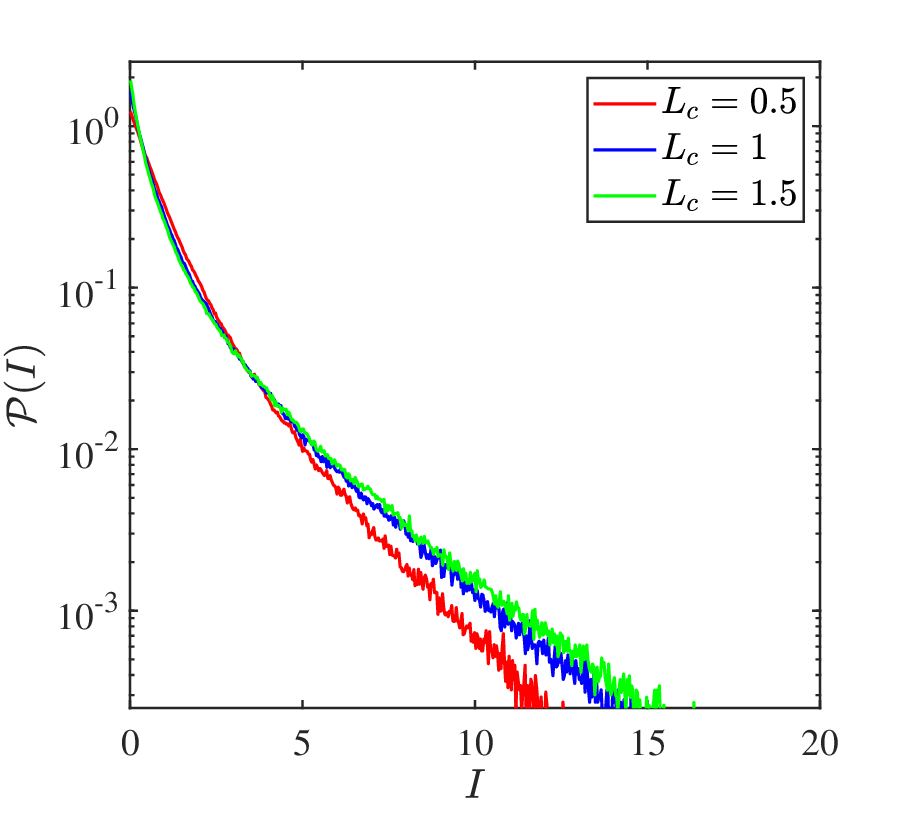}
			\caption{PDFs of $I=|u_h(x,10)|^2$ for $L_c=0.5,1.0,1.5$ with
				$\alpha=-1$ and $\beta=-0.07$ in \eqref{eqn:ssnls}.
				From left to right, $\mu=0.05,0.5,1$, respectively.
				Each density is estimated from $1000$ realizations. (Example 6)}
			\label{fig:lg5_intensity_pdf_Lc}
		\end{figure}
	\end{itemize}
\end{example}

\section{Conclusion}  \label{sec:5}
In this paper, for the SSNLSE and its generalized form, we have developed high-order structure-preserving space-time FEMs. These methods achieve arbitrary high-order accuracy in both space and time, while rigorously preserving mass, energy, and momentum at every time node. Extensive numerical experiments verify the high-order spatiotemporal convergence and structure-preserving properties of the proposed methods.

In addition, we utilize linearized plane-wave analysis to establish the relationship between the peak drift velocity and the self-steepening effect, given by $\rm{v_{lin}}=-2\beta A^2$. Numerical simulations are performed using our proposed numerical method. On the one hand, the simulations intuitively demonstrate the influence of the self-steepening effect on the peak drift. On the other hand, the obtained numerical data verify the complete validity of the above relation.

Finally, we employ the proposed numerical method to systematically investigate the integrable turbulence and rogue waves in the SSNLSE under two types of random initial data. The first type corresponds to a unit background wave perturbed by a Gaussian wave with random phase. We observe that, under the focusing nonlinearity, this initial condition undergoes MI and leads to the generation of rogue waves, as well as KM breathers with spatiotemporal periodicity and AKM breathers with spatial periodicity. The second case considers a plane wave background superposed with spatially distributed random perturbations as the random initial condition. We observe that, as the random perturbation strength $\mu$ increases, the chaotic wave field transitions from being initially breather-dominated, to being jointly dominated by both breathers and solitons, and ultimately to being soliton-dominated. This evolutionary phenomenon directly corroborates the conclusion in Ref.~\cite{soto2016integrable}. Additionally, we have conducted extensive statistical experiments and drawn a series of conclusions: Over time, the mean peak amplitude, skewness, and kurtosis initially grow exponentially, subsequently reach their peaks, and ultimately stabilize. A larger random perturbation strength $\mu$ leads to earlier attainment of the stationary state, higher maximal amplitude, skewness, and kurtosis, and a greater probability of large-amplitude wave events, which also gives rise to the elevation of the spectral tails; As time evolves, the autocorrelation function $g^{(2)}(x)$ of the field intensity $I=|u|^2$ initially exhibits an oscillatory structure around unity, with the oscillation amplitude gradually increasing thereafter and eventually stabilizing after a certain time. At $x=0$, the autocorrelation function is equal to the kurtosis $M_4$; The self-steepening effect enhances the negative-wavenumber tail and attenuates the positive one, thereby inducing asymmetry in the spectrum, which is consistent with the asymmetric physical effects reported in Ref.~\cite{liu2021exact}; For a larger random perturbation strength $\mu$, a greater correlation length $L_c$ leads to a  higher occurrence probability of rogue wave events.

\appendix
\section{Proof of mass conservation}\label{appendix_A}

\begin{lem}[Mass conservation]
Suppose that $u$ is a sufficiently smooth periodic solution
of the GSSNLSE \eqref{eqn:gmnls}. Then the mass
functional
\begin{align}
M[u]=\int_{\Omega}|u|^2\,{\rm d}x
\label{eq:mass-functional}
\end{align}
is conserved in time, namely,
\begin{align}
M[u(t)]=M[u(0)],\qquad t\geq 0.
\label{eq:mass-conservation-law}
\end{align}
\end{lem}

\begin{proof}
Differentiating the mass functional with respect to
time, we obtain
\begin{align}
\frac{{\rm d}}{{\rm d}t}M[u]
=\frac{{\rm d}}{{\rm d}t}
\int_{\Omega}u\overline{u}\,{\rm d}x
=\int_{\Omega}
\left(
\partial_tu\,\overline{u}
+u\,\partial_t\overline{u}
\right){\rm d}x
=2\operatorname{Re}\int_{\Omega}
\partial_tu\,\overline{u}\,{\rm d}x.
\label{eq:mass-derivative}
\end{align}
The GSSNLSE \eqref{eqn:gmnls} implies that 
\begin{align}
\partial_t u
=\text{i}\partial_x^2u-\text{i}\alpha f(|u|^2)u
+\beta\partial_x\left(|u|^2u\right).
\label{eq:time-derivative-u}
\end{align}
Substituting \eqref{eq:time-derivative-u} into
\eqref{eq:mass-derivative} yields
\begin{align}
\frac{{\rm d}}{{\rm d}t}M[u]
&=2\operatorname{Re}\int_{\Omega}
\left[
{\rm i}\partial_x^2u
-{\rm i}\alpha f(|u|^2)u
+\beta\partial_x\left(|u|^2u\right)
\right]\overline{u}\,{\rm d}x
\nn\\
&=:M_1+M_2+M_3,
\label{eq:mass-decomposition}
\end{align}
where
\begin{align*}
M_1
&:=2\operatorname{Re}\int_{\Omega}
{\rm i}\partial_x^2u\,\overline{u}\,{\rm d}x,
\\
M_2
&:=-2\alpha\operatorname{Re}\int_{\Omega}
{\rm i}f(|u|^2)|u|^2\,{\rm d}x,
\\
M_3
&:=2\beta\operatorname{Re}\int_{\Omega}
\partial_x\left(|u|^2u\right)\overline{u}\,{\rm d}x.
\end{align*}
For $M_1$, integration by parts gives
\begin{align}
M_1
&=2\operatorname{Re}\left[
{\rm i}\int_{\Omega}
\partial_x^2u\,\overline{u}\,{\rm d}x
\right]
=-2\operatorname{Re}\left[
{\rm i}\int_{\Omega}
|\partial_xu|^2\,{\rm d}x
\right]
=0.
\label{eq:M1-zero}
\end{align}
For $M_2$, since $f(|u|^2)\in\mathbb R$, we have
\begin{align}
M_2
&=-2\alpha\operatorname{Re}\left[
{\rm i}\int_{\Omega}
f(|u|^2)|u|^2\,{\rm d}x
\right]
=0.
\label{eq:M2-zero}
\end{align}
For $M_3$, using integration by parts, we obtain  
\begin{align}
M_3
&=2\beta\operatorname{Re}\int_{\Omega}
\partial_x\left(|u|^2u\right)\overline{u}\,{\rm d}x
\nn\\
&=-2\beta\operatorname{Re}\int_{\Omega}
|u|^2u\,\partial_x\overline{u}\,{\rm d}x
\nn\\
&=-2\beta\int_{\Omega}
|u|^2\operatorname{Re}
\left(u\partial_x\overline{u}\right)\,{\rm d}x
\nn\\
&=-\beta\int_{\Omega}
|u|^2\partial_x\left(|u|^2\right)\,{\rm d}x
\nn\\
&=-\frac{\beta}{2}\int_{\Omega}
\partial_x\left(|u|^4\right)\,{\rm d}x
=0.
\label{eq:M3-zero}
\end{align}
Combining \eqref{eq:M1-zero},
\eqref{eq:M2-zero} and \eqref{eq:M3-zero},
we have
\begin{align}
\frac{{\rm d}}{{\rm d}t}M[u]
&=M_1+M_2+M_3
=0.
\label{eq:mass-conservation}
\end{align}
Therefore, the mass is conserved in time, which
completes the proof.
\end{proof}

\section{Proof of energy conservation}\label{appendix_B}
Before proving the energy conservation property, we first present several lemmas that will be needed, along with their proofs.

\begin{lem}\label{Lemma Appendix B.1.}
Let $u$ be a sufficiently smooth periodic solution
of the GSSNLSE \eqref{eqn:gmnls}. Then, there holds
\begin{align}
\partial_t |u|^2
&= \partial_x\left(
-2\operatorname{Im}\left(\overline{u}\partial_x u\right)
+\frac{3}{2}\beta |u|^4
\right).
\label{eq:lemma.B1}
\end{align}
\end{lem}

\begin{proof}
Utilizing the relation $\operatorname{Re}(z)=\operatorname{Im}({\rm i}z)$ for $z\in \mathbb{C}$, the GSSNLSE \eqref{eqn:gmnls}, and $\operatorname{Im}\left(
\partial_x\overline{u}\partial_x u
\right)=0$ respectively, we obtain
\begin{align}
\partial_t |u|^2
&= 2\operatorname{Re}\left(
\overline{u}\partial_t u
\right)=2\operatorname{Im}\left(
\overline{u}\,{\rm i}\partial_t u
\right) \nn\\
&= 2\operatorname{Im}\left[
\overline{u}\left(
-\partial_x^2 u
+\alpha f(|u|^2)u
+{\rm i}\beta\partial_x\left(|u|^2u\right)
\right)
\right] \nn\\
&= -\left[
2\operatorname{Im}\left(
\overline{u}\partial_x^2 u
\right)
+2\operatorname{Im}\left(
\partial_x\overline{u}\partial_x u
\right)
\right]+2\alpha\operatorname{Im}\left(
f(|u|^2)|u|^2
\right)+2\beta\operatorname{Im}\left[
\overline{u}\,{\rm i}\partial_x\left(|u|^2u\right)
\right]\nn \\
&= -\partial_x\left(
2\operatorname{Im}\left(
\overline{u}\partial_x u
\right)
\right)+2\beta\operatorname{Re}\left(
\overline{u}\partial_x\left(|u|^2u\right)
\right).\label{eq:lemmaB.1.1}
\end{align}
Next, by the product rule and the identity
$\partial_x|u|^2
= 2\operatorname{Re}\left(
\overline{u}\partial_x u
\right)$, we have
\begin{align}
\operatorname{Re}\left(
\overline{u}\partial_x\left(|u|^2u\right)
\right)&= \operatorname{Re}\left[
\overline{u}\left(
\partial_x|u|^2 u
+|u|^2\partial_x u
\right)
\right] \nn\\
&= \partial_x|u|^2 |u|^2
+|u|^2\operatorname{Re}\left(
\overline{u}\partial_x u
\right) \nn\\
&= \partial_x|u|^2 |u|^2
+\frac{1}{2}|u|^2\partial_x|u|^2 \nn\\
&= \frac{3}{4}\partial_x|u|^4.
\end{align}
Finally, substituting the above identity into
\eqref{eq:lemmaB.1.1}, we arrive at
\begin{align}
\partial_t |u|^2
= \partial_x\left(
-2\operatorname{Im}\left(
\overline{u}\partial_x u
\right)
+\frac{3}{2}\beta |u|^4
\right).
\end{align}
This completes the proof.
\end{proof}
\begin{rem}
Under the periodic boundary conditions, the mass conservation property \eqref{eq:mass-conservation-law} can also be obtained directly from \eqref{eq:lemma.B1}.
\end{rem}

\begin{lem}\label{Lemma Appendix B.2.}
Let $u$ be a sufficiently smooth periodic solution
of the GSSNLSE \eqref{eqn:gmnls}, then the following formula holds
\begin{align}
\operatorname{Im}\int_{\Omega}
\partial_t |u|^2
u\partial_x\overline{u}\,{\rm d}x
=
-\frac{3}{2}\beta
\operatorname{Im}\int_{\Omega}
|u|^4u\partial_x^2\overline{u}\,{\rm d}x.
\label{eq:lemma.B2}
\end{align}
\end{lem}

\begin{proof}
By the result of \ref{Lemma Appendix B.1.}, we have
\begin{align*}
\operatorname{Im}\int_{\Omega}
\partial_t |u|^2
u\partial_x\overline{u}\,{\rm d}x&= \operatorname{Im}\int_{\Omega}
\partial_x\left(
-2\operatorname{Im}\left(
\overline{u}\partial_x u
\right)
+\frac{3}{2}\beta |u|^4
\right)
u\partial_x\overline{u}\,{\rm d}x
\\
&= -2\operatorname{Im}\int_{\Omega}
\partial_x\left(
\operatorname{Im}\left(
\overline{u}\partial_x u
\right)
\right)
u\partial_x\overline{u}\,{\rm d}x+\frac{3}{2}\beta
\operatorname{Im}\int_{\Omega}
\partial_x|u|^4
u\partial_x\overline{u}\,{\rm d}x
\\
&=: K_1+K_2.
\end{align*}
For the term \(K_1\), since \(\partial_x\left(
\operatorname{Im}\left(
\overline{u}\partial_x u
\right)
\right)\in \mathbb{R}\) and
\(\operatorname{Im}(u\partial_x\overline{u})
=-\operatorname{Im}(\overline{u}\partial_x u)\),
we obtain
\begin{align*}
K_1
&= -2\operatorname{Im}\int_{\Omega}
\partial_x\left(
\operatorname{Im}\left(
\overline{u}\partial_x u
\right)
\right)
u\partial_x\overline{u}\,{\rm d}x
\\
&= -2\int_{\Omega}
\partial_x\left(
\operatorname{Im}\left(
\overline{u}\partial_x u
\right)
\right)
\operatorname{Im}\left(
u\partial_x\overline{u}
\right)\,{\rm d}x
\\
&= 2\int_{\Omega}
\partial_x\left(
\operatorname{Im}\left(
\overline{u}\partial_x u
\right)
\right)
\operatorname{Im}\left(
\overline{u}\partial_x u
\right)\,{\rm d}x
\\
&= \int_{\Omega}
\partial_x\left[
\operatorname{Im}\left(
\overline{u}\partial_x u
\right)
\right]^2\,{\rm d}x = 0
\end{align*}
where the last equality follows from the periodic boundary conditions.
Next, using integration by parts in \(K_2\) gives
\begin{align*}
K_2
&= \frac{3}{2}\beta
\operatorname{Im}\int_{\Omega}
\partial_x|u|^4
u\partial_x\overline{u}\,{\rm d}x
\\
&= -\frac{3}{2}\beta
\operatorname{Im}\int_{\Omega}
|u|^4\partial_x\left(
u\partial_x\overline{u}
\right)\,{\rm d}x
\\
&= -\frac{3}{2}\beta
\operatorname{Im}\int_{\Omega}
|u|^4\partial_x u\partial_x\overline{u}\,
{\rm d}x-\frac{3}{2}\beta
\operatorname{Im}\int_{\Omega}
|u|^4u\partial_x^2\overline{u}\,{\rm d}x
\\
&= -\frac{3}{2}\beta
\operatorname{Im}\int_{\Omega}
|u|^4u\partial_x^2\overline{u}\,{\rm d}x.
\end{align*}
Indeed, since
\(\partial_x u\partial_x\overline{u}
=|\partial_x u|^2\) is real-valued, the first integral
in the penultimate equality vanishes. Combining the above results for \(K_1\) and \(K_2\),
we finally complete the proof.
\end{proof}

\begin{lem}\label{Lemma Appendix B.3.}
Let $u$ be a sufficiently smooth periodic solution
of the GSSNLSE \eqref{eqn:gmnls}, then there holds
\begin{align}
\operatorname{Re}\int_{\Omega}
\partial_x|u|^2\partial_x^2u\overline{u}\,{\rm d}x
=
\frac{2}{3}\operatorname{Im}\int_{\Omega}
|u|^2u\partial_t\partial_x\overline{u}\,{\rm d}x.
\label{eq:lemma.B3}
\end{align}
\end{lem}

\begin{proof}
By the product rule for differentiation,
we obtain
\begin{align*}
\operatorname{Re}\int_{\Omega}
\partial_x\left(|u|^2u\right)
\partial_x^2\overline{u}\,{\rm d}x= \operatorname{Re}\int_{\Omega}
\partial_x|u|^2 u\partial_x^2\overline{u}\,{\rm d}x+\operatorname{Re}\int_{\Omega}
|u|^2\partial_xu\partial_x^2\overline{u}\,{\rm d}x=: L_1+L_2.
\end{align*}
For the term \(L_1\), we have 
\begin{align*}
L_1=\operatorname{Re}\int_{\Omega}
\partial_x|u|^2 u\partial_x^2\overline{u}\,
{\rm d}x=\operatorname{Re}\int_{\Omega}
\partial_x|u|^2\partial_x^2u
\overline{u}\,{\rm d}x.
\end{align*}
Next, for the term \(L_2\), applying integration by
parts and using the conjugate property, we get
\begin{align*}
L_2
&= \operatorname{Re}\int_{\Omega}
|u|^2\partial_xu\partial_x^2\overline{u}\,
{\rm d}x
\\
&= -\operatorname{Re}\int_{\Omega}
\partial_x\left(|u|^2\partial_xu\right)
\partial_x\overline{u}\,{\rm d}x
\\
&= -\operatorname{Re}\int_{\Omega}
\partial_x|u|^2|\partial_xu|^2\,{\rm d}x-\operatorname{Re}\int_{\Omega}
|u|^2\partial_x^2u\partial_x\overline{u}\,
{\rm d}x
\\
&= -\int_{\Omega}
\partial_x|u|^2|\partial_xu|^2\,{\rm d}x-L_2, 
\end{align*}
which implies
\begin{align*}
L_2
&= -\frac{1}{2}\int_{\Omega}
\partial_x|u|^2|\partial_xu|^2\,{\rm d}x.
\end{align*}
Furthermore, due to
\begin{align*}
|\partial_xu|^2
&= \frac{1}{2}\partial_x^2|u|^2
-\operatorname{Re}\left(
\overline{u}\partial_x^2u
\right),
\end{align*}
we obtain
\begin{align*}
L_2
&= -\frac{1}{2}\int_{\Omega}
\partial_x|u|^2
\left[
\frac{1}{2}\partial_x^2|u|^2
-\operatorname{Re}\left(
\overline{u}\partial_x^2u
\right)
\right]\,{\rm d}x= \frac{1}{2}\operatorname{Re}\int_{\Omega}
\partial_x|u|^2\partial_x^2 u\overline{u}\,{\rm d}x,
\end{align*}
which follows from the periodic boundary conditions.
Consequently, combining the expressions for \(L_1\)
and \(L_2\), we arrive at
\begin{align*}
\operatorname{Re}\int_{\Omega}
\partial_x\left(|u|^2u\right)
\partial_x^2\overline{u}\,{\rm d}x= L_1+L_2= \frac{3}{2}\operatorname{Re}\int_{\Omega}
\partial_x|u|^2\partial_x^2 u\overline{u}\,{\rm d}x.
\end{align*}
Therefore, we get
\begin{align*}
\operatorname{Re}\int_{\Omega}
\partial_x|u|^2\partial_x^2u\overline{u}\,
{\rm d}x&= \frac{2}{3}\operatorname{Re}\int_{\Omega}
\partial_x\left(|u|^2u\right)
\partial_x^2\overline{u}\,{\rm d}x\\
&= \frac{2}{3}\operatorname{Re}\int_{\Omega}
\partial_x\left(|u|^2u\right)
\left[
{\rm i}\partial_t\overline{u}
+\alpha f(|u|^2)\overline{u}
-{\rm i}\beta\partial_x\overline{\left(|u|^2u\right)}
\right]\,{\rm d}x
\\
&= -\frac{2}{3}\operatorname{Im}\int_{\Omega}
\partial_x\left(|u|^2u\right)
\partial_t\overline{u}\,{\rm d}x+\frac{2}{3}\alpha\operatorname{Re}\int_{\Omega}
f(|u|^2)
\partial_x\left(|u|^2u\right)
\overline{u}\,{\rm d}x\\
&= \frac{2}{3}\operatorname{Im}\int_{\Omega}
|u|^2u
\partial_t\partial_x\overline{u}\,{\rm d}x+\frac{2}{3}\alpha\int_{\Omega}
f(|u|^2)
\operatorname{Re}\left[\partial_x\left(|u|^2u\right)
\overline{u}\right]\,{\rm d}x.
\end{align*}
Finally, based on the relationship
\(\operatorname{Re}\left[
\partial_x\left(|u|^2u\right)\overline{u}
\right]= \frac{3}{2}|u|^2\partial_x|u|^2,
\) and the periodic boundary
conditions, we conclude that
\begin{align*}
\operatorname{Re}\int_{\Omega}
\partial_x|u|^2\partial_x^2u\overline{u}\,
{\rm d}x &= \frac{2}{3}\operatorname{Im}\int_{\Omega}
|u|^2u\partial_t\partial_x\overline{u}\,
{\rm d}x+\alpha\int_{\Omega}
f(|u|^2)|u|^2
\partial_x|u|^2\,{\rm d}x\\
&=\frac{2}{3}\operatorname{Im}\int_{\Omega}
|u|^2u\partial_t\partial_x\overline{u}\,
{\rm d}x,
\end{align*}
which completes the proof.
\end{proof}

\begin{lem}\label{Lemma Appendix B.4.}
Let $u$ be a sufficiently smooth periodic solution
of the GSSNLSE \eqref{eqn:gmnls}, then there holds
\begin{align}
\operatorname{Im}\int_{\Omega}
\partial_x|u|^2\partial_x\left(|u|^2u\right)
\overline{u}\,{\rm d}x
= -\frac{1}{2}\operatorname{Im}\int_{\Omega}
|u|^4\partial_x^2u\overline{u}\,{\rm d}x.   
\label{eq:lemma.B4}
\end{align}
\end{lem}

\begin{proof}
We first consider the following integral. By integration
by parts, we have
\begin{align*}
\operatorname{Im}\int_{\Omega}
|u|^4\partial_x^2u\overline{u}\,{\rm d}x
= -\operatorname{Im}\int_{\Omega}
\partial_x\left(|u|^4\overline{u}\right)
\partial_xu\,{\rm d}x.
\end{align*}
Since
\begin{align*}
\partial_x\left(|u|^4\overline{u}\right)
&= 2|u|^2\partial_x|u|^2\overline{u}
+|u|^4\partial_x\overline{u},
\end{align*}
it follows that
\begin{align}
\operatorname{Im}\int_{\Omega}
|u|^4\partial_x^2u\overline{u}\,{\rm d}x
&= -2\operatorname{Im}\int_{\Omega}
|u|^2\partial_x|u|^2
\overline{u}\partial_xu\,{\rm d}x
-\operatorname{Im}\int_{\Omega}
|u|^4|\partial_xu|^2\,{\rm d}x \nn
\\
&= -2\operatorname{Im}\int_{\Omega}
|u|^2\partial_x|u|^2
\partial_xu\overline{u}\,{\rm d}x. \label{eq:lemmaB.4.1}
\end{align}
Here, we have used the fact that
\(|u|^4|\partial_xu|^2\) is real-valued. Therefore,
\begin{align*}
&\operatorname{Im}\int_{\Omega}
\partial_x|u|^2\partial_x\left(|u|^2u\right)
\overline{u}\,{\rm d}x
\\
=&\operatorname{Im}\int_{\Omega}
\partial_x|u|^2
\partial_x|u|^2 |u|^2\,{\rm d}x+\operatorname{Im}\int_{\Omega}
\partial_x|u|^2
|u|^2\partial_xu
\overline{u}\,{\rm d}x\\
=& \operatorname{Im}\int_{\Omega}
\partial_x|u|^2|u|^2
\partial_xu\overline{u}\,{\rm d}x
\\
=& -\frac{1}{2}\operatorname{Im}\int_{\Omega}
|u|^4\partial_x^2u\overline{u}\,{\rm d}x.
\end{align*}
This completes the proof.
\end{proof}

\begin{lem}\label{Lemma Appendix B.5.}
Let $u$ be a sufficiently smooth periodic solution
of the GSSNLSE \eqref{eqn:gmnls}, then there holds
\begin{align}
\operatorname{Im}\int_{\Omega}
|u|^4\partial_x^2u\overline{u}\,{\rm d}x
=
-\frac{1}{6}\frac{{\rm d}}{{\rm d}t}
\int_{\Omega}|u|^6\,{\rm d}x.
\label{eq:lemma.B5}
\end{align}
\end{lem}

\begin{proof}
From the GSSNLSE \eqref{eqn:gmnls}, we have
\begin{align*}
\operatorname{Im}\int_{\Omega}
|u|^4\partial_x^2u\overline{u}\,{\rm d}x
&= \operatorname{Im}\int_{\Omega}
|u|^4\left(
-{\rm i}\partial_t u
+\alpha f(|u|^2)u
+{\rm i}\beta\partial_x\left(|u|^2u\right)
\right)\overline{u}\,{\rm d}x
\\
&= -\operatorname{Re}\int_{\Omega}
|u|^4\partial_t u\overline{u}\,{\rm d}x+\beta\operatorname{Re}\int_{\Omega}
|u|^4\partial_x\left(|u|^2u\right)
\overline{u}\,{\rm d}x
\\
&=: Y_1+Y_2.
\end{align*}
Since
\begin{align*}
\frac{{\rm d}}{{\rm d}t}
\int_{\Omega}|u|^6\,{\rm d}x
= \int_{\Omega}
\frac{{\rm d}}{{\rm d}t}\left(|u|^2\right)^3
\,{\rm d}x= \int_{\Omega}
3|u|^4\cdot 2\operatorname{Re}
\left(\partial_t u\overline{u}\right)
\,{\rm d}x= 6\operatorname{Re}\int_{\Omega}
|u|^4\partial_t u\overline{u}\,{\rm d}x= -6Y_1,
\end{align*}
we obtain
\begin{align*}
Y_1
= -\frac{1}{6}\frac{{\rm d}}{{\rm d}t}
\int_{\Omega}|u|^6\,{\rm d}x.
\end{align*}
Next, we consider \(Y_2\). By using the product rule,
we obtain
\begin{align*}
Y_2
&= \beta\operatorname{Re}\int_{\Omega}
|u|^4\partial_x\left(|u|^2u\right)
\overline{u}\,{\rm d}x
\\
&= \beta\int_{\Omega}
|u|^6\partial_x|u|^2\,{\rm d}x
+\beta\operatorname{Re}\int_{\Omega}
|u|^6\partial_xu\overline{u}\,{\rm d}x
\\
&= \frac{1}{4}\beta\int_{\Omega}
\partial_x|u|^8\,{\rm d}x
+\frac{1}{8}\beta\int_{\Omega}
\partial_x|u|^8\,{\rm d}x=0.
\end{align*}
Here, we have used the identity
\(
\operatorname{Re}\left(
\partial_xu\overline{u}
\right)
=\frac{1}{2}\partial_x|u|^2,
\)
together with the periodic boundary conditions.
Consequently, combining the expressions for \(Y_1\)
and \(Y_2\), we finally complete the proof.
\end{proof}

\begin{lem}[Energy conservation]
Suppose that $u$ is a sufficiently smooth periodic solution
of the GSSNLSE \eqref{eqn:gmnls}. Then the energy
functional
\begin{align}
E[u]=\int_{\Omega}
\left[
|\partial_x u|^2
+\frac{3}{2}\beta
\text{Im}\left(
|u|^2u\partial_x\overline{u}
\right)
+\frac{1}{2}\beta^2|u|^6
+\alpha F(|u|^2)
\right]\mathrm{d}x.
\label{eq:energy-functional}
\end{align}
is conserved in time, namely,
\begin{align}
E[u(t)]=E[u(0)],\qquad t\geq 0.
\label{eq:energy-conservation-law}
\end{align}
\end{lem}

\begin{proof}
First, differentiating $\int_{\Omega}|\partial_x u|^2\,{\rm d}x$
with respect to $t$ and integrating by parts, we obtain from the GSSNLSE \eqref{eqn:gmnls} that
\begin{align*}
\frac{{\rm d}}{{\rm d}t}
\int_{\Omega}|\partial_x u|^2\,{\rm d}x
&=
\int_{\Omega}
\left(
\partial_t\partial_x u\partial_x\overline{u}
+
\partial_x u\partial_t\partial_x\overline{u}
\right)
\,{\rm d}x
\\
&=
2\operatorname{Re}\int_{\Omega}
\partial_x u\partial_t\partial_x\overline{u}
\,{\rm d}x
\\
&=
-2\operatorname{Re}\int_{\Omega}
\partial_x^2 u\partial_t\overline{u}
\,{\rm d}x
\\
&=
-2\operatorname{Re}\int_{\Omega}
\left[
-{\rm i}\partial_t u
+\alpha f(|u|^2)u
+{\rm i}\beta\partial_x\left(|u|^2u\right)
\right]
\partial_t\overline{u}\,{\rm d}x
\\
&=: J_1+J_2+J_3,
\end{align*}
where 
\begin{align*}
J_1
&=
2\operatorname{Re}\int_{\Omega}
{\rm i}\partial_t u\partial_t\overline{u}
\,{\rm d}x,
\\
J_2
&=
-2\alpha\operatorname{Re}\int_{\Omega}
f(|u|^2)u\partial_t\overline{u}
\,{\rm d}x,
\\
J_3
&=
-2\beta\operatorname{Re}\int_{\Omega}
{\rm i}\partial_x\left(|u|^2u\right)
\partial_t\overline{u}\,{\rm d}x.
\end{align*}
Clearly, for the term \(J_1\), we have
\begin{align}
\label{eqn:I1}
J_1
&=
2\operatorname{Re}\int_{\Omega}
{\rm i}|\partial_t u|^2\,{\rm d}x=0.
\end{align}
For the term \(J_2\), using \(F'(s)=f(s)\), we obtain
\begin{align}
\label{eqn:I2}
J_2
&=
-2\alpha\operatorname{Re}\int_{\Omega}
f(|u|^2)u
\partial_t\overline{u}\,{\rm d}x\nn
\\
&=
-\alpha\int_{\Omega}
f(|u|^2)
2\operatorname{Re}\left(
u\partial_t\overline{u}
\right)\,{\rm d}x\nn
\\
&=
-\alpha\int_{\Omega}
\frac{\partial F(|u|^2)}
{\partial |u|^2}
\partial_t|u|^2\,{\rm d}x\nn
\\
&=
-\frac{{\rm d}}{{\rm d}t}
\int_{\Omega}\alpha F(|u|^2)\,{\rm d}x.
\end{align}
For the term $J_3$, applying the identity
$\operatorname{Re}({\rm i}z)=-\operatorname{Im}(z)$ for $z\in\mathbb{C}$
and integrating by parts, we obtain
\begin{align*}
J_3=
2\beta\operatorname{Im}\int_{\Omega}
\partial_x\left(|u|^2u\right)
\partial_t\overline{u}\,{\rm d}x=
-2\beta\operatorname{Im}\int_{\Omega}
|u|^2u
\partial_t\partial_x\overline{u}\,{\rm d}x.
\end{align*}
By applying the product rule for differentiation
\begin{align*}
\frac{{\rm d}}{{\rm d}t}
\operatorname{Im}\int_{\Omega}
|u|^2u\partial_x\overline{u}\,{\rm d}x
=
\operatorname{Im}\int_{\Omega}
\partial_t|u|^2u\partial_x\overline{u}\,{\rm d}x+\operatorname{Im}\int_{\Omega}
|u|^2\partial_tu\partial_x\overline{u}\,{\rm d}x+\operatorname{Im}\int_{\Omega}
|u|^2u\partial_t\partial_x\overline{u}\,{\rm d}x,
\end{align*}
there holds
\begin{align*}
J_3=
-2\beta\frac{{\rm d}}{{\rm d}t}
\operatorname{Im}\int_{\Omega}
|u|^2u\partial_x\overline{u}\,{\rm d}x+2\beta\operatorname{Im}\int_{\Omega}
\partial_t|u|^2u\partial_x\overline{u}\,{\rm d}x+2\beta\operatorname{Im}\int_{\Omega}
|u|^2\partial_tu\partial_x\overline{u}\,{\rm d}x.
\end{align*}
Then, it follows from Lemma \ref{Lemma Appendix B.2.} that
\begin{align}
J_3=
-2\beta\frac{{\rm d}}{{\rm d}t}
\operatorname{Im}\int_{\Omega}
|u|^2u\partial_x\overline{u}\,{\rm d}x-3\beta^2\operatorname{Im}\int_{\Omega}
|u|^4u\partial_x^2\overline{u}\,{\rm d}x+2\beta\operatorname{Im}\int_{\Omega}
|u|^2\partial_tu\partial_x\overline{u}\,{\rm d}x.\label{eq:I_3_mid}
\end{align}
For the last term of \eqref{eq:I_3_mid}, by using integration by parts, we have 
\begin{align*}
\operatorname{Im}\int_{\Omega}
|u|^2\partial_tu\partial_x\overline{u}\,{\rm d}x&=
-\operatorname{Im}\int_{\Omega}
\partial_x\left(|u|^2\partial_tu\right)
\overline{u}\,{\rm d}x
\\
&=
-\operatorname{Im}\int_{\Omega}
\partial_x|u|^2\partial_tu\overline{u}\,{\rm d}x-\operatorname{Im}\int_{\Omega}
|u|^2\partial_t\partial_xu\overline{u}\,{\rm d}x
\\
&=
\operatorname{Re}\int_{\Omega}
\partial_x|u|^2{\rm i}\partial_tu\overline{u}\,
{\rm d}x+\operatorname{Im}\int_{\Omega}
|u|^2u\partial_t\partial_x\overline{u}\,
{\rm d}x.
\end{align*}
Substituting the equation \({\rm i}\partial_tu
=
-\partial_x^2u
+\alpha f(|u|^2)u
+{\rm i}\beta\partial_x\left(|u|^2u\right)\) into the above equation, we obtain
\begin{align*}
\operatorname{Im}\int_{\Omega}
|u|^2\partial_tu\partial_x\overline{u}\,
{\rm d}x&=
-\operatorname{Re}\int_{\Omega}
\partial_x|u|^2\partial_x^2u\overline{u}\,
{\rm d}x-\alpha\operatorname{Re}\int_{\Omega}
\partial_x|u|^2f(|u|^2)|u|^2
\,{\rm d}x
\\
&\quad
-\beta\operatorname{Im}\int_{\Omega}
\partial_x|u|^2
\partial_x\left(|u|^2u\right)\overline{u}\,
{\rm d}x
+\operatorname{Im}\int_{\Omega}
|u|^2u\partial_t\partial_x\overline{u}\,
{\rm d}x.
\end{align*}
Since the second integral vanishes under the periodic boundary conditions, and by applying Lemma \ref{Lemma Appendix B.3.}, we obtain
\begin{align*}
\operatorname{Im}\int_{\Omega}
|u|^2\partial_tu\partial_x\overline{u}\,
{\rm d}x&=
-\frac{2}{3}\operatorname{Im}\int_{\Omega}
|u|^2u\partial_t\partial_x\overline{u}\,
{\rm d}x-\beta\operatorname{Im}\int_{\Omega}
\partial_x|u|^2
\partial_x\left(|u|^2u\right)\overline{u}\,
{\rm d}x+\operatorname{Im}\int_{\Omega}
|u|^2u\partial_t\partial_x\overline{u}\,
{\rm d}x
\\
&=
\frac{1}{3}\operatorname{Im}\int_{\Omega}
|u|^2u\partial_t\partial_x\overline{u}\,
{\rm d}x-\beta\operatorname{Im}\int_{\Omega}
\partial_x|u|^2
\partial_x\left(|u|^2u\right)\overline{u}\,
{\rm d}x.
\end{align*}
Therefore,
\begin{align*}
J_3&=
-2\beta\frac{{\rm d}}{{\rm d}t}
\operatorname{Im}\int_{\Omega}
|u|^2u\partial_x\overline{u}\,{\rm d}x-3\beta^2\operatorname{Im}\int_{\Omega}
|u|^4u\partial_x^2\overline{u}\,{\rm d}x
\\
&\quad
+\frac{2}{3}\beta\operatorname{Im}\int_{\Omega}
|u|^2u\partial_t\partial_x\overline{u}\,
{\rm d}x
-2\beta^2\operatorname{Im}\int_{\Omega}
\partial_x|u|^2
\partial_x\left(|u|^2u\right)\overline{u}\,
{\rm d}x.
\end{align*}
By the result of Lemma \ref{Lemma Appendix B.4.} and the preceding expression for
\(J_3\), we arrive at
\begin{align*}
J_3=
-2\beta\frac{{\rm d}}{{\rm d}t}
\operatorname{Im}\int_{\Omega}
|u|^2u\partial_x\overline{u}\,{\rm d}x+4\beta^2\operatorname{Im}\int_{\Omega}
|u|^4\partial_x^2u\overline{u}\,{\rm d}x
-\frac{1}{3}J_3.
\end{align*}
Thus,
\begin{align}
\label{eqn:I3}
J_3=
-\frac{3}{2}\beta\frac{{\rm d}}{{\rm d}t}
\operatorname{Im}\int_{\Omega}
|u|^2u\partial_x\overline{u}\,{\rm d}x+3\beta^2\operatorname{Im}\int_{\Omega}
|u|^4\partial_x^2u\overline{u}\,{\rm d}x.
\end{align}

Consequently, from \eqref{eqn:I1}, \eqref{eqn:I2} and \eqref{eqn:I3}, we conclude
\begin{align*}
\frac{{\rm d}}{{\rm d}t}
\int_{\Omega}|\partial_xu|^2\,{\rm d}x
= J_2+J_3=
-\frac{3}{2}\beta\frac{{\rm d}}{{\rm d}t}
\operatorname{Im}\int_{\Omega}
|u|^2u\partial_x\overline{u}\,{\rm d}x+3\beta^2\operatorname{Im}\int_{\Omega}
|u|^4\partial_x^2u\overline{u}\,{\rm d}x-\frac{{\rm d}}{{\rm d}t}
\int_{\Omega}\alpha F(|u|^2)\,
{\rm d}x.
\end{align*}
Applying Lemma \ref{Lemma Appendix B.5.}, we have
\begin{align}
\frac{{\rm d}}{{\rm d}t}
\int_{\Omega}|\partial_xu|^2\,{\rm d}x=
-\frac{3}{2}\beta\frac{{\rm d}}{{\rm d}t}
\operatorname{Im}\int_{\Omega}
|u|^2u\partial_x\overline{u}\,{\rm d}x-\frac{1}{2}\beta^2\frac{{\rm d}}{{\rm d}t}
\int_{\Omega}|u|^6\,{\rm d}x
-\frac{{\rm d}}{{\rm d}t}
\int_{\Omega}\alpha F(|u|^2)\,
{\rm d}x.
\label{eqn:ddt}
\end{align}
Rearranging the terms in \eqref{eqn:ddt}, we conclude 
\begin{align*}
\frac{{\rm d}}{{\rm d}t}
\left[
\int_{\Omega}
\left(
|\partial_xu|^2
+\frac{3}{2}\beta
\operatorname{Im}\left(
|u|^2u\partial_x\overline{u}
\right)
+\frac{1}{2}\beta^2|u|^6
+\alpha F(|u|^2)
\right)
\,{\rm d}x
\right]
=0.
\end{align*}
Therefore,
\begin{align*}
\frac{{\rm d}}{{\rm d}t}E[u]=0.
\end{align*}
This completes the proof.
\end{proof}

\section{Proof of momentum conservation}\label{appendix_C}
\begin{lem}[Momentum conservation]
Suppose that $u$ is a sufficiently smooth periodic solution
of the GSSNLSE \eqref{eqn:gmnls}. Then the momentum
functional
\begin{align}
P[u]
&= \operatorname{Im}\int_{\Omega}
\overline{u}\,\partial_x u\,{\rm d}x
-\frac{\beta}{2}\int_{\Omega}|u|^4\,{\rm d}x
\label{eq:momentum-functional}
\end{align}
is conserved in time, namely,
\begin{align}
P[u(t)]=P[u(0)],\qquad t\geq 0.
\label{eq:momentum-conservation-law}
\end{align}
\end{lem}

\begin{proof}
Differentiating the momentum functional with respect to
time and integrating by parts, we obtain
\begin{align}
\frac{{\rm d}}{{\rm d}t}P[u]
&= \operatorname{Im}\int_{\Omega}
\left(
\partial_t\overline{u}\,\partial_x u
-\partial_x\overline{u}\,\partial_t u
\right){\rm d}x-2\beta\operatorname{Re}\int_{\Omega}
|u|^2\overline{u}\,\partial_t u\,{\rm d}x
\nn\\
&=-2\operatorname{Im}\int_{\Omega}
\partial_x\overline{u}\,\partial_t u\,{\rm d}x
-2\beta\operatorname{Re}\int_{\Omega}
|u|^2\overline{u}\,\partial_t u\,{\rm d}x.
\label{eq:momentum-derivative}
\end{align}
Substituting \eqref{eq:time-derivative-u} into
\eqref{eq:momentum-derivative}, we obtain
\begin{align}
\frac{{\rm d}}{{\rm d}t}P[u]
&=-2\operatorname{Im}\int_{\Omega}
\partial_x\overline{u}
\left[
\text{i}\partial_x^2u-\text{i}\alpha f(|u|^2)u
+\beta\partial_x\left(|u|^2u\right)
\right]{\rm d}x
\nn\\
&\quad
-2\beta\operatorname{Re}\int_{\Omega}
|u|^2\overline{u}
\left[
\text{i}\partial_x^2u-\text{i}\alpha f(|u|^2)u
+\beta\partial_x\left(|u|^2u\right)
\right]{\rm d}x
\nn\\
&=:P_1+P_2+P_3+P_4+P_5+P_6.
\label{eq:momentum-J-decomposition}
\end{align}

We evaluate these terms separately. First,
\begin{align}
P_1
&=-2\operatorname{Im}\int_{\Omega}
\partial_x\overline{u}\,
\text{i}\partial_x^2u\,{\rm d}x
=-2\operatorname{Re}\int_{\Omega}
\partial_x\overline{u}\,\partial_x^2u\,{\rm d}x.
\label{eq:J1}
\end{align}
By integration by parts and the periodic boundary
conditions,
\begin{align*}
\int_{\Omega}
\partial_x\overline{u}\,\partial_x^2u\,{\rm d}x
=-\int_{\Omega}
\partial_x^2\overline{u}\,\partial_xu\,{\rm d}x
=-\overline{
\int_{\Omega}
\partial_x\overline{u}\,\partial_x^2u\,{\rm d}x}.
\end{align*}
Hence, the integral is purely imaginary, and thus
\begin{align}
P_1=0.
\label{eq:J1-zero}
\end{align}
For $P_2$, we have
\begin{align}
P_2
&=2\alpha\operatorname{Im}
\int_{\Omega}
\partial_x\overline{u}\,
\text{i}f(|u|^2)u\,{\rm d}x
\nn\\
&=2\alpha
\int_{\Omega}
f(|u|^2)\operatorname{Re}(u\partial_x\overline{u}){\rm d}x
\nn\\
&=\alpha\int_{\Omega}
f(|u|^2)\partial_x(|u|^2)\,{\rm d}x
\nn\\
&=\alpha\int_{\Omega}
\partial_x(F(|u|^2))\,{\rm d}x
=0.
\label{eq:J2-zero}
\end{align}
Next, integration by parts gives
\begin{align}
P_3
&=-2\beta\operatorname{Im}
\int_{\Omega}
\partial_x\overline{u}\,
\partial_x(|u|^2u)\,{\rm d}x
\nn\\
&=2\beta\operatorname{Im}
\int_{\Omega}
|u|^2u\,\partial_x^2\overline{u}\,{\rm d}x.
\label{eq:J3}
\end{align}
On the other hand,
\begin{align}
P_4
&=-2\beta\operatorname{Re}
\int_{\Omega}
|u|^2\overline{u}\,
\text{i}\partial_x^2u\,{\rm d}x
\nn\\
&=2\beta\operatorname{Im}
\int_{\Omega}
|u|^2\overline{u}\,\partial_x^2u\,{\rm d}x.
\label{eq:J4}
\end{align}
Since the integrals in \eqref{eq:J3} and \eqref{eq:J4}
are complex conjugates of each other, we obtain
\begin{align}
P_3+P_4=0.
\label{eq:J34-zero}
\end{align}
For $P_5$, we have
\begin{align}
P_5
&=2\alpha\beta\operatorname{Re}
\int_{\Omega}
|u|^2\overline{u}\,
\text{i}f(|u|^2)u\,{\rm d}x
\nn\\
&=2\alpha\beta\operatorname{Re}
\int_{\Omega}\text{i}f(|u|^2)|u|^4\,{\rm d}x
=0.
\label{eq:J5-zero}
\end{align}
Finally, for
\begin{align}
P_6
&=-2\beta^2\operatorname{Re}
\int_{\Omega}
|u|^2\overline{u}\,
\partial_x(|u|^2u)\,{\rm d}x,
\label{eq:J6}
\end{align}
by integration by parts and the periodic boundary
conditions, we have
\begin{align*}
&\int_{\Omega}
|u|^2\overline{u}\,
\partial_x(|u|^2u)\,{\rm d}x
\\
&=-\int_{\Omega}
|u|^2u\,
\partial_x(|u|^2\overline{u})\,{\rm d}x
\\
&=-\overline{
\int_{\Omega}
|u|^2\overline{u}\,
\partial_x(|u|^2u)\,{\rm d}x}.
\end{align*}
Consequently, the integral is purely imaginary, which
implies that
\begin{align}
P_6=0.
\label{eq:J6-zero}
\end{align}

Combining \eqref{eq:J1-zero}, \eqref{eq:J2-zero},
\eqref{eq:J34-zero}, \eqref{eq:J5-zero}, and
\eqref{eq:J6-zero}, we conclude that
\begin{align}
\frac{{\rm d}}{{\rm d}t}P[u(t)]
=P_1+P_2+P_3+P_4+P_5+P_6=0.
\end{align}
Therefore, the momentum is conserved in time, which
completes the proof.
\end{proof}

\bibliographystyle{elsarticle-num}
\bibliography{ref}
\end{document}